%% file: main.tex
\documentclass[11pt,a4paper]{article}
\usepackage[margin=24mm,headheight=15pt]{geometry}
\usepackage[T1]{fontenc}
\usepackage{lmodern}
\usepackage[english]{babel}
\usepackage{amsmath,amssymb,amsthm,mathtools,bm,mathrsfs}
\IfFileExists{newtxtext.sty}{\usepackage{newtxtext,newtxmath}}{%
  \usepackage{mathptmx}%
  \IfFileExists{t1lmtt.fd}{}{}%
}
\usepackage{microtype,booktabs,tabularx,array,enumitem,needspace}
\usepackage{graphicx,multirow}
\IfFileExists{algpseudocode.sty}{
  \usepackage{algorithm,algpseudocode}
}{
  \usepackage{float}
  \floatstyle{ruled}
  \newfloat{algorithm}{tbp}{loa}
  \floatname{algorithm}{Algorithm}
  \newcounter{ALline}
  \newcounter{ALdepth}
  \newlength{\algorithmicindent}
  \setlength{\algorithmicindent}{1.2em}
  \newcommand{\algorithmicrequire}{\textbf{Require:}}
  \newcommand{\algorithmicensure}{\textbf{Ensure:}}
  \let\algrenewcommand\renewcommand
  \newenvironment{algorithmic}[1][1]{%
    \setcounter{ALline}{0}\setcounter{ALdepth}{0}%
    \begin{list}{\small\arabic{ALline}:}{%
      \usecounter{ALline}\setlength{\leftmargin}{2em}%
      \setlength{\labelwidth}{1.5em}\setlength{\labelsep}{.5em}%
      \setlength{\itemsep}{1pt}\setlength{\parsep}{0pt}%
      \setlength{\topsep}{3pt}}%
  }{\end{list}}
  \newcommand{\State}{\item\hspace*{\dimexpr\algorithmicindent*\value{ALdepth}\relax}}
  
  \newcommand{\Require}{\item[]\algorithmicrequire\ }
  
  \newcommand{\For}[1]{\State\textbf{for} ##1 \textbf{do}\stepcounter{ALdepth}}
  \newcommand{\EndFor}{\addtocounter{ALdepth}{-1}\State\textbf{end for}}

  \newcommand{\If}[1]{\State\textbf{if} ##1 \textbf{then}\stepcounter{ALdepth}}
  \newcommand{\Else}{\addtocounter{ALdepth}{-1}\State\textbf{else}\stepcounter{ALdepth}}
  \newcommand{\EndIf}{\addtocounter{ALdepth}{-1}\State\textbf{end if}}

}
\usepackage{flafter,placeins}
\usepackage[numbers,sort&compress]{natbib}
\usepackage{xcolor,titlesec,fancyhdr}
\definecolor{inkblue}{HTML}{16324A}
\usepackage[colorlinks=true,linkcolor=inkblue,citecolor=inkblue,urlcolor=inkblue,bookmarksnumbered=true]{hyperref}
\titleformat{\section}{\Large\bfseries\color{inkblue}}{\thesection}{0.7em}{}
\titleformat{\subsection}{\large\bfseries}{\thesubsection}{0.7em}{}
\titleformat{\subsubsection}{\normalsize\bfseries}{\thesubsubsection}{0.7em}{}
\setlist{nosep,leftmargin=2em}
\allowdisplaybreaks[2]
\numberwithin{equation}{section}
\numberwithin{algorithm}{section}
\theoremstyle{plain}
\newtheorem{theorem}{Theorem}[section]
\newtheorem{lemma}[theorem]{Lemma}
\newtheorem{fact}[theorem]{Fact}
\newtheorem{proposition}[theorem]{Proposition}
\newtheorem{corollary}[theorem]{Corollary}
\theoremstyle{definition}
\newtheorem{assumption}{Assumption}[section]
\newtheorem{remark}[theorem]{Remark}
\newtheorem*{remark*}{Remark}
\newtheorem{definition}[theorem]{Definition}
\newcommand{\R}{\mathbb R}
\newcommand{\Sbb}{\mathbb S}

\newcommand{\A}{\mathcal A}
\newcommand{\D}{\mathcal D}

\newcommand{\ip}[2]{\langle #1,#2\rangle}
\newcommand{\norm}[1]{\lVert #1\rVert}
\newcommand{\dist}{\operatorname{dist}}
\newcommand{\tr}{\operatorname{tr}}
\newcommand{\rank}{\operatorname{rank}}

\newcommand{\diag}{\operatorname{diag}}

\newcommand{\argmin}{\operatorname*{argmin}}
\newcommand{\argmax}{\operatorname*{argmax}}
\newcommand{\proj}{\operatorname{proj}}

\newcommand{\DD}{\mathsf{DD}}
\newcommand{\op}{\mathrm{op}}
\DeclareMathOperator{\range}{range}
\DeclareMathOperator{\St}{St}

\newcolumntype{Y}{>{\raggedright\arraybackslash}X}
\algrenewcommand\algorithmicrequire{\textbf{Input:}}
\algrenewcommand\algorithmicensure{\textbf{Output:}}

\hypersetup{pdftitle={A Unified Convex Framework for Low-Rank Semidefinite Optimization},pdfauthor={Huikang Liu; Yicheng Huang; Yiheng Xiao; Dongdong Ge; Yinyu Ye},pdfsubject={Hybrid cone models, diagonal spectral QPs, adapted diagonally dominant QPs, global and local convergence}}
\title{\vspace{-1.3em}\textbf{A Unified Framework for Convex Low-Rank SDP}}
\author{%
  \normalsize
  Huikang Liu\textsuperscript{1,}\thanks{These authors contributed equally to this work.}\textsuperscript{\phantom{\ensuremath{\ast}},}\thanks{Corresponding author: \href{mailto:hkl1u@sjtu.edu.cn}{\nolinkurl{hkl1u@sjtu.edu.cn}}.}\textsuperscript{\phantom{\ensuremath{\dagger}}}\quad
  Yicheng Huang\textsuperscript{2,\ensuremath{\ast}}\quad
  Yiheng Xiao\textsuperscript{1,\ensuremath{\ast}}\quad
  Dongdong Ge\textsuperscript{1}\quad
  Yinyu Ye\textsuperscript{1,3}\\[0.6em]
  \small \textsuperscript{1}Shanghai Jiao Tong University\\
  \small \textsuperscript{2}Shanghai University of Finance and Economics\\
  \small \textsuperscript{3}Stanford University
}
\date{}
\begin{document}
\maketitle

\begin{abstract}
In this paper, we develop a unified convex-optimization framework for
low-rank semidefinite programming while avoiding the explicit nonconvex
low-rank factor reformulation of the problem. Our framework provides
a common perspective on conditional-gradient or Frank--Wolfe, spectral
bundle, and low-rank projection methods. Building on this perspective,
we develop two efficient low-dimensional convex quadratic-programming
formulations within a common model-based primal--dual framework.
A diagonal model provides lightweight spectral corrections with
global finite-accuracy guarantees. Averaged primal--dual errors
reach $\epsilon$ within $O(\epsilon^{-2})$ QP solves under general
convexity. Under quadratic growth of the exact penalty on the
relevant sublevel, a current-center dual penalty gap of at most
$\epsilon$ is attained within $O(\epsilon^{-1})$ QP solves.
The other, diagonally dominant (DD) model, introduces
off-diagonal flexibility while retaining a low-dimensional convex QP
structure. Under suitable local regularity conditions, we prove that
the DD-QP locally reproduces the optimal correction of the full
active-space SDP, even when the working dimension exceeds the optimal
rank. This exactness allows us to establish local linear convergence
without solving reduced semidefinite subproblems. We further extend
the framework to heterogeneous multi-cone problems, combining exact
treatment of inexpensive cone blocks with low-rank updates for large
PSD blocks through a jointly coupled correction. The resulting hybrid
algorithm uses diagonal corrections for inexpensive first-order
progress and DD corrections for local linear acceleration, with the
latter guarantee requiring a suitable primal--dual switching point.
Our theoretical analyses and numerical experiments demonstrate the
significant potential of this unified convex framework as a scalable
alternative to the current nonconvex factor-based SDP approaches for
large-scale semidefinite optimization.
\end{abstract}

\section{Introduction}
\label{sec:introduction}

Semidefinite programming (SDP)
\cite{alizadeh1991combinatorial,VandenbergheBoyd1996} is a fundamental
modeling and relaxation tool in mathematical optimization. Its applications
include graph optimization \cite{GoemansWilliamson1995}, circuit design
\cite{VandenbergheBoydElGamal1998}, signal processing
\cite{LuoMaSoYeZhang2010}, robust portfolio optimization
\cite{ElGhaouiOksOustry2003}, quantum computing
\cite{Watrous2009,wumatrix}, and electronic-structure calculations
\cite{VeeraraghavanMazziotti2015}, just to mention a few. Interior-point methods have long been the principal approach to obtaining
high-accuracy SDP solutions. Representative developments include
primal--dual path-following methods \cite{AlizadehHaeberlyOverton1998}
and dual-scaling methods such as DSDP \cite{BensonYe2008}, HDSDP
\cite{GaoGeYe2025}, and PCDG \cite{nesterov2025asymmetric}.
Recent work on pure primal interior-point methods
\cite{GaoLiuYeUdell2024} also revisits the stability and computational
potential of this approach in linear optimization. Their scalability,
however, can still be limited by the matrix factorizations and coupled
linear systems required at each iteration. 

This has motivated
considerable interest in algorithms that retain the convex formulation
but use less expensive iterations. Examples include primal--dual splitting
methods such as PDHG \cite{ChambollePock2011,wang2024tuning} and SCS
\cite{SCS2016}, augmented-Lagrangian methods such as Newton--CG ALM
\cite{ZhaoSunToh2010} and SDPNAL+ \cite{SDPNALplus}, and
alternating-direction methods \cite{WenGoldfarbYin2010}. These approaches can be effective on
large instances, but their full-space
implementations may still require repeated PSD projections, large
eigendecompositions, or coupled linear algebra, which become expensive
for very large PSD blocks.

A natural way to alleviate the cost of repeated projections onto large
PSD cones is to exploit low-rank spectral structure. In many SDP
applications, the primal optimal matrix or the corresponding dual slack
is observed to have low rank, or at least to exhibit rapidly decaying
spectra \cite{lemon2016low}, motivating algorithms that avoid full PSD projections at every
iteration. Two broad approaches have emerged to exploit this structure. The classical Burer--Monteiro approach \cite{BurerMonteiro2003}
parameterizes a PSD variable as $X=UU^\top$, substantially reducing the
number of optimization variables but replacing the original convex SDP
by a nonconvex problem, with the accompanying difficulty of certifying
global optimality. 

A different line of work preserves convexity and
replaces full PSD projections by computations involving only a small
amount of spectral information. Representative examples include
Frank--Wolfe/conditional-gradient methods
\cite{Hazan2008,Jaggi2013,CGAL2019}, 
which generate low-rank updates
through leading eigenvectors; low-rank projection methods,
including PDHG with low-rank rounding \cite{wang2024tuning}; and spectral bundle methods
\cite{HelmbergRendl2000,DingGrimmer2023}, which optimize richer convex
models over adaptively selected spectral subspaces. We refer to this family broadly as \emph{convex low-rank methods}, and it is the main focus of this paper.

Rank-one conditional-gradient methods provide the simplest convex
low-rank strategy for SDP. On a trace-constrained PSD set, the
Frank--Wolfe linear minimization oracle \cite{Jaggi2013} reduces to a leading-eigenvector computation, so each
iteration adds only one rank-one atom. Variants such as HCGM
\cite{HCGM2018} and CGAL \cite{CGAL2019} extend this idea to problems
with affine constraints through smoothing or augmented-Lagrangian
updates. Their iterations remain inexpensive, but practical convergence
often relies on diminishing step-size, smoothing, or penalty schedules.
As a result, performance can be sensitive to parameter choices and
progress may become slow when high-accuracy solutions are required.

Spectral bundle methods initiated by Helmberg and Rendl
\cite{HelmbergRendl2000} and spectral Frank--Wolfe-type methods
\cite{DingFW2020,DingKFW2020} use richer spectral models by optimizing
over several selected eigenvectors together with aggregate information.
The convergence analysis of spectral bundle methods
\cite{DingGrimmer2023} shows that this additional flexibility can yield
local linear convergence under suitable regularity conditions. Although GPU acceleration can make partial spectral computations
increasingly efficient, richer models still require reduced semidefinite
optimization. The bottleneck can therefore shift to the correction
subproblem itself. In particular, for
multi-block SDPs, the low-rank PSD blocks remain coupled through shared
affine constraints, so a quadratic correction generally produces a
joint quadratic SDP rather than independent small problems. Solving
this coupled reduced SDP can therefore remain a significant
computational bottleneck.

These complementary limitations motivate the following question:
can the correction power of reduced semidefinite models be retained
using convex QPs, without resorting to nonconvex factorization? Our contributions are threefold.

First, we develop a unified convex perspective on low-rank SDP
algorithms by separating spectral subspace selection from the
representation used within that subspace. This perspective provides
a common way to describe rank-one conditional-gradient updates,
spectral Frank--Wolfe and bundle corrections, and low-rank projection
methods, while distinguishing their correction geometries and
computational requirements. More importantly, it leads to two
QP-based formulations for spectral corrections: a diagonal model
that jointly optimizes the weights of selected spectral atoms and
an aggregate matrix, and a primal-adapted diagonally dominant (DD)
model that permits off-diagonal interactions in adapted coordinates.
Both replace reduced PSD coefficient constraints by linear
constraints, yielding convex QPs with $O(r)$ and $O(r^2)$
coefficients, respectively, for a working spectral dimension $r$.

Second, we establish local exactness of the primal-adapted DD
correction. Under strict complementarity, uniqueness of the primal
optimum, and suitable choices of the model parameters, we show that
the DD-QP produces exactly the same optimal correction matrix as
the full semidefinite problem on the active spectral subspace,
provided that the current primal--dual state is sufficiently close
to the optimal pair. This conclusion remains valid when the working
dimension exceeds the optimal rank and does not require a spectral
gap at the working dimension. The key is to show both that the
active correction is representable in the adapted DD model and
that the additional atoms cannot improve its objective. Thus, a
polyhedral coefficient model can reproduce the full active-space
SDP correction without solving that SDP. This exactness provides
the connection needed to transfer spectral model-accuracy estimates
to the DD update.

Third, we develop a hybrid diagonal--DD algorithm and establish
convergence guarantees for its two phases. The diagonal method
uses a mixed relative--absolute model-accuracy test and admits
global finite-accuracy bounds: averaged primal--dual errors reach
$\epsilon$ in $O(\epsilon^{-2})$ QP solves under general convexity,
while a current-center gap of $\epsilon$ in the exact dual penalty
is attained in $O(\epsilon^{-1})$ QP solves under quadratic growth.
Both bounds count rejected trials as well as accepted corrections.
For a switch within the prescribed joint primal--dual neighborhood,
the DD phase requires one QP per update and converges locally
linearly, yielding an additional $O(\log(1/\epsilon))$ QP solves
for dual distance $\epsilon$. We further extend the construction
and its two-phase analysis to heterogeneous multi-cone problems,
where inexpensive cone blocks are represented exactly and large
PSD blocks use low-rank spectral models. All blocks are optimized
jointly through the shared affine constraints, yielding convex
quadratic conic subproblems with simple projections in the retained
block and spectral coefficient variables. The corresponding work
bounds count exact joint model solves.

\subsection{Other related work}
\paragraph{Related convex low-rank methods.}
There are several complementary ways to exploit low-rank structure
without factorizing the original problem. ProxSDP \cite{ProxSDP}
approximates PSD projections by truncated spectral decompositions and
adapts their rank. Low-rank extragradient methods
\cite{GarberKaplan2025} identify conditions under which locally computed
low-rank projections recover the behavior of full projections.
SketchyCGAL \cite{SketchyCGAL2021} and USBS \cite{USBS2024} address
storage through sketching, while approximate-complementarity methods
\cite{ApproxComplementarity} recover a low-rank primal solution from an
accurate dual slack. These mechanisms address different parts of the
computation and are complementary to the choice of correction model.

More directly related to our construction are spectral-atom and
polyhedral bundle QPs \cite{CuiGu2025}, as well as structured LP/SOCP
inner approximations \cite{ColumnGeneration,BasisPursuit}. In particular,
neither spectral-atom QPs nor basis-dependent DD approximations are new
in themselves. Our results concern the specified diagonal and
primal-adapted DD algorithms, the certificates that connect their
corrections to the exact penalty, and their global and local guarantees.
The distinction between subspace selection and within-subspace
representation provides a common way to describe these developments.

\paragraph{GPU-accelerated low-rank SDP solvers.}
The nonconvex factorized approach has also benefited from recent GPU
implementations. Building on LoRADS \cite{LoRADS}, cuLoRADS
\cite{cuLoRADS} uses an ADMM-based splitting to obtain GPU-friendly
quadratic computations. Other developments include cuHALLaR
\cite{cuHALLaR}, based on HALLaR \cite{HALLaR}, and the rank-adaptive
method ALORA \cite{ALORA}. CARDAL \cite{CARDAL} uses curvature
information to target second-order stationarity at a fixed factor
dimension before increasing the rank. These methods improve the
computational viability of the Burer--Monteiro route while retaining
its nonconvex factorized formulation. By contrast, the coefficient
problems studied here remain convex because their spectral bases and
congruence transformations are fixed during each correction.

\paragraph{Organization.}
The rest of the paper is organized as follows.
Section~\ref{sec:unified} introduces the single-block framework, the
five spectral models, and the main results for the diagonal and DD
algorithms. Section~\ref{sec:concrete-hybrid} first illustrates how
convex spectral corrections leave a stationary factorization and then
extends the construction to multi-cone problems. We then turn to the proofs. In
Section~\ref{sec:unified-convergence}, we establish the common
primal--dual estimates under different model-accuracy conditions.
Sections~\ref{sec:global-analysis} and~\ref{sec:local-analysis} verify
these conditions for the diagonal and DD models and derive the
corresponding work bounds. Section~\ref{sec:experiments} presents the
numerical studies, and Section~\ref{sec:conclusion} gives concluding
remarks. 

\section{A unified framework for convex low-rank SDP}
\label{sec:unified}

We begin with an SDP having a single PSD block. This setting allows us to
separate the choice of spectral subspace from the choice of convex model
without introducing block indices. After describing the common correction
and its accuracy certificate, we present five realizations and state the
main guarantees for the two QP-based algorithms. The multiple-cone
extension will be developed in Section~\ref{sec:concrete-hybrid}; its
large PSD blocks use exactly the same models.

\subsection{Problem setting}
\label{sec:uf-setting}
We consider the semidefinite program
\begin{equation}
\label{eq:uf-primal}
\begin{aligned}
    \max_{X\in\mathbb S^n}\quad &\langle C,X\rangle\\
    \text{s.t.}\quad &\mathcal AX=b,\\
    &X\succeq0,
\end{aligned}
\end{equation}
where $C\in\mathbb S^n$, $b\in\mathbb R^m$, and
$\mathcal A:\mathbb S^n\to\mathbb R^m$ is linear. We equip
$\mathbb S^n$ with the trace inner product and Frobenius norm, and
$\mathbb R^m$ with the Euclidean norm. Let $\mathcal A^*$ be the adjoint
of $\mathcal A$. We write $\|\mathcal A\|$ for the operator norm
induced by these norms, and use the same convention for block operators.
For a multiplier $y\in\mathbb R^m$, define
\begin{equation}
\label{eq:uf-slack}
    S(y)=C-\mathcal A^*y.
\end{equation}
Thus $-S(y)$ is the usual dual slack. The dual problem is
\begin{equation}
\label{eq:uf-dual}
    \min_{y\in\mathbb R^m}\ b^\top y
    \qquad\text{s.t.}\qquad S(y)\preceq0.
\end{equation}

\paragraph{Standing assumptions.}
Throughout the single-block development, we assume that the primal and
dual optimal values are finite, attained, and equal to $f^*$. Let $X^*$
be a primal optimal solution, and suppose that a radius $R$ satisfying
$R>\operatorname{tr}X^*$ is known. We use this radius to define
\begin{equation}
\label{eq:uf-domains}
    \mathcal D=\{X\succeq0:\operatorname{tr}X\le R\}.
\end{equation}
The trace restriction is not part of the original SDP. Its purpose is
to provide a compact domain whose support function yields an exact
penalty for the dual constraint. Specifically, define
\begin{equation}
\label{eq:uf-penalty}
    F(y)
    =b^\top y+\max_{X\in\mathcal D}\langle S(y),X\rangle =b^\top y+R[\lambda_{\max}(S(y))]_+.
\end{equation}
The spectral penalty \cite{DingGrimmer2023} is exact under the standing
assumptions: its minimum is $f^*$, and
$\mathcal Y^*:=\operatorname*{argmin}F$ is precisely the dual optimal
set. To see this, use the
feasibility of $X^*$ to obtain
\begin{equation}
\label{eq:uf-penalty-error}
 F(y)-f^*=R[\lambda_{\max}(S(y))]_+-\langle S(y),X^*\rangle
 \ge (R-\operatorname{tr}X^*)[\lambda_{\max}(S(y))]_+\ge0.
\end{equation}
The strict inequality $R>\operatorname{tr}X^*$ implies that equality
can hold only if $[\lambda_{\max}(S(y))]_+=0$ and $b^\top y=f^*$. Conversely, every dual
optimum attains equality. Thus minimizing $F$ is equivalent to solving
the dual, although the iterates used to minimize it need not be dual
feasible.

\subsection{A common spectral correction interface}
\label{sec:uf-interface}

The central idea is to restrict each correction to a convex set described
by a small number of spectral coefficients. In particular, low rank is
exploited through the representation of the correction, not imposed as
a nonconvex constraint. Given an aggregate $G\succeq0$ and an
orthonormal basis $V\in\mathbb R^{n\times r}$, a typical representation is
\begin{equation}
\label{eq:uf-lift}
    X=\beta G+VWV^\top,
    \qquad
    \beta\ge0,\quad W\succeq0.
\end{equation}
During a correction, $G$ and $V$ are fixed. The map from $(\beta,W)$ to
$X$ is therefore linear, and its coefficient constraints guarantee
$X\succeq0$. This is the essential distinction from optimizing over a
factor in a representation such as $X=UU^\top$.

At a dual center $y$, we compute a correction by solving
\begin{equation}
\label{eq:uf-general-correction}
    \widehat X\in\operatorname*{argmin}_{X\in\mathcal K}
    \mathcal J_y(X),
\end{equation}
where $\mathcal K$ is a closed convex spectral model and
$\mathcal J_y$ is a convex objective. For the stabilized algorithms
studied below, $\mathcal K$ is nonempty and contained in $\mathcal D$.
The projection realization in Model~5 instead uses an unbounded
fixed-subspace cone with a Euclidean objective. Thus the interface
specifies a common type of computation, not a single outer algorithm.
The choices of spectral information, model, and update rule must all
be specified. The resulting pattern is
\[
    \text{spectral information}
    \ \longrightarrow\
    \text{convex spectral model}
    \ \longrightarrow\
    \text{primal correction}
    \ \longrightarrow\
    \text{optimality certificate}.
\]

We now specify the objective used in the diagonal and DD algorithms.
For a fixed model $\mathcal K\subseteq\mathcal D$, center $y$, and
parameter $\rho>0$, set
\begin{equation}
\label{eq:uf-correction}
    \mathcal J_y(X)
    :=
    \frac{\rho}{2}\|\mathcal AX-b\|^2
    -\langle S(y),X\rangle.
\end{equation}
This objective also appears in the augmented-Lagrangian corrections
underlying CGAL \cite{CGAL2019} and spectral bundle methods
\cite{DingGrimmer2023}. Up to the constant $b^\top y$, it is the
augmented Lagrangian for minimizing $-\langle C,X\rangle$.
The quadratic term penalizes the equality residual. If $y$ is dual
feasible, the remaining term $\langle-S(y),X\rangle$ is nonnegative
and measures complementarity; otherwise, it may have either sign.
The associated dual trial is
\begin{equation}
\label{eq:uf-dual-trial}
    \widehat y
    =
    y+\rho(\mathcal A\widehat X-b).
\end{equation}

\paragraph{Model accuracy and acceptance.}
An exact minimizer over $\mathcal K$ need not give an accurate correction
for the full domain $\mathcal D$. We therefore need to distinguish
optimization over the current model from approximation of the original
problem. The diagonal algorithm makes this distinction through an
\emph{a posteriori} model-error certificate. Unlike the prescribed
step-size and penalty schedules used in CGAL \cite{CGAL2019}, its
acceptance decision depends on the accuracy of the computed trial.

For a nonempty compact set $\mathcal K$, write
$\sigma_{\mathcal K}(H):=\max_{X\in\mathcal K}\langle H,X\rangle$
for its support function. The model $\mathcal K\subseteq\mathcal D$
induces the convex minorant
\[
    m(y)
    =
    b^\top y+\max_{X\in\mathcal K}\langle S(y),X\rangle
    \le F(y).
\]
If $\widehat X$ solves the quadratic correction exactly and
$\widehat y$ is given by \eqref{eq:uf-dual-trial}, then
Lemma~\ref{lem:uc-sdp-bridge} gives the support identity
\begin{equation}
\label{eq:uf-prox}
    m(\widehat y)
    =
    b^\top\widehat y
    +\langle S(\widehat y),\widehat X\rangle.
\end{equation}
The same lemma gives the exact proximal representation
\begin{equation}
\label{eq:uf-model-prox-step}
 \widehat y=\operatorname*{argmin}_{\widetilde y\in\mathbb R^m}
 \left\{m(\widetilde y)+\frac{\|\widetilde y-y\|^2}{2\rho}\right\}.
\end{equation}
Thus the correction performs proximal descent with the lower model
$m$ in place of $F$, which makes the accuracy of this model relevant
to progress for the original objective.
We then define
\begin{equation}
\label{eq:uf-metrics}
    \Delta
    =
    F(y)-m(\widehat y),
    \qquad
    e
    =
    F(\widehat y)-m(\widehat y).
\end{equation}
Here $\Delta$ is the predicted reduction, whereas
$\Delta-e=F(y)-F(\widehat y)$ is the actual reduction in the exact
penalty. In particular, a trial satisfying
$ e\le \Delta / 2$
realizes at least half of the predicted reduction. This comparison is
analogous to the actual-versus-predicted reduction test in a trust-region
method; no trust-region constraint is imposed. The diagonal algorithm
also permits acceptance when the absolute model error is sufficiently
small. By contrast, the DD algorithm takes its local corrections
directly. Its analysis will show why an explicit acceptance loop is not
needed in the prescribed neighborhood.

\subsection{Five convex low-rank realizations}
\label{sec:uf-models}

The following five models make the tradeoff between correction
flexibility and subproblem cost explicit. Models~1, 4, and~5 describe
connections to single-atom updates, full spectral-subspace corrections,
and low-rank projections, respectively. Models~2 and~3 are the QP
realizations analyzed in this paper. As discussed in the introduction,
spectral-atom QPs and basis-dependent DD approximations have precedents
\cite{CuiGu2025,BasisPursuit}; the new analysis concerns the algorithms
and guarantees developed from the particular constructions below.

\subsubsection{Model 1: single-atom correction}
\label{sec:uf-model1}

We first retain only an aggregate $G\in\mathcal D$ and one new atom.
Given a symmetric spectral source $\Xi$, choose a unit leading
eigenvector $v$, and set $A_v=Rvv^\top$ if
$\lambda_{\max}(\Xi)>0$ and $A_v=0$ otherwise. The correction model is
\begin{equation}
\label{eq:uf-model1}
    \mathcal K^{(1)}(G,v)
    =
    \left\{
        (1-\alpha)G+\alpha A_v:
        0\le\alpha\le1
    \right\}.
\end{equation}
For a smooth convex objective $f$, taking $\Xi=-\nabla f(G)$ and
minimizing $f$ on this segment recovers a Frank--Wolfe update with exact
line search \cite{Jaggi2013}. For the quadratic objective
\eqref{eq:uf-correction}, the corresponding source is
\begin{equation}
\label{eq:uf-cgal-source}
    \Xi
    :=
    -\nabla\mathcal J_y(G)
    =
    S(y)-\rho\mathcal A^*(\mathcal AG-b).
\end{equation}
Thus the augmented-Lagrangian correction has the same primal
conditional-gradient mechanism as CGAL \cite{CGAL2019}. This connection
does not include CGAL's multiplier, penalty, or step-size rules: a common
correction objective does not make the outer methods identical.

\subsubsection{Model 2: diagonal spectral QP}
\label{sec:uf-model2}

A natural extension is to retain several spectral directions and
optimize their weights together with the aggregate coefficient.
For $G\in\mathcal D$, choose an orthonormal leading eigenframe
$V=[v_1,\ldots,v_r]\in\operatorname{TopEig}_r(S(y))$ and define
\begin{equation}
\label{eq:uf-model2}
\begin{aligned}
    \mathcal K^{(2)}(G,V)
    &=
    \operatorname{conv}
    \left\{
        0,\,
        G,\,
        Rv_1v_1^\top,\ldots,
        Rv_rv_r^\top
    \right\}                                                    \\
    &=
    \left\{
        \beta G
        +RV\operatorname{Diag}(w)V^\top:
        \beta\ge0,\;
        w\ge0,\;
        \beta+\mathbf 1^\top w\le1
    \right\}.
\end{aligned}
\end{equation}
Using \eqref{eq:uf-correction} on this model gives a convex QP in
$r+1$ scalar coefficients with only linear constraints. Unlike a
single-atom update, the correction reoptimizes all retained weights
simultaneously. These weights are decision variables, rather than the
eigenvalues of the matrix from which the directions were selected.

The term \emph{diagonal} describes the new coefficient matrix
$\operatorname{Diag}(w)$, not the full matrix $X$. In particular, the
aggregate $G$ need not be diagonal in the basis $V$, and it retains
information from earlier corrections. The model therefore offers more
flexibility than the rank-one segment while keeping the coefficient
problem especially small.

\subsubsection{Model 3: primal-adapted DD-QP}
\label{sec:uf-model3}

The diagonal model does not allow interactions between newly selected
directions. To introduce such interactions without restoring a PSD
coefficient constraint, we use the diagonally dominant cone
\begin{equation}
\label{eq:uf-DD}
 \mathsf{DD}_r:=\left\{T\in\mathbb S^r:
 T_{aa}\ge\sum_{b\ne a}|T_{ab}|,\quad a=1,\ldots,r\right\}
 \subseteq\mathbb S_+^r.
\end{equation}
This cone is polyhedral and permits off-diagonal coefficients. Its
inclusion in $\mathbb S_+^r$ follows from the following consequence
of Gershgorin's theorem \cite[Section~6.1]{HornJohnson2013}.
\begin{fact}
\label{lem:dd-psd}
If $T\in\mathbb S^r$ satisfies
$T_{aa}-\sum_{b\ne a}|T_{ab}|\ge c$ for every $a$, then $T\succeq cI$.
\end{fact}

The choice of coordinates is important because diagonal dominance is
basis-dependent. To adapt the coordinates to $G\in\mathcal D$, let
$V\in\operatorname{St}(n,r)$ be an ordered leading eigenframe of
$S(y)$, and choose the upper triangular factor with positive diagonal
satisfying
\begin{equation}
\label{eq:uf-rotation}
 V^\top GV+\varepsilon I_r=LL^\top,\qquad \varepsilon>0.
\end{equation}
Here $\operatorname{St}(n,r)=\{V\in\mathbb R^{n\times r}:V^\top V=I_r\}$.
The adapted model is
\begin{equation}
\label{eq:uf-model3}
 \mathcal K^{(3)}(V,L)
 =\left\{VLT L^\top V^\top:T\in\mathsf{DD}_r,\
                  \operatorname{tr}(LTL^\top)\le R\right\}.
\end{equation}
The transformation is fixed during each correction, so the
model remains convex. Since $VL$ need not have orthonormal columns,
the trace constraint must be imposed on the lifted matrix rather than
on $T$ alone.

Using \eqref{eq:uf-correction} on this model gives a convex QP with
$O(r^2)$ variables and simplex constraints, as detailed in
Section~\ref{sec:uf-DD-algorithm}. The triangular
choice also preserves the leading eigenvector, since
$Le_1=L_{11}e_1$; no separate center-supporting atom is needed.
There is, however, an important difference from Model~2: the aggregate
$G$ determines the coordinates but is not itself retained as an
independent atom. The direct DD iteration will therefore be analyzed
under a joint local primal--dual initialization, not an arbitrary one.

\subsubsection{Model 4: full reduced semidefinite correction}
\label{sec:uf-model4}

For comparison, allowing a full PSD coefficient matrix gives the model
\begin{equation}
\label{eq:uf-model4}
    \mathcal K^{(4)}(G,V)
    =\left\{\beta G+VWV^\top:
       \beta\ge0,\ W\succeq0,\;
       \beta+\frac{\operatorname{tr}W}{R}\le1\right\}.
\end{equation}
Related aggregate-plus-PSD representations appear in spectral
Frank--Wolfe and $k$FW methods
\cite{DingFW2020,DingKFW2020}, with trace-equality normalization,
and in the proximal support models of spectral bundle methods
\cite{HelmbergRendl2000,DingGrimmer2023}. Again, the common feature is
the correction geometry; the outer update rules differ.

With objective \eqref{eq:uf-correction}, this model produces a
quadratic SDP with $r(r+1)/2$ symmetric coefficients and one aggregate
coefficient. Models~2 and~3 replace this PSD constraint by polyhedral
constraints of different expressive power. In the local DD analysis,
the full reduced model with $\beta=0$ will serve as a comparison problem
on the active subspace. That auxiliary SDP is used in the proof only;
it is not solved by the DD algorithm.

\subsubsection{Model 5: low-rank proximal projection}
\label{sec:uf-model5}

The final realization concerns a different correction objective.
Given a proximal input $Z=X+\tau S(y)$, let $V=[v_1,\ldots,v_r]$
contain its $r$ leading eigenvectors and define the fixed-subspace cone
\begin{equation}
\label{eq:uf-model5}
    \mathcal K^{(5)}(V)=\{VWV^\top:W\succeq0\}.
\end{equation}
The Euclidean correction is explicit:
\begin{equation}
\label{eq:uf-projection}
\begin{aligned}
    X^+&=\operatorname*{argmin}_{X\in\mathcal K^{(5)}(V)}
          \frac12\|X-Z\|_F^2=V(V^\top ZV)_+V^\top
       =\sum_{a=1}^{r}[\lambda_a(Z)]_+v_av_a^\top.
\end{aligned}
\end{equation}
For exact eigenpairs ordered by algebraic value,
\begin{equation}
\label{eq:uf-projection-tail}
    \|X^+-\Pi_{\mathbb S_+^n}(Z)\|_F^2
    =\sum_{a>r}[\lambda_a(Z)]_+^2.
\end{equation}
This is the approximate-projection mechanism used in ProxSDP-type
splitting methods \cite{ProxSDP}. Its error is controlled by the
omitted positive spectrum. Unlike Models~2--4, it minimizes Euclidean
distance and imposes no trace cap; adding such a cap changes the
projection formula. Moreover, convergence of the resulting splitting
method requires its own projection-error conditions and does not follow
from the support-model analysis below. Table~\ref{tab:uf-models}
summarizes the five realizations.

\begin{table}[!htbp]
\centering\small
\caption{Five single-block realizations. Sizes count reduced variables,
not arithmetic operations.}
\label{tab:uf-models}
\setlength{\tabcolsep}{4pt}
\renewcommand{\arraystretch}{1.12}
\begin{tabularx}{\linewidth}{@{}p{0.3cm}p{3.5cm}p{5.1cm}X@{}}
\toprule
 & Model & Reduced computation & Role / connection\\
\midrule
1 & Single atom & One weight & FW / CGAL correction\\
2 & Diagonal & $r+1$ coefficients; QP & Low-cost realization\\
3 & Adapted DD & $O(r^2)$ variables; QP & Local acceleration\\
4 & Full spectral & $O(r^2)$ variables; SDP & Spectral FW / bundle\\
5 & Low-rank projection & Truncated positive spectrum & ProxSDP-type splitting\\
\bottomrule
\end{tabularx}
\end{table}

\subsection{A single-block diagonal-QP algorithm}
\label{sec:uf-diagonal-algorithm}

We now use Model~2 to construct the algorithm in
Algorithm~\ref{alg:sb-diagonal}. There are two levels of iteration.
The outer index $k$ counts accepted center updates; the inner index $i$
counts refinements while the center $y_k$ is held fixed. Starting with
$X_{k,0}=X_k$ and $y_{k,0}=y_k$, choose
$V_{k,i}\in\mathbb R^{n\times r}$ to contain the top-$r$ eigenvectors
of $S(y_{k,i})$, ordered by algebraic eigenvalue. The current model is
\begin{equation}
\label{eq:sb-diagonal-model}
    \mathcal K_{k,i}
    =
    \left\{
        \beta X_{k,i}
        +R V_{k,i}\operatorname{Diag}(w)V_{k,i}^\top:
        \beta\ge0,\;
        w\ge0,\;
        \beta+\mathbf 1^\top w\le1
    \right\}.
\end{equation}
Thus the exact correction reduces to the coefficient QP
\begin{equation}
\label{eq:sb-diagonal-qp}
    (\beta_{k,i},w_{k,i})
    \in
    \operatorname*{argmin}_{\beta\ge0,\,w\ge0,\;
                         \beta+\mathbf1^\top w\le1}
    \mathcal J_{y_k}\!\left(
        \beta X_{k,i}
        +R V_{k,i}\operatorname{Diag}(w)V_{k,i}^\top
    \right),
\end{equation}
which has $r+1$ variables and only linear constraints. The resulting
primal correction and its associated dual trial are
\begin{equation}
\label{eq:Xykiplusone}
\begin{aligned}
    X_{k,i+1}
    &=
    \beta_{k,i}X_{k,i}
    +R V_{k,i}\operatorname{Diag}(w_{k,i})V_{k,i}^\top,\\
    y_{k,i+1}
    &=
    y_k+\rho(\mathcal AX_{k,i+1}-b).
\end{aligned}
\end{equation}
It is important that the center in both $\mathcal J_{y_k}$ and the
dual trial formula remains $y_k$. Thus the inner loop does not apply
successive dual updates. Instead, it constructs a succession of trials
for the same center by changing the aggregate and the spectral model.

For $m_{k,i}(y)=b^\top y+\sigma_{\mathcal K_{k,i}}(S(y))$, the
predicted reduction and model error are
\begin{equation}
\label{eq:deltaeki}
    \Delta_{k,i}
    =
    F(y_k)-m_{k,i}(y_{k,i+1}),\qquad
    e_{k,i}
    =
    F(y_{k,i+1})-m_{k,i}(y_{k,i+1}).
\end{equation}
The trial is accepted if the model error is sufficiently small relative
to the predicted progress or meets the prescribed absolute model accuracy:
\begin{equation}
\label{eq:uf-accept-mixed}
    e_{k,i}\le\frac{\Delta_{k,i}}{2}
    \qquad\text{or}\qquad
    e_{k,i}\le\eta,
\end{equation}
where $\eta\ge0$ is a prescribed model-accuracy tolerance.

A rejected trial leaves $y_k$ unchanged, but is not discarded.
Its primal output $X_{k,i+1}$ becomes the next aggregate, and the
leading eigenvectors of $S(y_{k,i+1})$ supply the new directions.
The next model therefore contains the preceding correction and $r$ new
spectral atoms; together with zero, these include an exact support atom.
This retention property, rather than nestedness of the
models, is what allows the refinement cost to be bounded.
The leading-eigenvalue computation used to evaluate $F(y_{k,i+1})$
can also produce the top-$r$ directions for the next refinement.

\begin{algorithm}[!htbp]
\caption{Single-block diagonal spectral QP}
\label{alg:sb-diagonal}
\begin{algorithmic}[1]
\Require $X_0\in\mathcal D$, $y_0\in\mathbb R^m$,
         $1\le r\le n$, $\rho>0$, and $\eta\ge0$.
\For{$k=0,1,2,\ldots$}
    \State Set $X_{k,0}=X_k$ and $y_{k,0}=y_k$.
    \For{$i = 0, 1,2, \dots$}
        \State Compute $V_{k,i}=\operatorname{TopEig}_r(S(y_{k,i}))$.
        \State Solve \eqref{eq:sb-diagonal-qp} for
        $(\beta_{k,i},w_{k,i})$.
        \State Form $(X_{k,i+1},y_{k,i+1})$ from
        \eqref{eq:Xykiplusone}.
        \State Compute $(\Delta_{k,i},e_{k,i})$ from
        \eqref{eq:deltaeki}.
        \If{$e_{k,i}\le\Delta_{k,i}/2$ or $e_{k,i}\le\eta$}
            \State Set
            $X_{k+1}=X_{k,i+1}$ and
            $y_{k+1}=y_{k,i+1}$.
            \State \textbf{break}
        \EndIf
    \EndFor
\EndFor
\end{algorithmic}
\end{algorithm}

Our first convergence result addresses two questions: whether an
acceptable trial can be obtained after finitely many refinements, and
how the accepted outputs approximate a primal--dual solution. To state
it, choose an optimum $y^{\mathrm{ref}}\in\mathcal Y^*$ nearest to
$y_0$ and define
\begin{equation}
\label{eq:diagonal-main-constants}
\begin{aligned}
 h_0&:=F(y_0)-f^*,\qquad
 d_0:=\operatorname{dist}(y_0,\mathcal Y^*),\qquad
 \Gamma:=h_0+\frac{(\|y_0\|+2\|y^{\mathrm{ref}}\|+1)^2}{2\rho},\\
 \mathcal C&:=\rho D_{\mathcal A}^2,\qquad
 D_{\mathcal A}:=\sup_{X,Z\in\mathcal D}\|\mathcal A(X-Z)\|
                  \le2R \|\mathcal{A}\|.
\end{aligned}
\end{equation}
The work unit is one exact diagonal-QP solve, including a solve whose
trial is subsequently rejected. The numerical iterations used to solve
a coefficient QP are not included in this count.

\begin{theorem}[Diagonal QP under general convexity]
\label{thm:uf-diagonal}
Under the standing assumptions, run
Algorithm~\ref{alg:sb-diagonal} with a fixed tolerance $\eta>0$.
Then every inner loop terminates after at most $2+5\mathcal C/\eta$ QP solves.
Let $X_k$ and $y_k$ denote the accepted primal and dual iterates, and
define $\bar X_K=\frac1K\sum_{k=1}^K X_k$ and $\bar y_K=\frac1K\sum_{k=1}^K y_k$.
Then $\bar X_K\in\mathcal D$ for every $K\ge1$ and 
\begin{equation}
\label{eq:uf-diagonal-general}
    \max\left\{
        F(\bar y_K)-f^*,
        \|\mathcal A\bar X_K-b\|,
        \bigl|\langle C,\bar X_K\rangle-f^*\bigr|
    \right\}
    \le
    \frac{\Gamma}{K}+2\eta.
\end{equation}
Consequently, for any target accuracy $\epsilon>0$, choosing $\eta=\frac{\epsilon}{4}$ and $K=
    \max\left\{
        1,
        \left\lceil\frac{2\Gamma}{\epsilon}\right\rceil
    \right\}$
makes all three errors in \eqref{eq:uf-diagonal-general} at most
$\epsilon$, and the total number of diagonal-QP solves is
bounded by
\begin{equation}
\label{eq:diagonal-general-work}
    N_{\mathrm{QP}}
    \le
    K\left(
        2+\frac{20\mathcal C}{\epsilon}
    \right)
    =
    O(\epsilon^{-2}).
\end{equation}
\end{theorem}

Theorem~\ref{thm:uf-diagonal} gives a guarantee for averaged accepted
outputs without a growth assumption. Its proof combines the common
primal--dual comparison in Section~\ref{sec:unified-convergence}
with a fixed-center refinement bound in
Section~\ref{sec:pf4-fixed-center}. The use of averages is important:
this result does not assert the same bounds for the current raw primal
matrix.

We next ask whether additional geometry can improve the current-center
guarantee. The property we use is quadratic growth of the exact penalty.
To account for redundant equalities, let
$\mathcal E_0:=y_0+\operatorname{range}\mathcal A$ and
$\mathcal L_H:=\{y:F(y)-f^*\le H\}$. Primal feasibility gives
$b=\mathcal AX^*$, so every dual update stays in $\mathcal E_0$.
The following assumption provides a source of quadratic growth.

\begin{assumption}[Strict complementarity]
\label{ass:sc}
Under the standing assumptions, there is an optimal pair
$(X_\star,y_\star)$ such that, with
$Z_\star:=-S(y_\star)=\mathcal A^*y_\star-C$, we have
$X_\star Z_\star=0$, $X_\star+Z_\star\succ0$, and
$R>\operatorname{tr}X_\star$.
\end{assumption}

\begin{assumption}[Quadratic growth]
\label{ass:qg}
We distinguish the following two growth conditions.
\begin{enumerate}[label=\textup{(\roman*)}]
\item\label{ass:qg-sublevel}
For the relevant sublevel $\mathcal E_0\cap\mathcal L_H$, there is
$\mu>0$ such that
\begin{equation}
\label{eq:uf-QG-global}
 F(y)-f^*\ge\frac\mu2\operatorname{dist}^2(y,\mathcal Y^*),
 \qquad y\in\mathcal E_0\cap\mathcal L_H.
\end{equation}
\item\label{ass:qg-local}
There are $\mu>0$ and $r_{\mathrm{QG}}>0$ such that
\begin{equation}
\label{eq:uf-QG-local}
 F(y)-f^*\ge\frac\mu2\operatorname{dist}^2(y,\mathcal Y^*),
 \qquad y\in B(y_\star,r_{\mathrm{QG}}).
\end{equation}
\end{enumerate}
The moduli in these two conditions may differ. The diagonal analysis
uses \textup{(i)}, whereas the local DD analysis uses \textup{(ii)}.
\end{assumption}

\begin{remark*}
After removing redundant equalities, matching the objective sign,
and eliminating the dual slack,
the exact-penalty result in \cite[Theorem~2]{LiaoDingZheng2024} gives
quadratic growth on compact sets under Assumption~\ref{ass:sc}.
Consequently, Assumption~\ref{ass:sc} implies
Assumption~\ref{ass:qg}\textup{(ii)}. If
$\mathcal E_0\cap\mathcal L_H$ is bounded, it also implies
Assumption~\ref{ass:qg}\textup{(i)}.
A sufficient condition for bounded relevant sublevels, based on a
strictly feasible primal point, is given in Lemma \ref{lem:uc-slater-bounded}.
\end{remark*}
The next theorem states the improved guarantee in terms of this
growth property. For a given modulus $\mu>0$, define
\begin{equation}
\label{eq:diagonal-qg-main-constants}
    c
    :=
    \min\left\{
        \frac12,\frac{\rho\mu}{4}
    \right\},\quad
    q
    :=
    \frac{1+\rho\mu}{1+2\rho\mu}
    <1,\quad 
    C_0
    :=
    h_0+\frac{d_0^2}{2\rho},\quad 
    B
    :=
    \frac{2(1+\rho\mu)}{\rho\mu}.
\end{equation}

\begin{theorem}[Diagonal QP under quadratic growth]
\label{thm:uf-diagonal-qg}
Suppose the standing assumptions hold, $h_0\le H$ for some $H>0$,
and Assumption~\ref{ass:qg}\textup{(i)} holds with $\mu>0$.
Run Algorithm~\ref{alg:sb-diagonal} with
$0<\eta\le cH/2$. Then all accepted centers remain in
$\mathcal E_0\cap\mathcal L_H$, and, for every $K\ge1$,
\begin{equation}
\label{eq:uf-diagonal-rate}
\begin{aligned}
    F(y_K)-f^*
    \le
    C_0q^K+B\eta,\qquad 
    \operatorname{dist}^2(y_K,\mathcal Y^*)
    \le
    2\rho\bigl(C_0q^K+B\eta\bigr).
\end{aligned}
\end{equation}
For the corresponding raw primal output, define $r_K^{\mathrm p}
    :=
    \sqrt{
        \frac{2}{\rho}
        \left(
            C_0q^{K-1}+(B+1)\eta
        \right) 
    } = O\!\left(q^{K/2}+\sqrt{\eta}\right).$
Then
\begin{equation}
\label{eq:diagonal-raw-primal}
    \|\mathcal AX_K-b\|
    \le r_K^{\mathrm p}.
\end{equation}
If, in addition,
$M_H:=\sup_{y\in\mathcal E_0\cap\mathcal L_H}\|y\|<\infty$,
then the raw primal objective satisfies
\begin{equation}
\label{eq:diagonal-raw-objective}
 \bigl|\langle C,X_K\rangle-f^*\bigr|
    \le
    C_0q^{K-1}
    +(B+2)\eta
    +M_H r_K^{\mathrm p}.
\end{equation}
For all sufficiently small $\epsilon>0$, a suitable fixed
$\eta=\Theta(\epsilon)$ produces, within $O(\epsilon^{-1})$
diagonal-QP solves, an accepted primal--dual pair with dual penalty
gap at most $\epsilon$ and dual-distance, raw primal feasibility,
and raw primal objective errors of order $\sqrt{\epsilon}$.
This finite-target guarantee does not require $M_H<\infty$.
\end{theorem}

There are two distinctions worth emphasizing. First, quadratic growth
improves the estimate for the \emph{current} dual center, whereas the
raw primal errors have a square-root dependence on the model tolerance.
The additional bound $M_H<\infty$ is needed only for the uniform
absolute objective estimate of the raw primal outputs. Once quadratic
growth on the relevant set is available, the dual bounds and primal
feasibility bound use only that property and sublevel invariance.
A uniform bound on the accepted multipliers can replace sublevel
boundedness in the raw objective argument.

Second, the factor $q<1$ concerns accepted center updates, not the
total number of QP solves. The refinement cost must still be counted.
This distinction leads to the finite-accuracy work bounds
$O(\epsilon^{-2})$ and $O(\epsilon^{-1})$ in the two theorems.
For a fixed positive tolerance, the estimates retain an error floor;
they are not zero-error convergence statements. At $\eta=0$, only
the relative test is used, and the inner loop need not terminate
finitely at an already optimal center. The proofs of both diagonal
theorems are given in Section~\ref{sec:global-analysis}.

\subsection{A single-block local DD-QP algorithm}
\label{sec:uf-DD-algorithm}

The diagonal algorithm controls model accuracy by refinement. We now
consider a different mechanism: enrich the within-subspace model so
that the desired accuracy follows locally from its geometry. The DD
algorithm uses a fixed working dimension $r$, adapts the DD coordinates
to the preceding primal matrix, and takes every correction directly.
The purpose of the upper triangular transformation is to preserve the
ordered leading subspaces while changing the coefficient cone.

For $V\in\operatorname{St}(n,r)$ and an upper triangular matrix $L$
with positive diagonal, define
\begin{equation}
\label{eq:dd-local-K}
    \mathcal K(V,L)
    :=
    \left\{
        VLT L^\top V^\top:
        T\in\mathsf{DD}_r,\;
        \operatorname{tr}(LTL^\top)\le R
    \right\}
    \subseteq\mathcal D.
\end{equation}
The factor order matters: throughout, $L$ is upper triangular and
appears as $LL^\top$, rather than $L^\top L$. For
$V\in\operatorname{St}(n,r)$ and $1\le j\le r$, we have
\begin{equation}
\label{eq:dd-leading-spaces}
 (VL)_{:,1:j}=V_{:,1:j}L_{1:j,1:j},\qquad
 \operatorname{range}((VL)_{:,1:j})
 =\operatorname{range}(V_{:,1:j}).
\end{equation}
Thus each leading subspace is preserved. To obtain an explicit QP
representation, we use the
extreme-ray characterization of the DD cone
\cite[Theorem~2]{BarkerCarlson1975}; see also
\cite[Lemma~3.2]{BasisPursuit}. For the standard basis vectors
$e_a\in\mathbb R^r$, set
\begin{equation}
\label{eq:uf-DD-atoms}
 \mathcal V_r=\{e_a:1\le a\le r\}\cup
 \left\{(e_a+e_b)/\sqrt2,(e_a-e_b)/\sqrt2:1\le a<b\le r\right\}.
\end{equation}
These $r^2$ directions give the equivalent representations
\begin{equation}
\label{eq:uf-DD-atomic}
 \mathsf{DD}_r=\left\{\sum_{z\in\mathcal V_r}\alpha_z zz^\top:
                     \alpha_z\ge0\right\},
\end{equation}
\begin{equation}
\label{eq:uf-DD-trace-atomic}
 \{T\in\mathsf{DD}_r:\operatorname{tr}T\le R\}
 =\operatorname{conv}\bigl(\{0\}\cup\{Rzz^\top:z\in\mathcal V_r\}\bigr).
\end{equation}
Normalizing the transformed directions $VLz$ gives an analogous convex
hull of zero and $r^2$ trace-$R$ atoms.
\begin{proposition}
\label{prop:dd-K-hull}
For $\mathcal K(V,L)$ in \eqref{eq:dd-local-K}, let
$a_z:=VLz/\|VLz\|$ and $A_z:=Ra_za_z^\top$ for $z\in\mathcal V_r$.
Then
\begin{equation}
\label{eq:dd-K-hull}
 \mathcal K(V,L)
 =\operatorname{conv}\bigl(\{0\}\cup\{A_z:z\in\mathcal V_r\}\bigr)
 \subseteq\mathcal D.
\end{equation}
\end{proposition}
\begin{proof}
We prove the two inclusions separately. Suppose first that
$X=\sum_z\alpha_zA_z$ with $\alpha_z\ge0$ and
$\sum_z\alpha_z\le1$. Set
$T=\sum_z R\alpha_z zz^\top/\|VLz\|^2$.
Then $T\in\mathsf{DD}_r$, $VLT L^\top V^\top=X$, and
$\tr(LTL^\top)=R\sum_z\alpha_z\le R$.
Conversely, express a feasible $T$ as $\sum_z\beta_z zz^\top$
using \eqref{eq:uf-DD-atomic}. Its lift is
$\sum_z(\beta_z\|VLz\|^2/R)A_z$, and the sum of these coefficients
is $\tr(LTL^\top)/R\le1$. This proves the reverse inclusion.
Finally, every atom is PSD with trace $R$, so the convex hull is
contained in $\mathcal D$.
\end{proof}

For $Z\in\mathbb S_{++}^r$, we use $\operatorname{chol}(Z)$ to
denote the unique upper triangular matrix $L$ with positive diagonal
such that $Z=LL^\top$. This is the reverse Cholesky convention
\cite[Theorem~6(ii) and Remark~1]{BujokSmoktunowiczBorowik2023}.
The factor depends continuously on $Z$, as follows from the smoothness
of the ordinary Cholesky map on the positive definite cone
\cite[Proposition~2]{Lin2019}. This continuity will allow the local
DD representation to persist when the primal matrix and spectral frame
are perturbed.

Given $V_k$ and $L_k$, the primal correction is
\begin{equation}
\label{eq:sb-DD-qp}
 X_{k+1}\in\operatorname*{argmin}_{X\in\mathcal K(V_k,L_k)}
             \mathcal J_{y_k}(X).
\end{equation}
The dual center is then updated directly. The complete iteration is
given in Algorithm~\ref{alg:sb-dd}.

\begin{algorithm}[!htbp]
\caption{Single-block local upper-triangular DD-QP}
\label{alg:sb-dd}
\begin{algorithmic}[1]
\Require $y_0\in\mathbb R^m$, $X_0\in\mathcal D$,
         working dimension $1\le r\le n$, $\rho>0$, and $\varepsilon>0$.
\For{$k=0,1,2,\ldots$}
    \State Compute an ordered top-$r$ spectral frame
           $V_k\in\operatorname{TopEig}_r(S(y_k))$.
    \State Set
           $L_k=\operatorname{chol}
           (V_k^\top X_kV_k+\varepsilon I_r)$.
    \State Solve the DD correction \eqref{eq:sb-DD-qp} for $X_{k+1}$.
    \State Set $y_{k+1}=y_k+\rho(\mathcal AX_{k+1}-b)$.
\EndFor
\end{algorithmic}
\end{algorithm}

The columns of $V_k$ are ordered by nonincreasing eigenvalue; any
orthonormal basis may be chosen within a repeated eigenspace. Each
iteration consists of one top-$r$ spectral computation and one convex
QP. The algorithm does not take the optimal rank as an input.
Its local guarantee permits any fixed $r\ge s$ and does not
assume a gap at the working rank $r$. The distinction between this
working dimension and the optimal rank is central to the exactness
argument below.

\paragraph{Coefficient-QP representation.}
Enumerate the directions in \eqref{eq:uf-DD-atoms} as
$z_1,\ldots,z_{r^2}$. Proposition~\ref{prop:dd-K-hull} gives
\begin{equation}
\label{eq:dd-weight-model}
    \mathcal K(V_k,L_k)
    =
    \left\{
        \sum_{\ell=1}^{r^2}\alpha_\ell A_{k,\ell}:
        \alpha\ge0,\;
        \mathbf1^\top\alpha\le1
    \right\} \quad \text{where} \quad  a_{k,\ell}
    :=
    \frac{V_kL_kz_\ell}{\|V_kL_kz_\ell\|},
    \,
    A_{k,\ell}
    :=
    R\,a_{k,\ell}a_{k,\ell}^\top.
\end{equation}
Let $D_k$ have columns $\mathcal A(A_{k,\ell})$ and define
$(\boldsymbol\ell_k)_\ell=\langle S(y_k),A_{k,\ell}\rangle$.
Then \eqref{eq:sb-DD-qp} is equivalently
\begin{equation}
\label{eq:dd-simplex-qp}
     X_{k+1}
    =
    \sum_{\ell=1}^{r^2}(\alpha_k)_\ell A_{k,\ell} \quad \text{where} \quad \alpha_k
    \in
    \operatorname*{argmin}_{\alpha\ge0,\;\mathbf1^\top\alpha\le1}
    \left\{
        \frac{\rho}{2}\|D_k\alpha-b\|^2
        -\boldsymbol\ell_k^\top\alpha
    \right\}.
\end{equation}
The Hessian is $\rho D_k^\top D_k\succeq0$, and the constraints
form a simplex-type polytope. Thus no reduced PSD constraint is
present. The atomic coefficients need not be unique, even when the
matrix that they represent is unique.

For the local analysis, let $s=\operatorname{rank}X_\star$,
$\sigma_\star=\lambda_{s}(X_\star)>0$, and let
$\gamma_\star>0$ denote the inactive dual-slack spectral gap implied by
strict complementarity. Define
\begin{equation}
\label{eq:sb-Lsp}
    L_{\mathrm{sp}}
    :=
    \frac{2R\|\mathcal A\|^2}{\gamma_\star}.
\end{equation}
The local model-error argument in Lemma~\ref{lem:dd-model-error}
connects this spectral quantity to the error at the computed trial.
The following theorem states the resulting convergence guarantee;
its proof, including joint neighborhood invariance, is given in
Section~\ref{sec:dd-linear}.

\begin{theorem}[Local linear convergence of the DD-QP algorithm]
\label{thm:uf-DD}
Suppose Assumption~\ref{ass:sc} holds at an optimal pair
$(X_\star,y_\star)$, and $X_\star$ is
the unique primal optimum and
$1\le s:=\operatorname{rank}X_\star\le r$ with $s<n$.
Suppose Assumption~\ref{ass:qg}\textup{(ii)} holds with modulus
$\mu>0$ and radius $r_{\mathrm{QG}}>0$.
Choose $0<\varepsilon\le\sigma_\star/(4\sqrt r)$ and $2\rho L_{\mathrm{sp}}<1$.
Then there exist $\delta_y,\delta_X>0$ such that, whenever
$$
\|y_0-y_\star\|\le\delta_y, \quad  X_0\in\mathcal D, \quad \|X_0-X_\star\|_F\le\delta_X,
$$
Algorithm~\ref{alg:sb-dd}, with
exact spectral computations and QP solves, is well defined and remains
in this local neighborhood. Moreover, setting $d_k:=\operatorname{dist}(y_k,\mathcal Y^*)$ and
$q:=(1+\rho\mu)^{-1/2}<1$,
the following hold for every $k\ge0$:
\begin{enumerate}[label=\textup{(\roman*)}]
\item The DD-QP solution coincides with the solution of the full
$s$-dimensional active-space semidefinite correction; in
particular, $\operatorname{rank}X_{k+1}=s$.

\item The dual distance contracts linearly:
\begin{equation}
\label{eq:uf-DD-rate}
    d_{k+1}\le qd_k.
\end{equation}

\item There exists $y_\infty\in\mathcal Y^*$ such that
\begin{equation}
\label{eq:dd-dual-limit-rate}
    \|y_k-y_\infty\|
    \le
    \frac{2d_0}{1-q}q^k.
\end{equation}

\item For some constant $L_X>0$ independent of $k$,
\begin{equation}
\label{eq:uf-local-residuals}
    \|X_{k+1}-X_\star\|_F
    \le L_Xd_0q^k,
    \qquad
    \|\mathcal AX_{k+1}-b\|
    \le\frac{2d_0}{\rho}q^k, \qquad F(y_{k+1})-f^*
    \le
    \frac{d_0^2}{2\rho}q^{2k}.
\end{equation}
\end{enumerate}
\end{theorem}

\begin{remark}[Local equivalence to the active spectral model]
\label{rem:dd-active-equivalence}
The principal local property is not simply that the DD model has a
small approximation error. Rather, its optimal correction matrix is
identical to that of the full active-space semidefinite problem.
To make the comparison precise, let $V_{k,s}$ consist of the
first $s$ columns of $V_k$, and define
\[
    \mathcal D_{s}(y_k)
    =
    \left\{
        V_{k,s}WV_{k,s}^\top:
        W\succeq0,\;
        \operatorname{tr}W\le R
    \right\}.
\]
Then, throughout the local regime,
\[
    X_{k+1}
    =
    \operatorname*{argmin}_{X\in\mathcal D_{s}(y_k)}
    \mathcal J_{y_k}(X).
\]
Hence the dual update is the proximal step for the full active
spectral model
$m_k^{\mathrm{act}}(y)=b^\top y+
R[\lambda_{\max}(V_{k,s}^\top S(y)V_{k,s})]_+$.
Theorem~\ref{thm:dd-exactness} establishes this equality of optimal
corrections even for $r>s$. The comparison is with the complete
$s$-dimensional \emph{active} problem, not the complete
$r$-dimensional working problem, and does not assert equality of the
two feasible domains.
\end{remark}

\section{A hybrid algorithm for multi-cone problems}
\label{sec:concrete-hybrid}

The single-block construction separates spectral approximation from
within-subspace correction. We first illustrate how this construction
can leave a stationary state of a factorized augmented Lagrangian.
We then apply the same distinction to heterogeneous conic problems:
blocks with inexpensive projections are represented exactly, while
large PSD blocks use the models of Section~\ref{sec:unified}.
The models are constructed blockwise, and their coefficients are
optimized jointly through the shared affine constraints.

\begin{figure}[tbp]
\centering
\includegraphics[width=0.85\linewidth]{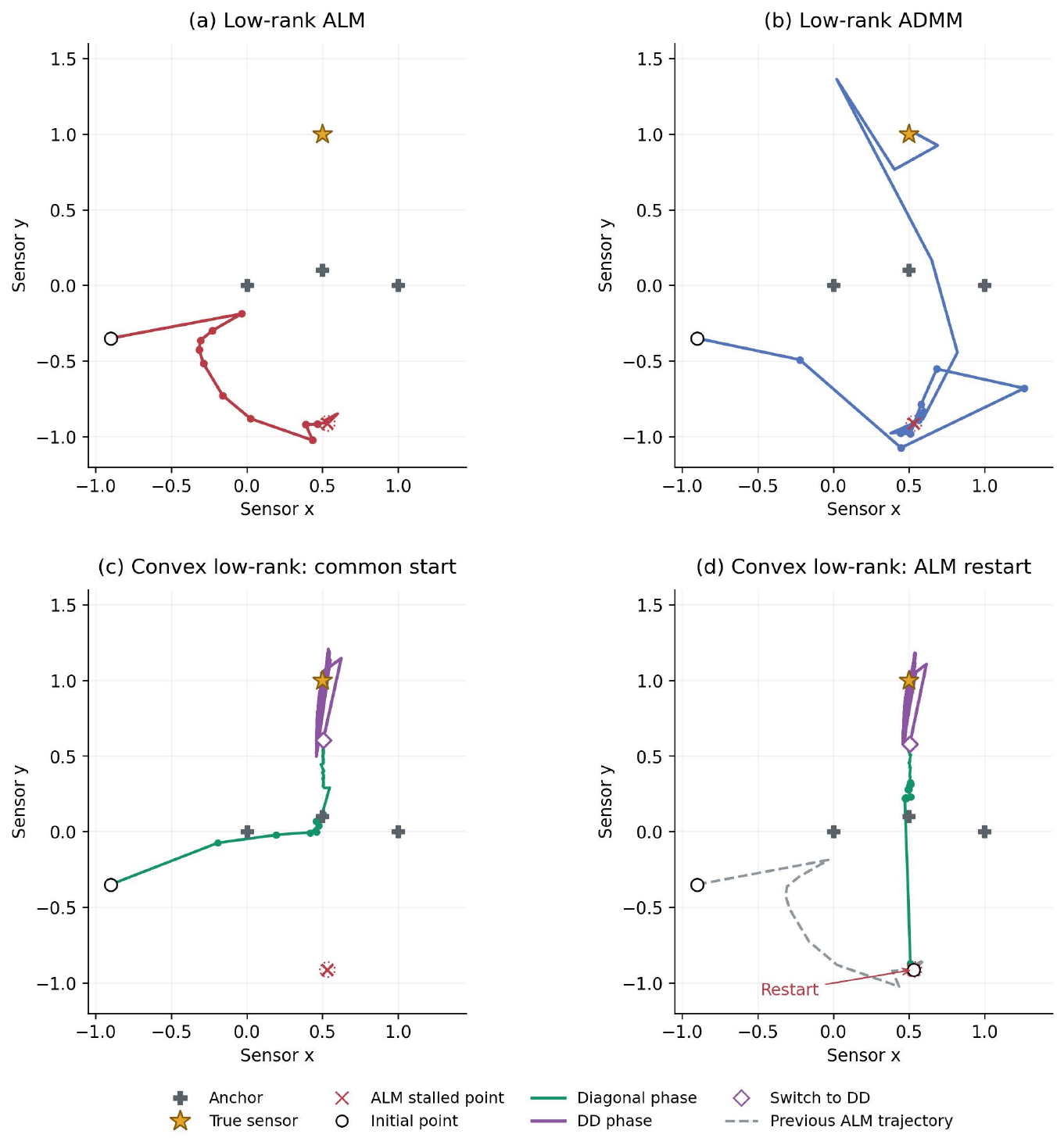}
\caption{Avoiding and escaping a bad critical point in the
sensor-localization example.
(a), (c) From the same initial matrix, nonconvex low-rank ALM
stalls at an infeasible configuration, whereas the convex
low-rank method progresses toward the global solution.
(b) Low-rank ADMM escapes after remaining near the bad critical
point.
(d) Restarted at the stalled ALM matrix with its multiplier
reset to zero, the convex low-rank method leaves the region
in its first accepted outer update.
Green and purple indicate the diagonal and DD phases,
respectively; diamonds mark the switch to DD.
The gray dashed curve shows the preceding ALM trajectory.}
\label{fig:convex-rank-escape}
\end{figure}

\subsection{Avoiding and escaping a bad critical point}
\label{sec:rank-escape-illustration}

Before turning to the multi-cone extension, we illustrate how
the convex low-rank method avoids and escapes a bad critical
point in a sensor-localization example inspired by
\cite[Section~2.3]{LoRADS}.
Consider three known anchors $a_1,a_2,a_3\in\mathbb R^2$ and
a sensor with unknown position $p_\star\in\mathbb R^2$.
Given the squared distances $d_i^2=\|a_i-p_\star\|^2$,
the associated lifted feasibility problem is
\begin{equation}
\label{eq:rank-escape-toy}
  \min_{X\succeq0}\;0
  \quad\text{subject to}\quad
  X_{1:2,1:2}=I_2,\qquad
  \begin{bmatrix}a_i\\-1\end{bmatrix}^{\!\top}
  X\begin{bmatrix}a_i\\-1\end{bmatrix}
  =d_i^2,\quad i=1,2,3.
\end{equation}
For the chosen geometry, the unique feasible matrix is
\[
  X_\star=
  \begin{bmatrix}
    I_2 & p_\star\\
    p_\star^\top & \|p_\star\|^2
  \end{bmatrix},
\]
which has rank two.
We plot the recovered sensor coordinates $X_{1:2,3}$.
Writing the equality constraints as
$\mathcal A_{\rm ex}X=b_{\rm ex}$, we measure feasibility by
the normalized residual
$\|\mathcal A_{\rm ex}X-b_{\rm ex}\|/(1+\|b_{\rm ex}\|)$.

We compare three methods.
The nonconvex low-rank ALM uses the factorization $X=UU^\top$
with $U\in\mathbb R^{3\times2}$ and solves its inner problems
by L-BFGS-B.
Its penalty parameter starts at one and increases by a factor
of $1.2$ at each outer iteration.
We save the stalled matrix after $100$ outer iterations.
The LoRADS-style low-rank ADMM uses two split factors in
$\mathbb R^{3\times2}$, with fixed penalty and coupling
parameters $\rho=\gamma=1$.

Our convex low-rank method uses $r=2$ spectral directions and
trace radius $R=4$.
It starts with diagonal coefficient-QP corrections with
$\rho=1$ and switches to the DD model when the normalized
feasibility residual at an accepted center falls below
$\tau=0.1$.
The DD phase uses $\rho_{\rm DD}=0.01$ and
$\epsilon=10^{-3}$.
The convex runs terminate when the normalized feasibility
residual reaches $10^{-6}$.

Panels~(a) and~(c) of Figure~\ref{fig:convex-rank-escape}
compare low-rank ALM and our method from the same initial
matrix.
The fixed-width factorized ALM approaches a bad critical
point and stalls at an infeasible configuration.
The convex low-rank method, in contrast, avoids this region
and progresses toward the global solution.
This behavior illustrates the flexibility retained by the
convex matrix formulation: although each correction uses
only two new spectral directions, the aggregate matrix can
increase in rank and access directions beyond the current
factor support.

Panels~(b) and~(d) examine escape from the stalled region.
The low-rank ADMM initially remains near the bad critical
point before escaping and follows an indirect path toward
the solution.
For the restart in panel~(d), we initialize the convex
low-rank method at the exact matrix where ALM stalled and
reset the multiplier to zero.
Its first accepted outer update leaves the stalled region,
after which the diagonal and DD corrections drive the
iterates toward the global solution.
Together, these comparisons illustrate both avoidance of
the factor-induced trap from the common initialization and
escape after a restart at the stalled matrix.
The comparison concerns the behavior of the trajectories;
the inner computational cost per outer update differs
across methods.

\subsection{Multi-cone formulation and blockwise models}
\label{sec:ca-models}

Write $X=((x_i)_{i\in\mathcal E},(X_j)_{j\in\mathcal L})$ for the
product primal variable. We consider the conic optimization problem
\begin{equation}
\label{eq:hybrid-primal}
\begin{aligned}
    \max_{X}\quad
    &\langle C,X\rangle
    :=
    \sum_{i\in\mathcal E}\langle C_i,x_i\rangle
    +
    \sum_{j\in\mathcal L}\langle C_j,X_j\rangle\\
    \text{s.t.}\quad
    &\mathcal AX
    :=
    \sum_{i\in\mathcal E}\mathcal A_i x_i
    +
    \sum_{j\in\mathcal L}\mathcal A_jX_j
    =b,\\
    &x_i\in K_i,\quad i\in\mathcal E,\qquad
    X_j\succeq0,\quad j\in\mathcal L.
\end{aligned}
\end{equation}
Here $\mathcal E$ indexes closed convex cones $K_i$ with inexpensive
projections, such as nonnegative orthants, second-order cones, and
sufficiently small PSD cones. The set $\mathcal L$ indexes the large
PSD blocks to be treated by spectral models. This partition is a
computational choice: it determines which blocks are approximated,
not which affine constraints are retained.

As in the single-block setting, assume finite, attained primal and dual
optimal values with common value $f^*$. For a primal optimum $X^*$,
choose $R_i>\|x_i^*\|$ for $i\in\mathcal E$ and
$R_j>\operatorname{tr}X_j^*$ for $j\in\mathcal L$, and set
\begin{equation}
\label{eq:ca-sections}
    \mathcal D_i
    =
    K_i\cap\{x:\|x\|\le R_i\},
    \qquad
    \mathcal D_j
    =
    \{X\succeq0:\operatorname{tr}X\le R_j\},
    \qquad
    \mathcal D
    =
    \prod_{\ell}\mathcal D_\ell.
\end{equation}
For each block, let $S_\ell(y)=C_\ell-\mathcal A_\ell^*y$.
The dual cone condition is $S_\ell(y)\in K_\ell^\circ$, where
$K_\ell^\circ$ is the polar cone and $K_j=\mathbb S_+^{n_j}$ for
$j\in\mathcal L$. The exact penalty associated with \eqref{eq:hybrid-primal} is
\begin{equation}
\label{eq:ca-F}
    F(y)
    =
    b^\top y
    +
    \sum_{i\in\mathcal E}
        R_i\|\Pi_{K_i}(S_i(y))\|
    +
    \sum_{j\in\mathcal L}
        R_j[\lambda_{\max}(S_j(y))]_+.
\end{equation}
The strict radii give the same exact-penalty property as before:
$\min F=f^*$, and $\mathcal Y^*:=\operatorname*{argmin}F$ is the
dual optimal set. The compact product domain will also allow the
single-block support-model estimates to be used without changing
their form.

For any product model
$\mathcal K=\prod_\ell\mathcal K_\ell\subseteq\mathcal D$, define the
common quadratic correction objective
\begin{equation}
\label{eq:ca-objective}
    \mathcal J_y(X)
    :=
    \frac{\rho}{2}\|\mathcal AX-b\|^2
    -
    \sum_\ell\langle S_\ell(y),X_\ell\rangle.
\end{equation}
Given an exact correction
\begin{equation}
\label{eq:ca-common-correction}
    \widehat X
    \in
    \operatorname*{argmin}_{X\in\mathcal K}
    \mathcal J_y(X),
\end{equation}
the associated dual trial point is
\begin{equation}
\label{eq:ca-common-dual}
    \widehat y
    =
    y+\rho(\mathcal A\widehat X-b).
\end{equation}
The only coupling in this objective is through $\mathcal AX-b$.
This permits blockwise model construction, but not independent
minimization of the block corrections. We next specify the product
models used in the two phases.

\paragraph{Diagonal product model.}
Choose $r_j^{\mathrm d}\in\{1,\ldots,n_j\}$ for each
$j\in\mathcal L$.
At accepted center $y_k$, let $X_{k,0}=X_k$ and $y_{k,0}=y_k$.
At inner iteration $i$, for each $j\in\mathcal L$, compute
\[
    V_{j,k,i}
    =
    \operatorname{TopEig}_{r_j^{\mathrm d}}
    \bigl(S_j(y_{k,i})\bigr),
\]
and define
\begin{equation}
\label{eq:ca-diagonal-block}
    \mathcal K_{j,k,i}^{\mathrm d}
    =
    \left\{
        \beta_jX_{j,k,i}
        +
        R_jV_{j,k,i}\operatorname{Diag}(w_j)V_{j,k,i}^\top:
        \beta_j\ge0,\;
        w_j\ge0,\;
        \beta_j+\mathbf1^\top w_j\le1
    \right\}.
\end{equation}
The complete diagonal model is
\begin{equation}
\label{eq:ca-diagonal-product}
    \mathcal K_{k,i}^{\mathrm d}
    =
    \prod_{\ell\in\mathcal E}\mathcal D_\ell
    \times
    \prod_{j\in\mathcal L}\mathcal K_{j,k,i}^{\mathrm d}.
\end{equation}
Its joint correction and trial point are
\begin{equation}
\label{eq:ca-diagonal-correction}
    X_{k,i+1}
    \in
    \operatorname*{argmin}_{X\in\mathcal K_{k,i}^{\mathrm d}}
    \mathcal J_{y_k}(X),\qquad
    y_{k,i+1}
    =
    y_k+\rho(\mathcal AX_{k,i+1}-b).
\end{equation}
As in the single-block algorithm, the center $y_k$ is fixed during
the entire refinement loop; only the product model changes.

Let
\[
    m_{k,i}^{\mathrm d}(y)
    =
    b^\top y
    +
    \sum_{\ell\in\mathcal E}
        \sigma_{\mathcal D_\ell}(S_\ell(y))
    +
    \sum_{j\in\mathcal L}
        \sigma_{\mathcal K_{j,k,i}^{\mathrm d}}(S_j(y)).
\]
The predicted reduction and model error are
\begin{equation}
\label{eq:ca-diagonal-metrics}
    \Delta_{k,i}
    =
    F(y_k)-m_{k,i}^{\mathrm d}(y_{k,i+1}),
    \qquad
    e_{k,i}
    =
    F(y_{k,i+1})-m_{k,i}^{\mathrm d}(y_{k,i+1}).
\end{equation}
We accept the trial whenever
\begin{equation}
\label{eq:ca-diagonal-accept}
    e_{k,i}\le\frac{\Delta_{k,i}}{2}
    \qquad\text{or}\qquad
    e_{k,i}\le\eta_{\mathrm{pre}}.
\end{equation}
On rejection, the center is retained. Each large block keeps its new
primal output as an aggregate and uses the spectrum at the common
trial multiplier to generate the next model. The exact blocks retain
their complete sets throughout.

\paragraph{DD product model.}
In the local phase, the large blocks instead use primal-adapted DD
coordinates. For the current center $y_k$ and accepted primal blocks
$X_{j,k}$, compute
\begin{equation}
\label{eq:ca-dd-frame}
    V_{j,k}
    \in
    \operatorname{TopEig}_{r_j}\bigl(S_j(y_k)\bigr),
    \qquad
    L_{j,k}
    =
    \operatorname{chol}
    \left(
        V_{j,k}^\top X_{j,k}V_{j,k}
        +\varepsilon_jI
    \right),
\end{equation}
where $\operatorname{chol}(Z)$ is the upper triangular matrix with
positive diagonal satisfying
$Z=\operatorname{chol}(Z)\operatorname{chol}(Z)^\top$.
Define
\begin{equation}
\label{eq:ca-dd-block}
    \mathcal K_{j,k}
    =
    \left\{
        V_{j,k}L_{j,k}T_jL_{j,k}^\top V_{j,k}^\top:
        T_j\in\mathsf{DD}_{r_j},\;
        \operatorname{tr}(L_{j,k}T_jL_{j,k}^\top)\le R_j
    \right\}.
\end{equation}
The joint DD model is
\begin{equation}
\label{eq:ca-dd-product}
    \mathcal K_k^{\mathrm{DD}}
    =
    \prod_{\ell\in\mathcal E}\mathcal D_\ell
    \times
    \prod_{j\in\mathcal L}\mathcal K_{j,k}.
\end{equation}
The DD phase performs the direct joint correction
\begin{equation}
\label{eq:ca-dd-correction}
    X_{k+1}
    \in
    \operatorname*{argmin}_{X\in\mathcal K_k^{\mathrm{DD}}}
    \mathcal J_{y_k}(X),\qquad
    y_{k+1}
    =
    y_k+\rho(\mathcal AX_{k+1}-b).
\end{equation}
Unlike the diagonal phase, this phase uses one joint correction per
center update and has no inner acceptance loop.

\paragraph{Numerical solution of the joint correction.}
\label{par:ca-joint-computation}
Using the coefficient representations of Models~2 and~3, both product
corrections become convex quadratic conic subproblems in the retained
variables $x_i$ and the spectral coefficients. Their feasible sets
in these variables are Cartesian products of the sections
$\mathcal D_i$ and simplex-type coefficient sets. Projection onto
$\mathcal D_i$ is obtained by projecting onto $K_i$ and, if necessary,
rescaling to radius $R_i$; the coefficient sets admit simplex-type
projections. Thus the joint subproblems can be solved numerically by
projected-gradient methods, such as a safeguarded projected
Barzilai--Borwein method. The gradient retains the coupling through
$\mathcal AX-b$, even though these projections are blockwise.
The convergence analysis assumes exact minimization of each joint
subproblem and counts one such minimization as one model solve;
it does not count the numerical iterations used to obtain that
correction.

\subsection{The hybrid diagonal-to-DD algorithm}
\label{sec:ca-outer}

The hybrid begins with the diagonal algorithm and switches permanently
to the direct DD iteration. Let $\Delta_k^{\mathrm{acc}}$ be the
predicted reduction of the accepted diagonal trial at iteration $k$.
The practical switching rule is
\begin{equation}
\label{eq:ca-switch}
    \Delta_k^{\mathrm{acc}}
    \le\tau_{\mathrm{sw}}
    \qquad\text{or}\qquad
    k+1\ge K_{\mathrm{pre}},
\end{equation}
where $\tau_{\mathrm{sw}}>0$ and $K_{\mathrm{pre}}<\infty$ are
user-specified warm-start parameters. The first condition detects
small predicted progress, and the second bounds the duration of the
warm start. Neither condition certifies that the primal matrices and
dual center lie in the neighborhood required by the DD theorem.
Accordingly, the local guarantee below is conditional on the switching
state. Without that condition, the unsafeguarded DD phase is not
covered by a global convergence result.

\begin{algorithm}[!htbp]
\caption{Hybrid multi-cone algorithm: diagonal warm start and DD local phase}
\label{alg:ca-outer}
\small
\begin{algorithmic}[1]
\Require $X_0\in\mathcal D$, $y_0\in\mathbb R^m$, $\rho>0$,
         diagonal ranks $r_j^{\mathrm d}\in\{1,\ldots,n_j\}$
         for $j\in\mathcal L$, DD ranks $\{r_j\}$,
         regularizations $\varepsilon_j>0$, all block radii $\{R_\ell\}$,
         and warm-start parameters
         $\eta_{\mathrm{pre}},\tau_{\mathrm{sw}}>0$ and $1\le K_{\mathrm{pre}}<\infty$.
\State Set $\mathrm{phase}=\mathrm{diag}$.
\For{$k=0,1,2,\ldots$}
    \If{$\mathrm{phase}=\mathrm{diag}$}
        \State Initialize $(X_{k,0},y_{k,0})=(X_k,y_k)$.
        \For{$i=0,1,2,\ldots$}
            \State Construct the joint diagonal model
                   $\mathcal K_{k,i}^{\mathrm d}$.
            \State Solve the joint correction
                   \eqref{eq:ca-diagonal-correction}.
            \State Compute $(\Delta_{k,i},e_{k,i})$.
            \If{\eqref{eq:ca-diagonal-accept} holds}
                \State Accept
                $(X_{k+1},y_{k+1})
                =(X_{k,i+1},y_{k,i+1})$
                and set
                $\Delta_k^{\mathrm{acc}}=\Delta_{k,i}$.
                \State \textbf{break}
            \EndIf
        \EndFor
        \If{\eqref{eq:ca-switch} holds}
            \State Set $\mathrm{phase}=\mathrm{DD}$.
        \EndIf
    \Else
        \State Construct the joint DD model
               $\mathcal K_k^{\mathrm{DD}}$.
        \State Solve the joint DD correction
               \eqref{eq:ca-dd-correction}.
    \EndIf
\EndFor
\end{algorithmic}
\end{algorithm}

The large-block coefficient dimension changes from $O(r_j^{\mathrm d})$
in the diagonal phase to $O(r_j^2)$ in the DD phase. The former pays for
model refinement, whereas the latter uses the richer model in one
direct correction. In both phases, the exact cone sets are unchanged
and all blocks are optimized against the same residual $\mathcal AX-b$.
Thus the switch changes the approximation of the large PSD blocks,
not the coupling between them.

\paragraph{Convergence guarantees.}
The key connection to the common analysis is an additive decomposition
of model error. For $m(y)=b^\top y+\sigma_{\mathcal K}(S(y))$,
we have
\begin{equation}
\label{eq:ca-error-decomposition}
 F(y)-m(y)
 =
 \sum_{j\in\mathcal L}
 \left[
   \sigma_{\mathcal D_j}(S_j(y))
   -\sigma_{\mathcal K_j}(S_j(y))
 \right],
\end{equation}
since $\mathcal K_i=\mathcal D_i$ for every $i\in\mathcal E$.
The exact blocks therefore introduce no approximation error, while
the large-block spectral errors add at the same trial multiplier.
This identity permits both phases to use the common analysis in
Section~\ref{sec:unified-convergence}. For the improved diagonal bound,
\eqref{eq:uf-QG-global} is understood for the complete penalty
\eqref{eq:ca-F} on a relevant sublevel containing $y_0$. The local
DD guarantee uses the following additional geometry.

\begin{assumption}
\label{ass:ca-local}
There is an optimal pair $(X_\star,y_\star)$ with
$X_\star\in\mathcal D$ satisfying the following conditions.

\begin{enumerate}[label=\textup{(\roman*)}]
\item
The large PSD blocks are uniquely determined among primal optimal
solutions in $\mathcal D$: every such solution
$X=((x_i)_{i\in\mathcal E},(X_j)_{j\in\mathcal L})$
satisfies $X_j=X_{j,\star}$ for all $j\in\mathcal L$.

\item
For every $j\in\mathcal L$, let
$Z_{j,\star}:=-S_j(y_\star)$ and
$s_j:=\operatorname{rank}X_{j,\star}$.
Then
\[
    1\le s_j<n_j,\qquad
    X_{j,\star}Z_{j,\star}=0,\qquad
    X_{j,\star}+Z_{j,\star}\succ0.
\]

\item
There exist $\mu,\delta>0$ such that the complete penalty satisfies
\[
    F(y)-f^*
    \ge\frac{\mu}{2}\operatorname{dist}^2(y,\mathcal Y^*)
    \qquad\text{whenever }\|y-y_\star\|\le\delta.
\]
\end{enumerate}
\end{assumption}

Ding and Udell \cite[Sections~2--3 and Remark~4]{ding2023strict}
develop an error-bound framework based on strict complementarity
and complementary faces for nonnegative orthants, second-order
cones, positive semidefinite cones, and their finite products.
Here, quadratic growth of the complete penalty is imposed
explicitly in Assumption~\ref{ass:ca-local}\textup{(iii)}.

For the local DD phase, let
$\sigma_j:=\lambda_{s_j}(X_{j,\star})>0$ and let $\gamma_j>0$
be the smallest eigenvalue of $Z_{j,\star}$ on
$(\operatorname{range}X_{j,\star})^\perp$. Define
\begin{equation}
\label{eq:uf-Lmix}
 L_{\mathrm{mix}}
 :=
 2\sum_{j\in\mathcal L}
 \frac{R_j\|\mathcal A_j\|^2}{\gamma_j},
\end{equation}
and choose
\[
 s_j\le r_j\le n_j,\qquad
 0<\varepsilon_j\le\frac{\sigma_j}{4\sqrt{r_j}}
 \quad(j\in\mathcal L),\qquad
 2\rho L_{\mathrm{mix}}<1.
\]

\begin{theorem}[Multi-cone convergence guarantees]
\label{thm:ca-convergence}
Under the standing solution and strict-radius assumptions for
\eqref{eq:hybrid-primal}, consider Algorithm~\ref{alg:ca-outer} with
exact joint corrections and spectral oracles. Count every joint
correction, including a rejected trial, as one model solve.
\begin{enumerate}[label=\textup{(\roman*)}]
\item \emph{Diagonal phase.}
With switching disabled and $\eta_{\mathrm{pre}}=\eta>0$, every
refinement loop terminates finitely. For the accepted averages
$\bar X_K=K^{-1}\sum_{k=1}^KX_k$ and
$\bar y_K=K^{-1}\sum_{k=1}^Ky_k$, there is a constant $\Gamma>0$,
independent of $K$ and $\eta$, such that
\begin{equation}
\label{eq:ca-diagonal-rate}
 \max\left\{
 F(\bar y_K)-f^*,\
 \|\mathcal A\bar X_K-b\|,\
 |\langle C,\bar X_K\rangle-f^*|
 \right\}
 \le\frac{\Gamma}{K}+2\eta.
\end{equation}
Taking $\eta=\epsilon/4$ attains all three errors at most $\epsilon$
in $O(\epsilon^{-2})$ model solves. Under the relevant-sublevel
quadratic-growth condition above, a suitable fixed
$\eta=\Theta(\epsilon)$ attains a current-center penalty gap at most
$\epsilon$ in $O(\epsilon^{-1})$ model solves.

\item \emph{Local DD phase.}
Under Assumption~\ref{ass:ca-local} and the local parameter choices
above, there is an invariant joint neighborhood of $y_\star$ and
$\{X_{j,\star}\}_{j\in\mathcal L}$. If the switching state at
$k_{\mathrm{sw}}$ lies in this neighborhood, every subsequent
DD correction has the same minimizer set as the full active-space
product correction and induces a unique dual update satisfying
\begin{equation}
\label{eq:ca-dd-linear-rate}
 \operatorname{dist}(y_{k+1},\mathcal Y^*)
 \le(1+\rho\mu)^{-1/2}
 \operatorname{dist}(y_k,\mathcal Y^*)
 \qquad(k\ge k_{\mathrm{sw}}).
\end{equation}
The dual iterates converge R-linearly to an optimum, and the equality
residuals converge R-linearly to zero. Every new large-block output
$X_{j,k+1}$ has rank $s_j$ and converges to $X_{j,\star}$.
Dual distance $\epsilon$ is attained in
$N_{\mathrm{pre}}+O(\log(1/\epsilon))$ total model solves, where
$N_{\mathrm{pre}}$ counts all corrections before the switch.
\end{enumerate}
\end{theorem}

\section{A unified framework for convergence analysis}
\label{sec:unified-convergence}

We now establish the estimates that underlie the diagonal and DD
guarantees. The common question is how accurately a reduced support
model must approximate the exact penalty in order for its correction
to make progress. This question can be studied on a compact convex
primal domain, without using any particular spectral representation.

The analysis proceeds in three stages. We first relate primal correction
optimality to a dual proximal step and derive a primal--dual comparison
inequality. We then show how the mixed relative--absolute accuracy test
gives averaged guarantees, and how quadratic growth strengthens these
to current-iterate bounds. Finally, we replace the fixed error allowance
by quadratic model accuracy and obtain a linear convergence result.
Throughout this section, $k$ counts completed center updates. The cost
of obtaining the required accuracy is not assumed away: it is analyzed
for the diagonal model in Section~\ref{sec:global-analysis} and for
the DD model in Section~\ref{sec:local-analysis}.

\subsection{Common correction and basic estimates}
\label{subsec:uc-models}
\label{subsec:uc-sdp}

Let $\mathcal D$ be a nonempty compact convex set in a finite-dimensional
Euclidean space. Consider the primal problem
$\max\{\langle C,X\rangle:\mathcal AX=b,\ X\in\mathcal D\}$,
and define
\begin{equation}
\label{eq:uc-saddle-representation}
 \mathscr L(X,y):=\langle C,X\rangle+\langle y,b-\mathcal AX\rangle,
 \qquad
 F(y):=\max_{X\in\mathcal D}\mathscr L(X,y).
\end{equation}
We assume that the primal optimal value and $\min F$ are finite,
attained, and equal to $f^*$. Write $\mathcal Y^*:=\argmin F$.
The function $F$ is finite and convex, and $\mathcal Y^*$ is nonempty,
closed, and convex.

For a nonempty compact set $\mathcal K$, its support function is
$\sigma_{\mathcal K}(H):=\max_{X\in\mathcal K}\langle H,X\rangle$.
At center $y_k$, let $\mathcal K_k\subseteq\mathcal D$ be a nonempty
compact convex model, and set
\begin{equation}
\label{eq:uc-sdp-model}
 m_k(y):=\max_{X\in\mathcal K_k}\mathscr L(X,y)
       =b^\top y+\sigma_{\mathcal K_k}(C-\mathcal A^*y)
       \le F(y).
\end{equation}
For a fixed $\rho>0$, the exact correction and its dual update are
\begin{equation}
\label{eq:uc-sdp-correction}
\begin{aligned}
 X_{k+1}&\in\argmin_{X\in\mathcal K_k}\mathcal J_{y_k}(X),
 &\mathcal J_y(X)&:=\frac{\rho}{2}\|\mathcal AX-b\|^2
                     -\langle C-\mathcal A^*y,X\rangle,\\
 y_{k+1}&=y_k+\rho(\mathcal AX_{k+1}-b).
\end{aligned}
\end{equation}
Compactness guarantees existence of a correction. The model may depend
on previous outputs; it need not be nested with earlier models or
interpolate $F$ at the center. We index its primal output by the
completed dual update: $X_{k+1}$ is associated with
$y_k\mapsto y_{k+1}$.

Write $s_k:=y_{k+1}-y_k$ and define
\begin{equation}
\label{eq:uc-quantities}
\begin{aligned}
 e_k&:=F(y_{k+1})-m_k(y_{k+1}),
 &\Delta_k&:=F(y_k)-m_k(y_{k+1}),\\
 h_k&:=F(y_k)-f^*,
 &d_k&:=\dist(y_k,\mathcal Y^*).
\end{aligned}
\end{equation}
Thus $e_k$ measures the error at the computed update, whereas
$\Delta_k$ is the predicted decrease before subtracting the proximal
quadratic. Their difference is the actual decrease,
$h_k-h_{k+1}=\Delta_k-e_k$.

The following lemma connects the primal correction with the dual
support model and provides the comparison inequality used in our
convergence analysis. The support and proximal identities are standard
in spectral bundle methods; see \cite{DingGrimmer2023}.
We include a short proof for general compact convex models.

\begin{lemma}[Support corrections and proximal comparison]
\label{lem:uc-sdp-bridge}
\label{lem:uc-prox}
Every exact correction \eqref{eq:uc-sdp-correction} satisfies
\begin{equation}
\label{eq:uc-sdp-support-prox}
 m_k(y_{k+1})=\mathscr L(X_{k+1},y_{k+1}),
 \qquad
 b-\mathcal AX_{k+1}=-s_k/\rho\in\partial m_k(y_{k+1}).
\end{equation}
Its dual update is the unique proximal minimizer
\begin{equation}
\label{eq:uc-prox-step}
 y_{k+1}=\argmin_{y\in\mathbb R^m}
 \left\{m_k(y)+\frac{\|y-y_k\|^2}{2\rho}\right\}.
\end{equation}
Moreover,
\begin{equation}
\label{eq:uc-predicted-decrease}
 e_k\ge0,\qquad
 \Delta_k\ge\frac{\|s_k\|^2}{\rho},\qquad
 h_k-h_{k+1}=\Delta_k-e_k.
\end{equation}
For every $X\in\mathcal D$ and $y\in\mathbb R^m$,
\begin{equation}
\label{eq:uc-primal-dual-comparison}
 \mathscr L(X,y_{k+1})-\mathscr L(X_{k+1},y)
 \le e_k+
 \frac{\|y_k-y\|^2-\|y_{k+1}-y\|^2-\|s_k\|^2}{2\rho}.
\end{equation}
Consequently,
\begin{equation}
\label{eq:uc-three-point}
 F(y_{k+1})-F(y)
 \le e_k+
 \frac{\|y_k-y\|^2-\|y_{k+1}-y\|^2-\|s_k\|^2}{2\rho}.
\end{equation}
\end{lemma}

\begin{proof}
Since
$\nabla\mathcal J_{y_k}(X_{k+1})
=-(C-\mathcal A^*y_{k+1})$,
first-order optimality implies that $X_{k+1}$ maximizes
$\mathscr L(\cdot,y_{k+1})$ over $\mathcal K_k$.
This proves the support identity. For every $y\in\mathbb R^m$,
we then have
\[
 m_k(y)\ge\mathscr L(X_{k+1},y)
 =m_k(y_{k+1})-\frac{\langle s_k,y-y_{k+1}\rangle}{\rho}.
\]
Thus $-s_k/\rho\in\partial m_k(y_{k+1})$, which is precisely
the optimality condition for the strongly convex problem
\eqref{eq:uc-prox-step}. Taking $y=y_k$ in the above inequality
and using $m_k\le F$ gives
$\Delta_k\ge\|s_k\|^2/\rho$.
The remaining relations in \eqref{eq:uc-predicted-decrease}
follow from $m_k\le F$ and the definitions.

Next, for $X\in\mathcal D$ and $y\in\mathbb R^m$, split
\[
\begin{aligned}
 \mathscr L(X,y_{k+1})-\mathscr L(X_{k+1},y)
 ={}&\mathscr L(X,y_{k+1})-\mathscr L(X_{k+1},y_{k+1})\\
 &+\mathscr L(X_{k+1},y_{k+1})-\mathscr L(X_{k+1},y).
\end{aligned}
\]
The support identity bounds the first difference by
\[
 \mathscr L(X,y_{k+1})-\mathscr L(X_{k+1},y_{k+1})
 \le F(y_{k+1})-m_k(y_{k+1})=e_k.
\]
For the second difference, affine dependence on the dual argument and
$b-\mathcal AX_{k+1}=-s_k/\rho$ give
\[
\begin{aligned}
 \mathscr L(X_{k+1},y_{k+1})-\mathscr L(X_{k+1},y)
 &=\langle y_{k+1}-y,b-\mathcal AX_{k+1}\rangle\\
 &=-\frac{\langle s_k,y_{k+1}-y\rangle}{\rho}.
\end{aligned}
\]
Adding these estimates yields
\[
 \mathscr L(X,y_{k+1})-\mathscr L(X_{k+1},y)
 \le e_k-\frac{\langle s_k,y_{k+1}-y\rangle}{\rho}.
\]
Expanding
$\|y_k-y\|^2=\|y_{k+1}-y-s_k\|^2$
yields \eqref{eq:uc-primal-dual-comparison}.
Maximizing over $X\in\mathcal D$ and using
$\mathscr L(X_{k+1},y)\le F(y)$ then proves
\eqref{eq:uc-three-point}.

\end{proof}

\subsection{Mixed accuracy and averaged convergence}
\label{subsec:uc-accuracy}
\label{subsec:uc-mixed}

We begin with the accuracy condition used by the diagonal algorithm:
\begin{equation}
\label{eq:uc-mixed-test}
 e_k\le\Delta_k/2\qquad\text{or}\qquad e_k\le\eta,
 \qquad\eta\ge0,
\end{equation}
where the tolerance is fixed throughout a run. A relative acceptance
ensures objective decrease, while an absolute-only acceptance can
increase $F$ by at most $\eta$. Consequently, objective monotonicity
alone is not the appropriate quantity to track. We instead combine
the dual objective gap with the squared distance to the optimal set:
\begin{equation}
\label{def:d_kE_k}
 E_k:=d_k^2+2\rho h_k,\qquad
 C_0:=\frac{E_0}{2\rho}=h_0+\frac{d_0^2}{2\rho}.
\end{equation}

\begin{lemma}[Mixed accuracy and the common energy]
\label{lem:uc-mixed}
Under \eqref{eq:uc-mixed-test},
\begin{equation}
\label{eq:uc-terminal-accuracy}
 e_k\le h_k-h_{k+1}+2\eta,\qquad h_{k+1}\le h_k+\eta,
\end{equation}
\begin{equation}
\label{eq:uc-step-bound}
 \frac{\|s_k\|^2}{\rho}\le\Delta_k
 \le2(h_k-h_{k+1})+2\eta,
\end{equation}
and
\begin{equation}
\label{eq:uc-energy}
 E_{k+1}\le E_k-\|s_k\|^2-2\rho h_{k+1}+4\rho\eta.
\end{equation}
The same energy estimate holds with $E_k$ replaced by
$\|y_k-y\|^2+2\rho h_k$ for any fixed $y\in\mathcal Y^*$.
On a relative step, the additive term $4\rho\eta$ can be omitted.
\end{lemma}
\begin{proof}
First consider the two branches of the test. On a relative step,
$e_k\le\Delta_k-e_k=h_k-h_{k+1}$ and $h_{k+1}\le h_k$.
On an absolute step, $e_k\le\eta$ and
$h_k-h_{k+1}=\Delta_k-e_k\ge-\eta$. Hence
$e_k\le h_k-h_{k+1}+2\eta$ and $h_{k+1}\le h_k+\eta$.
This establishes \eqref{eq:uc-terminal-accuracy} in both cases.
Substituting its first bound into
$\Delta_k=h_k-h_{k+1}+e_k$ and invoking
\eqref{eq:uc-predicted-decrease} yields \eqref{eq:uc-step-bound}.

For any fixed $y\in\mathcal Y^*$,
\eqref{eq:uc-three-point} gives
\[
\begin{aligned}
 \|y_{k+1}-y\|^2
 &\le\|y_k-y\|^2-\|s_k\|^2-2\rho h_{k+1}+2\rho e_k\\
 &\le\|y_k-y\|^2-\|s_k\|^2
          +2\rho h_k-4\rho h_{k+1}+4\rho\eta.
\end{aligned}
\]
Adding $2\rho h_{k+1}$ proves the fixed-reference energy inequality.
Choosing $y$ nearest to $y_k$ and using
$d_{k+1}^2\le\|y_{k+1}-y\|^2$ then gives \eqref{eq:uc-energy}.
For a relative step, the sharper bound $e_k\le h_k-h_{k+1}$
removes the additive error term. This completes the proof.
\end{proof}

Lemma~\ref{lem:uc-mixed} controls the cumulative model error and the
dual energy. To obtain primal guarantees as well, we return to the
saddle comparison in Lemma~\ref{lem:uc-sdp-bridge}. Averaging makes
its distance terms telescope, and a bounded set of comparison
multipliers allows us to extract both feasibility and objective bounds.
The resulting averages are computable without an optimal solution.
\begin{theorem}[Averaged primal and dual guarantees]
\label{thm:uc-primal-average}
\label{cor:uc-primal-average}
Suppose the exact corrections \eqref{eq:uc-sdp-correction} satisfy
\eqref{eq:uc-mixed-test} with fixed $\eta\ge0$.
Choose $y^{\mathrm{ref}}\in\mathcal Y^*$ and define
\begin{equation}
\label{eq:uc-primal-averages}
 \bar X_K:=\frac1K\sum_{k=0}^{K-1}X_{k+1},\qquad
 \bar y_K:=\frac1K\sum_{k=0}^{K-1}y_{k+1},\qquad
 \Gamma_0:=h_0+\frac{(\|y_0\|+2\|y^{\mathrm{ref}}\|+1)^2}{2\rho}.
\end{equation}
Then $\bar X_K\in\mathcal D$ and, for every $K\ge1$,
\begin{equation}
\label{eq:uc-primal-average-rate}
 \max\left\{F(\bar y_K)-f^*,\ \|\mathcal A\bar X_K-b\|,
        |\langle C,\bar X_K\rangle-f^*|\right\}
 \le\frac{\Gamma_0}{K}+2\eta.
\end{equation}
Moreover,
\begin{equation}
\label{eq:uc-average-residual}
 \mathcal A\bar X_K-b=\frac{y_K-y_0}{\rho K}.
\end{equation}
\end{theorem}
\begin{proof}
We first derive a common averaged saddle inequality, then extract the
three errors in the theorem. Convexity gives $\bar X_K\in\mathcal D$,
and summing the dual updates yields \eqref{eq:uc-average-residual}.
Moreover, \eqref{eq:uc-terminal-accuracy} implies
\[
 \sum_{k=0}^{K-1}e_k\le h_0-h_K+2K\eta\le h_0+2K\eta.
\]
For fixed $X\in\mathcal D$ and $y\in\mathbb R^m$, sum the
primal--dual comparison \eqref{eq:uc-primal-dual-comparison} and
divide by $K$. The distance terms telescope. Since $\mathscr L$ is
affine in each argument, dropping the nonpositive terminal-distance
and squared-step terms gives
\begin{equation}
\label{eq:uc-averaged-saddle}
 \mathscr L(X,\bar y_K)-\mathscr L(\bar X_K,y)
 \le\frac{h_0+\|y_0-y\|^2/(2\rho)}{K}+2\eta.
\end{equation}

Set $B_\star:=2\|y^{\mathrm{ref}}\|+1$,
$r_K:=\mathcal A\bar X_K-b$, and
$\epsilon_K:=\Gamma_0/K+2\eta$.
For every $\|y\|\le B_\star$,
$\|y_0-y\|\le\|y_0\|+B_\star$, so the right-hand side of
\eqref{eq:uc-averaged-saddle} is at most $\epsilon_K$ uniformly
on this ball. We may therefore maximize its left-hand side over
$X\in\mathcal D$ and $\|y\|\le B_\star$.
Since $\max_{X\in\mathcal D}\mathscr L(X,\bar y_K)=F(\bar y_K)$,
$\mathscr L(\bar X_K,y)=\langle C,\bar X_K\rangle-\langle y,r_K\rangle$,
and $\max_{\|y\|\le B_\star}\langle y,r_K\rangle=B_\star\|r_K\|$,
we obtain
\begin{equation}
\label{eq:uc-restricted-gap}
 \mathcal G_K:=F(\bar y_K)-\langle C,\bar X_K\rangle
                       +B_\star\|r_K\|\le\epsilon_K.
\end{equation}

Because $\bar X_K\in\mathcal D$ and $y^{\mathrm{ref}}$ is optimal,
$\mathscr L(\bar X_K,y^{\mathrm{ref}})\le F(y^{\mathrm{ref}})=f^*$.
Expanding this inequality gives
\[
 \langle C,\bar X_K\rangle-f^*
 \le\langle y^{\mathrm{ref}},r_K\rangle
 \le\|y^{\mathrm{ref}}\|\|r_K\|.
\]
Consequently,
\[
\begin{aligned}
 \mathcal G_K
 =F(\bar y_K)-f^*
   -(\langle C,\bar X_K\rangle-f^*)+B_\star\|r_K\|\ge F(\bar y_K)-f^*
           +(\|y^{\mathrm{ref}}\|+1)\|r_K\|.
\end{aligned}
\]
Both terms are nonnegative, and hence
\[
 0\le F(\bar y_K)-f^*\le\epsilon_K,\qquad
 \|r_K\|\le\frac{\epsilon_K}{\|y^{\mathrm{ref}}\|+1}
          \le\epsilon_K.
\]
For the positive part of the primal objective error,
\[
 [\langle C,\bar X_K\rangle-f^*]_+
 \le\|y^{\mathrm{ref}}\|\|r_K\|
 \le\frac{\|y^{\mathrm{ref}}\|}{\|y^{\mathrm{ref}}\|+1}\epsilon_K
 \le\epsilon_K.
\]
For the negative part, rearranging \eqref{eq:uc-restricted-gap}
gives
\[
 f^*-\langle C,\bar X_K\rangle
 =\mathcal G_K-(F(\bar y_K)-f^*)-B_\star\|r_K\|
 \le\mathcal G_K\le\epsilon_K.
\]
The two one-sided estimates prove the absolute primal objective bound.
Together with the dual and residual estimates, they establish
\eqref{eq:uc-primal-average-rate}.

\end{proof}

Theorem~\ref{thm:uc-primal-average} gives
$O(K^{-1})+O(\eta)$ error bounds for a fixed positive tolerance.
The error floor is not removed unless the accuracy regime is changed.
Averaging preserves membership in $\mathcal D$, although it may
increase the rank of a matrix output. Also, this theorem analyzes a
sequence of completed corrections; it does not assert that a particular
refinement procedure produces each correction in finite time. That
property must be verified for the concrete algorithm.

\subsection{Quadratic growth and current-iterate convergence}
\label{subsec:uc-qg}

The averaged guarantee does not yet control the current iterate at a
geometric rate. We next show that quadratic growth provides the
additional link. As in Section~\ref{sec:uf-diagonal-algorithm}, we
restrict attention to the multiplier directions visited by the method:
\begin{equation}
\label{eq:uc-relevant-sublevel}
 \mathcal E_0:=y_0+\operatorname{range}\mathcal A,\qquad
 \mathcal L_H:=\{y:F(y)-f^*\le H\},\qquad H>0.
\end{equation}
Primal feasibility gives $b\in\operatorname{range}\mathcal A$, so
all dual updates remain in $\mathcal E_0$.

Assume that, for some $\mu>0$, the complete penalty satisfies
\begin{equation}
\label{eq:uc-sdp-qg-assumption}
 F(y)-f^*\ge\frac{\mu}{2}\dist(y,\mathcal Y^*)^2
 \qquad(y\in\mathcal E_0\cap\mathcal L_H).
\end{equation}
Before applying this bound at the next iterate, we must verify that
the algorithm stays in its validity region. The next lemma does so by
first controlling predicted decrease using growth only at the current
center. This order avoids assuming the desired invariance.

\begin{lemma}[Predicted decrease and sublevel invariance]
\label{lem:uc-gap}
\label{lem:uc-sublevel}
At any center satisfying $h_k\ge\mu d_k^2/2$, an exact correction
obeys
\begin{equation}
\label{eq:uc-qg-gap}
 \Delta_k\ge c_{\mathrm{QG}}h_k,\qquad
 c_{\mathrm{QG}}:=\min\{1/2,\rho\mu/4\}.
\end{equation}
This conclusion does not require the mixed accuracy test.
If \eqref{eq:uc-sdp-qg-assumption} holds, $h_0\le H$, and the
completed updates satisfy \eqref{eq:uc-mixed-test} with
$0\le\eta\le c_{\mathrm{QG}}H/2$, then all centers belong to
$\mathcal E_0\cap\mathcal L_H$. Moreover,
$\proj_{\mathcal Y^*}(y_0)\in\mathcal E_0\cap\mathcal L_H$, and
\begin{equation}
\label{eq:uc-sublevel-recurrence}
 h_{k+1}\le(1-c_{\mathrm{QG}}/2)h_k+\eta.
\end{equation}
\end{lemma}
\begin{proof}
To bound the predicted decrease, compare the proximal correction with
points on the segment from the current center to a nearest optimum.
Let $y_k^{\mathrm{ref}}$ be nearest to $y_k$ and set
$y(t)=(1-t)y_k+ty_k^{\mathrm{ref}}$ for $0\le t\le1$.
Proximal optimality, the minorant relation $m_k\le F$, and convexity
yield
\[
\begin{aligned}
 m_k(y_{k+1})+\frac{\|s_k\|^2}{2\rho}
 \le m_k(y(t))+\frac{\|y(t)-y_k\|^2}{2\rho}\le(1-t)F(y_k)+tf^*+\frac{t^2d_k^2}{2\rho}.
\end{aligned}
\]
Rearranging and maximizing over $t$ yields
\begin{equation}
\label{eq:uc-gap-comparison}
 \Delta_k-\frac{\|s_k\|^2}{2\rho}
 \ge\max_{0\le t\le1}
       \left\{t h_k-\frac{t^2d_k^2}{2\rho}\right\}.
\end{equation}
If $h_k\ge\mu d_k^2/2$, the right-hand side is at least
$h_k\max_{0\le t\le1}\{t-t^2/(\rho\mu)\}$.
For $\rho\mu\le2$, choosing $t=\rho\mu/2$ gives the coefficient
$\rho\mu/4$. For $\rho\mu>2$, choosing $t=1$ gives
$1-1/(\rho\mu)>1/2$. Dropping the nonnegative squared-step term
proves \eqref{eq:uc-qg-gap}.

Now suppose $y_k\in\mathcal E_0\cap\mathcal L_H$.
A relative acceptance satisfies
\[
 h_{k+1}=h_k-\Delta_k+e_k
 \le h_k-\Delta_k/2
 \le(1-c_{\mathrm{QG}}/2)h_k.
\]
An absolute-only acceptance instead satisfies
\[
 h_{k+1}\le h_k-\Delta_k+\eta
 \le(1-c_{\mathrm{QG}})h_k+\eta
 \le(1-c_{\mathrm{QG}}/2)h_k+\eta.
\]
Both branches therefore satisfy \eqref{eq:uc-sublevel-recurrence}.
If $h_k\le H$ and $\eta\le c_{\mathrm{QG}}H/2$, its right-hand
side is at most $H$. The update also stays in $\mathcal E_0$.
Starting from $h_0\le H$, induction proves that every accepted center
remains in the region where quadratic growth is available.

It remains to locate the nearest optimum to $y_0$. The adjoint relation
gives the orthogonal decomposition
\[
 \mathbb R^m=\operatorname{range}\mathcal A
             \mathbin{\oplus}\ker\mathcal A^*.
\]
Write $y_0=y_{0,\parallel}+y_{0,\perp}$ according to this decomposition.
For $u\in\ker\mathcal A^*$, primal feasibility implies
$b^\top u=\langle X^*,\mathcal A^*u\rangle=0$, and hence
$F(y+u)=F(y)$. Let $y^{\mathrm{ref}}=\proj_{\mathcal Y^*}(y_0)$,
which exists because $\mathcal Y^*$ is nonempty, closed, and convex,
and write $y^{\mathrm{ref}}=y^{\mathrm{ref}}_\parallel+
 y^{\mathrm{ref}}_\perp$.
Replacing its perpendicular component by $y_{0,\perp}$ preserves
optimality. By orthogonality,
\[
 \|y^{\mathrm{ref}}-y_0\|^2
 =\|y^{\mathrm{ref}}_\parallel-y_{0,\parallel}\|^2
   +\|y^{\mathrm{ref}}_\perp-y_{0,\perp}\|^2.
\]
Minimality of this distance therefore forces
$y^{\mathrm{ref}}_\perp=y_{0,\perp}$, so
$y^{\mathrm{ref}}\in y_0+\operatorname{range}\mathcal A
=\mathcal E_0$. Since $F(y^{\mathrm{ref}})=f^*$, it also belongs
to $\mathcal L_H$.
\end{proof}

We can now apply quadratic growth along the accepted sequence.
Its role is to bound the common energy by the objective gap; the
energy decrease in Lemma~\ref{lem:uc-mixed} then becomes a geometric
recurrence with an additive accuracy term. The primal residual follows
from the size of the dual step. A bound on the raw primal objective
requires a further multiplier estimate, which is stated separately.
\begin{theorem}[Current primal--dual bounds under quadratic growth]
\label{thm:uc-sdp-qg}
Suppose \eqref{eq:uc-sdp-qg-assumption} holds with $\mu>0$,
$h_0\le H$, and every exact correction satisfies
\eqref{eq:uc-mixed-test} with $0\le\eta\le c_{\mathrm{QG}}H/2$.
Set
\begin{equation}
\label{eq:uc-sdp-qg-constants}
 q_{\mathrm{mix}}:=\frac{1+\rho\mu}{1+2\rho\mu}<1,
 \qquad B:=\frac{2(1+\rho\mu)}{\rho\mu}.
\end{equation}
All accepted centers remain in $\mathcal E_0\cap\mathcal L_H$,
and, for every $k\ge0$,
\begin{equation}
\label{eq:uc-qg-energy}
 E_k\le q_{\mathrm{mix}}^kE_0
       +2\rho B\eta(1-q_{\mathrm{mix}}^k).
\end{equation}
In particular,
\begin{equation}
\label{eq:uc-qg-rates}
 h_k\le C_0q_{\mathrm{mix}}^k+B\eta,
 \qquad
 d_k^2\le2\rho(C_0q_{\mathrm{mix}}^k+B\eta).
\end{equation}
Let $r_k^{\mathrm p}:=
\sqrt{2\{C_0q_{\mathrm{mix}}^k+(B+1)\eta\}/\rho}$.
The raw primal output satisfies
$\|\mathcal AX_{k+1}-b\|\le r_k^{\mathrm p}$.
If, in addition,
$M_H:=\sup_{y\in\mathcal E_0\cap\mathcal L_H}\|y\|<\infty$,
then the raw primal objective satisfies
\begin{equation}
\label{eq:uc-sdp-primal-rates}
 |\langle C,X_{k+1}\rangle-f^*|
 \le C_0q_{\mathrm{mix}}^k+(B+2)\eta+M_Hr_k^{\mathrm p}.
\end{equation}
The boundedness condition is needed only for the raw objective bound.
\end{theorem}
\begin{proof}
\emph{Dual energy.}
Lemma~\ref{lem:uc-sublevel} places the complete accepted sequence in
the growth region. We may therefore use quadratic growth at the new
center to obtain
\[
 E_{k+1}=d_{k+1}^2+2\rho h_{k+1}
 \le2(1/\mu+\rho)h_{k+1},
\]
which implies
$2\rho h_{k+1}\ge\rho\mu E_{k+1}/(1+\rho\mu)$.
Substitution into \eqref{eq:uc-energy}, followed by removal of
the nonpositive squared-step term, gives
\[
 \left(1+\frac{\rho\mu}{1+\rho\mu}\right)E_{k+1}
 \le E_k+4\rho\eta,
 \qquad
 E_{k+1}\le q_{\mathrm{mix}}E_k+4\rho\eta q_{\mathrm{mix}}.
\]
For $k\ge1$, iterating this recurrence yields
\[
\begin{aligned}
 E_k
 &\le q_{\mathrm{mix}}^kE_0
       +4\rho\eta q_{\mathrm{mix}}
            \sum_{j=0}^{k-1}q_{\mathrm{mix}}^j=q_{\mathrm{mix}}^kE_0
       +4\rho\eta\frac{1+\rho\mu}{\rho\mu}
            (1-q_{\mathrm{mix}}^k)=q_{\mathrm{mix}}^kE_0
       +2\rho B\eta(1-q_{\mathrm{mix}}^k).
\end{aligned}
\]
The estimate also holds at $k=0$. The inequalities
$h_k\le E_k/(2\rho)$, $d_k^2\le E_k$, and
$1-q_{\mathrm{mix}}^k\le1$ now give
\eqref{eq:uc-qg-energy}--\eqref{eq:uc-qg-rates}.

\emph{Raw primal feasibility.}
To transfer the dual estimate to the primal output, use the identity
between its equality residual and the dual step. Together with
\eqref{eq:uc-step-bound}, it gives
\begin{equation}
\label{eq:uc-raw-residual}
 \|\mathcal AX_{k+1}-b\|^2
 =\frac{\|s_k\|^2}{\rho^2}
 \le\frac2\rho(h_k-h_{k+1}+\eta)
 \le\frac2\rho(h_k+\eta).
\end{equation}
Substituting the bound on $h_k$ proves
$\|\mathcal AX_{k+1}-b\|\le r_k^{\mathrm p}$ without a
multiplier boundedness assumption.

\emph{Raw primal objective.}
It remains to connect feasibility to the objective value of the same
raw output. Write $r:=\mathcal AX_{k+1}-b$. The support identity gives
\[
 m_k(y_{k+1})
 =\mathscr L(X_{k+1},y_{k+1})
 =\langle C,X_{k+1}\rangle-\langle y_{k+1},r\rangle.
\]
The same model value equals $f^*+h_{k+1}-e_k$. Therefore
\begin{equation}
\label{eq:uc-raw-objective-identity}
 \langle C,X_{k+1}\rangle-f^*
 =h_{k+1}-e_k+\langle y_{k+1},r\rangle.
\end{equation}
The mixed accuracy estimate gives
$h_{k+1}-e_k\ge2h_{k+1}-h_k-2\eta\ge-h_k-2\eta$.
If $M_H<\infty$, invariance gives $\|y_{k+1}\|\le M_H$,
and hence
\[
 \langle C,X_{k+1}\rangle-f^*
 \ge-h_k-2\eta-M_H\|r\|.
\]
For the opposite direction, take
$y^{\mathrm{ref}}=\proj_{\mathcal Y^*}(y_0)$.
By Lemma~\ref{lem:uc-sublevel}, this multiplier belongs to
$\mathcal E_0\cap\mathcal L_H$ and has norm at most $M_H$.
Since $X_{k+1}\in\mathcal D$,
\[
 \langle C,X_{k+1}\rangle-\langle y^{\mathrm{ref}},r\rangle
 =\mathscr L(X_{k+1},y^{\mathrm{ref}})
 \le F(y^{\mathrm{ref}})=f^*.
\]
Thus $\langle C,X_{k+1}\rangle-f^*\le M_H\|r\|$.
Combining both sides yields
\begin{equation}
\label{eq:uc-raw-objective}
 |\langle C,X_{k+1}\rangle-f^*|
 \le h_k+2\eta+M_H\|\mathcal AX_{k+1}-b\|.
\end{equation}
Substituting \eqref{eq:uc-qg-rates} and the feasibility bound
proves \eqref{eq:uc-sdp-primal-rates}.
\end{proof}

The theorem distinguishes the quantities affected linearly and through
a square root by the model tolerance. The objective gap and squared
dual distance have $O(\eta)$ floors; the dual distance and raw primal
errors have $O(\sqrt\eta)$ floors. At $\eta=0$, the floors vanish
for any sequence of completed corrections. The proof also shows the
precise role of boundedness: only the raw objective bound needs a
uniform bound on the accepted multipliers and an optimal multiplier.
Neither the dual estimates nor primal feasibility requires $M_H$.

For completeness, we verify the bounded-multiplier condition used
for the uniform raw objective estimate in
Theorem~\ref{thm:uc-sdp-qg}. The result below applies to the
single-block trace-bounded penalty. This additional condition is
not needed for the averaged guarantees, the dual and residual
bounds once growth is available, or the finite-target argument in
Section~\ref{sec:pf4-qg-work}.

\begin{lemma}[Primal Slater feasibility and bounded relevant sublevels]
\label{lem:uc-slater-bounded}
Under the standing assumptions for \eqref{eq:uf-primal}, suppose
there exists $X^{\mathrm{sf}}\succ0$ with
$\mathcal AX^{\mathrm{sf}}=b$. Then
$\mathcal E_0\cap\mathcal L_H$ is bounded for every finite $H\ge0$,
where $\mathcal E_0=y_0+\operatorname{range}\mathcal A$ and
$\mathcal L_H=\{y:F(y)-f^*\le H\}$.
\end{lemma}
\begin{proof}
We first construct a strictly feasible point inside the trace cap.
Let $X^*$ be the optimum satisfying $\tr X^*<R$. For sufficiently
small $t>0$, the convex combination
$X^{\mathrm s}:=(1-t)X^*+tX^{\mathrm{sf}}$ satisfies
$X^{\mathrm s}\succ0$, $\mathcal AX^{\mathrm s}=b$, and
$\tr X^{\mathrm s}<R$. Set
$\vartheta:=\tfrac12\min\{\lambda_{\min}(X^{\mathrm s}),
(R-\tr X^{\mathrm s})/\sqrt n\}>0$.
If $\|Z\|_F\le\vartheta$, the inequalities
$\|Z\|_{\mathrm{op}}\le\|Z\|_F$ and
$|\tr Z|\le\sqrt n\|Z\|_F$ imply
$X^{\mathrm s}+Z\in\mathcal D$. Maximizing the Lagrangian over
this Frobenius ball gives
\begin{equation}
\label{eq:uc-slater-coercive}
\begin{aligned}
 F(y)
 \ge b^\top y+\langle C-\mathcal A^*y,X^{\mathrm s}\rangle
           +\vartheta\|C-\mathcal A^*y\|_F=\langle C,X^{\mathrm s}\rangle
           +\vartheta\|C-\mathcal A^*y\|_F.
\end{aligned}
\end{equation}
Therefore, for $y\in\mathcal L_H$,
\[
 \|\mathcal A^*y\|_F
 \le\|C\|_F+
 \frac{f^*+H-\langle C,X^{\mathrm s}\rangle}{\vartheta}.
\]
This bounds $\mathcal A^*y$, but redundant multiplier directions
still need to be removed. Let $\mathcal S:=\operatorname{range}\mathcal A$
and $y_\perp:=\Pi_{\ker\mathcal A^*}y_0$.
Every $y\in\mathcal E_0$ has the unique representation
$y=y_\perp+v$ with $v\in\mathcal S$, and
$\mathcal A^*y=\mathcal A^*v$.
If $\mathcal S=\{0\}$, then $\mathcal E_0=\{y_0\}$ is already
bounded. Otherwise, $\ker\mathcal A^*=\mathcal S^\perp$ makes
$\mathcal A^*$ injective on $\mathcal S$. Compactness of its unit
sphere gives a positive minimum norm $\sigma_{\mathcal A}$.
It follows that
\[
 \|y\|\le\|y_\perp\|+\|v\|
 \le\|y_\perp\|+
 \frac{1}{\sigma_{\mathcal A}}
 \left(\|C\|_F+
 \frac{f^*+H-\langle C,X^{\mathrm s}\rangle}{\vartheta}\right)
 \qquad(y\in\mathcal E_0\cap\mathcal L_H).
\]
This bound is uniform on the relevant sublevel and proves the claim.
\end{proof}

\subsection{Linear convergence under quadratic model accuracy}
\label{subsec:uc-quadratic}

A fixed absolute tolerance leaves a nonzero error floor. For the local
DD analysis, we will use a stronger accuracy property in which the
model error decreases with the step itself:
\begin{equation}
\label{eq:uc-quadratic-error}
 e_k\le L\|s_k\|^2,\qquad L\ge0,\qquad 2\rho L\le1.
\end{equation}
The constant $L$ controls model error, not smoothness of $F$, and must
be uniform over the steps being considered. The important feature is
that the error can be absorbed by the negative squared-step term in
\eqref{eq:uc-three-point}. We first derive the resulting distance
decrease without using quadratic growth; this estimate will later be
used to establish local invariance.

\begin{lemma}[Quadratic model accuracy and Fej\'er decrease]
\label{lem:uc-quadratic}
An exact correction satisfying \eqref{eq:uc-quadratic-error} passes
the relative test $e_k\le\Delta_k/2$ and, for every
$y\in\mathcal Y^*$, satisfies
\begin{equation}
\label{eq:uc-quadratic-fejer}
\begin{aligned}
 \|y_{k+1}-y\|^2
 &\le\|y_k-y\|^2-(1-2\rho L)\|s_k\|^2-2\rho h_{k+1}\le\|y_k-y\|^2.
\end{aligned}
\end{equation}
\end{lemma}
\begin{proof}
By \eqref{eq:uc-predicted-decrease},
$e_k\le L\|s_k\|^2\le\|s_k\|^2/(2\rho)\le\Delta_k/2$.
For $y\in\mathcal Y^*$, rearranging the three-point comparison
gives
\[
 \|y_{k+1}-y\|^2
 \le\|y_k-y\|^2-\|s_k\|^2-2\rho h_{k+1}+2\rho e_k.
\]
Substitute $e_k\le L\|s_k\|^2$ to obtain the first inequality in
\eqref{eq:uc-quadratic-fejer}. The second uses only
$2\rho L\le1$ and $h_{k+1}\ge0$.
\end{proof}

The preceding lemma shows that quadratic model accuracy is sufficient
for Fej\'er decrease and automatically implies the relative acceptance
test. Adding quadratic growth converts this decrease into contraction
of the distance to the optimal set. To conclude convergence to a
\emph{single} dual optimum, we will also establish summability of
the step lengths.
\begin{theorem}[Linear convergence under quadratic model accuracy]
\label{thm:uc-linear}
Suppose every exact correction satisfies
\eqref{eq:uc-quadratic-error}, and suppose there is a constant
$\mu>0$ such that $h_k\ge\mu d_k^2/2$ at every iterate.
Set $q:=(1+\rho\mu)^{-1/2}<1$.
Then, for every $k\ge0$,
\begin{equation}
\label{eq:uc-linear-rates}
 d_{k+1}\le qd_k,\qquad d_k\le d_0q^k,\qquad
 h_{k+1}\le\frac{d_0^2}{2\rho}q^{2k}.
\end{equation}
There exists $y_\infty\in\mathcal Y^*$ such that
\begin{equation}
\label{eq:uc-dual-limit}
 \|s_k\|\le2d_0q^k,\qquad
 \|y_k-y_\infty\|\le\frac{2d_0}{1-q}q^k.
\end{equation}
The raw primal equality residual satisfies
\begin{equation}
\label{eq:uc-linear-primal-residual}
 \|\mathcal AX_{k+1}-b\|\le\frac{2d_0}{\rho}q^k.
\end{equation}
Thus the distance to $\mathcal Y^*$ contracts Q-linearly, while
the dual iterates and primal equality residuals satisfy the stated
R-linear bounds.
\end{theorem}
\begin{proof}
We first prove the distance and objective bounds, then use the step
lengths to identify a limit of the dual sequence. Choose
$y_k^{\mathrm{ref}}\in\mathcal Y^*$ nearest to $y_k$. Dropping the nonpositive
squared-step term from Lemma~\ref{lem:uc-quadratic} gives
\[
 d_{k+1}^2+2\rho h_{k+1}
 \le\|y_{k+1}-y_k^{\mathrm{ref}}\|^2+2\rho h_{k+1}
 \le d_k^2.
\]
Quadratic growth gives $2\rho h_{k+1}\ge\rho\mu d_{k+1}^2$.
Combining the two terms on the left proves the first inequality below;
dropping the distance term instead proves the second:
\begin{equation}
\label{eq:uc-quadratic-contraction}
 (1+\rho\mu)d_{k+1}^2\le d_k^2,
 \qquad h_{k+1}\le\frac{d_k^2}{2\rho}.
\end{equation}
Iteration proves \eqref{eq:uc-linear-rates}.

The same Fej\'er estimate gives $\|y_{k+1}-y_k^{\mathrm{ref}}\|\le d_k$.
Consequently,
\[
 \|s_k\|\le\|y_{k+1}-y_k^{\mathrm{ref}}\|+\|y_k-y_k^{\mathrm{ref}}\|
           \le2d_k\le2d_0q^k.
\]
These step lengths are summable, so $(y_k)$ is Cauchy and converges
to some $y_\infty$. Since $d_k\to0$ and $\mathcal Y^*$ is closed,
$y_\infty\in\mathcal Y^*$. Summing the step bounds from $k$ onward
gives
\[
 \|y_k-y_\infty\|\le\sum_{j=k}^{\infty}\|s_j\|
                    \le\frac{2d_0}{1-q}q^k.
\]
This proves \eqref{eq:uc-dual-limit}. Finally,
$\mathcal AX_{k+1}-b=s_k/\rho$ yields
\eqref{eq:uc-linear-primal-residual}.
\end{proof}

Theorem~\ref{thm:uc-linear} isolates the two properties needed for
local acceleration: quadratic model accuracy and quadratic growth.
When these properties are only local, a separate invariance argument
is essential. Lemma~\ref{lem:uc-quadratic} can provide that argument
without growth, but only after its model-error condition has been
verified at the actual trial. Section~\ref{sec:local-analysis}
performs this verification for the DD construction, using local
exactness and spectral estimates with $L=L_{\mathrm{sp}}$ or
$L=L_{\mathrm{mix}}$.

The primal conclusion here concerns equality residuals. A rate for the
matrix distance to a primal optimum needs stability of the primal
correction map; it cannot be inferred from a residual bound alone.
That additional step will also be addressed in the single-block DD
analysis.

\section{Convergence analysis of the diagonal algorithm}
\label{sec:global-analysis}

The common analysis gives rates for completed center updates. To prove
the diagonal theorems, we must still show that the required model
accuracy can be attained and count the QP solves used to attain it.
The key observation is that, at an exact correction, the model error
is the Frank--Wolfe gap of the full-domain correction objective.
A rejected trial supplies a support atom for the next model, allowing
that gap to be controlled by a fixed-center descent argument.

To connect notation with Section~\ref{sec:unified-convergence}, let
$i_k$ be the accepted inner index in Algorithm~\ref{alg:sb-diagonal},
and set $\mathcal K_k:=\mathcal K_{k,i_k}$,
$m_k:=m_{k,i_k}$, $e_k:=e_{k,i_k}$, and
$\Delta_k:=\Delta_{k,i_k}$. The accepted output
$X_{k+1}=X_{k,i_k+1}$ therefore satisfies
\eqref{eq:uc-sdp-correction}. We first prove uniform and
gap-dependent refinement bounds, and then combine them with the
accepted-iterate estimates. All counts include rejected corrections.

\subsection{Bounds on the number of inner iterations}
\label{sec:pf4-fixed-center}

Fixing the center leaves a single convex quadratic objective, even
though the spectral models change. The next lemma shows that retaining
the preceding correction and one new support atom suffices to reach
any positive absolute model tolerance in a uniformly bounded number
of QP solves.
\begin{lemma}[Finite fixed-center refinement]
\label{lem:pf4-fixed-center}
At any center $y_k$, the inner loop with $\eta>0$ terminates after
at most
\begin{equation}
\label{eq:pf4-cycle}
 n_k\le2+\frac{5\mathcal C}{\eta}
\end{equation}
QP solves, where $\mathcal C=\rho D_{\mathcal A}^2$ is defined in
\eqref{eq:diagonal-main-constants}.
\end{lemma}
\begin{proof}
The proof has three steps. We identify the model error with a
full-domain linearization gap, use the refreshed model to obtain a
descent comparison, and convert this comparison into a bound on the
number of refinements.

\emph{Identification of the model error.}
Each model is a nonempty compact convex subset of $\mathcal D$, so
an exact correction exists. Its gradient satisfies
\begin{equation}
\label{eq:pf4-gradient}
 \nabla\mathcal J_{y_k}(X_{k,i+1})
 =\rho\mathcal A^*(\mathcal AX_{k,i+1}-b)-S(y_k)
 =-S(y_{k,i+1}),
\end{equation}
and exact correction optimality makes $X_{k,i+1}$ a support maximizer
on $\mathcal K_{k,i}$ at $y_{k,i+1}$. Consequently,
\begin{equation}
\label{eq:pf4-FW-gap}
\begin{aligned}
 e_{k,i}
 =\max_{Z\in\mathcal D}\langle S(y_{k,i+1}),Z\rangle
                      -\langle S(y_{k,i+1}),X_{k,i+1}\rangle=\max_{Z\in\mathcal D}
   \langle\nabla\mathcal J_{y_k}(X_{k,i+1}),X_{k,i+1}-Z\rangle.
\end{aligned}
\end{equation}
Thus $e_{k,i}$ is the Frank--Wolfe gap for minimizing
$\mathcal J_{y_k}$ over the full domain $\mathcal D$. This is
stronger information than optimality within the current model and is
what makes a rejected correction useful for refinement.

\emph{A descent comparison after refinement.}
Choose a full-domain support maximizer $U_{k,i}$ at the rejected
trial $y_{k,i+1}$. If the largest eigenvalue is positive, take the
trace-$R$ atom corresponding to the first column of the refreshed
basis; otherwise, take zero. The next model contains both this atom
and $X_{k,i+1}$, and hence the segment joining them. For any
$0\le\alpha\le1$, expansion of the quadratic objective gives
\[
\begin{aligned}
 \mathcal J_{y_k}\bigl((1-\alpha)X_{k,i+1}+\alpha U_{k,i}\bigr)=\mathcal J_{y_k}(X_{k,i+1})-\alpha e_{k,i}
 +\frac{\rho\alpha^2}{2}
       \|\mathcal A(U_{k,i}-X_{k,i+1})\|^2.
\end{aligned}
\]
The squared residual term is at most $\mathcal C\alpha^2/2$.
Optimality of the next correction therefore implies
\begin{equation}
\label{eq:pf4-FW-descent}
 \mathcal J_{y_k}(X_{k,i+2})
 \le\mathcal J_{y_k}(X_{k,i+1})-\alpha e_{k,i}
                         +\frac{\mathcal C}{2}\alpha^2.
\end{equation}
Notice that this argument uses only the two retained comparison points.
No inclusion between successive spectral models is required.

\emph{From descent to the solve count.}
For the analysis only, continue the same fixed-center refinement even
if a trial has already passed the test. Write $e_i:=e_{k,i}$ and
$H_i:=\mathcal J_{y_k}(X_{k,i+1})-
\min_{X\in\mathcal D}\mathcal J_{y_k}(X)$.
Convexity gives $0\le H_i\le e_i$. Taking $\alpha=1$ in the first
comparison yields $H_1\le H_0-e_0+\mathcal C/2\le\mathcal C/2$.
For $i\ge1$, the choice $\alpha=2/(i+2)$ in
\eqref{eq:pf4-FW-descent} gives, by induction,
\begin{equation}
\label{eq:pf4-FW-primal-gap}
 H_i\le\frac{2\mathcal C}{i+2}\qquad(i\ge1).
\end{equation}
Indeed, this holds at $i=1$, and the induction step is
\[
 H_{i+1}
 \le\left(1-\frac2{i+2}\right)\frac{2\mathcal C}{i+2}
       +\frac{2\mathcal C}{(i+2)^2}
 =\frac{2\mathcal C(i+1)}{(i+2)^2}
 \le\frac{2\mathcal C}{i+3}.
\]
An objective-gap bound alone does not yet certify acceptance, since
the test uses $e_i$. To control this larger quantity, fix $m\ge1$,
use $\alpha=1/m$ for $i=m,\ldots,2m-1$, and sum the descent
comparisons. We obtain
\begin{equation}
\label{eq:pf4-block-gap}
\begin{aligned}
 \min_{m\le i<2m}e_i
 &\le\frac1m\sum_{i=m}^{2m-1}e_i
 \le H_m-H_{2m}+\frac{\mathcal C}{2m}\le\frac{2\mathcal C}{m+2}+\frac{\mathcal C}{2m}
 \le\frac{5\mathcal C}{2m}.
\end{aligned}
\end{equation}
If $\mathcal C>0$, choose
$m=\max\{1,\lceil5\mathcal C/(2\eta)\rceil\}$.
There is an index $i\in\{m,\ldots,2m-1\}$ with $e_i\le\eta$.
The corresponding correction is among the first $2m$ QP solves.
Hence the actual loop accepts no later, and may stop earlier through
the relative test. Since $2m\le2+5\mathcal C/\eta$, the claimed
bound follows. The continuation used to prove it is not executed by
the algorithm. Finally, if $\mathcal C=0$, the first comparison gives
$H_1=0$, and full-domain optimality implies $e_1=0$. Thus two QP
solves suffice in this case as well.
\end{proof}

The refinement bound uses only one new support atom. Additional
directions can improve the correction, but are not needed for finite
termination, and no assumption on the optimal rank enters the proof.

The uniform bound depends on $\eta$. Under quadratic growth, a
second bound relates refinement work to the current objective gap.
This dependence is needed to obtain the improved total-work estimate
without paying a uniform worst-case budget at every accepted center.

\begin{lemma}[Gap-dependent refinement cost]
\label{lem:pf4-adaptive-cycle}
Suppose $h_k:=F(y_k)-f^*>0$ and
$h_k\ge\mu d_k^2/2$ for some $\mu>0$.
The relative test at this center is reached within
\begin{equation}
\label{eq:pf4-adaptive-cycle}
 2+\frac{10\mathcal C}{c_{\mathrm{QG}}h_k}
\end{equation}
QP solves, unless the absolute test accepts an earlier trial.
\end{lemma}
\begin{proof}
By Lemma~\ref{lem:uc-gap}, every exact trial at this fixed center
satisfies $\Delta_{k,i}\ge c_{\mathrm{QG}}h_k$, independently of
whether it is accepted. Therefore,
$e_{k,i}\le c_{\mathrm{QG}}h_k/2$ suffices for the relative test.
Apply the preceding fixed-center gap argument with the threshold
$c_{\mathrm{QG}}h_k/2$. It gives
$2+5\mathcal C/(c_{\mathrm{QG}}h_k/2)$ solves, unless the algorithm
has already accepted. The threshold is used only for the work bound;
the algorithm neither changes its fixed tolerance nor needs to know
$h_k$.
\end{proof}

\subsection{Single-block guarantees and total QP work}
\label{sec:pf4-general}
\label{sec:pf4-qg-work}

We now have both components needed for the diagonal guarantees:
Section~\ref{sec:unified-convergence} controls the accepted outputs,
and the preceding lemmas control the work between them. The general
convex result follows by direct composition. The quadratic-growth
result requires a more careful sum of the gap-dependent costs.
\begin{proof}[Proof of Theorem~\ref{thm:uf-diagonal}]
Every refinement loop terminates by
Lemma~\ref{lem:pf4-fixed-center}. The accepted correction is then an
instance of \eqref{eq:uc-sdp-correction}, and its acceptance test is
exactly \eqref{eq:uc-mixed-test}. Thus all assumptions of
Theorem~\ref{thm:uc-primal-average} hold. Taking
$\Gamma_0=\Gamma$ gives
\eqref{eq:uf-diagonal-general}.

For a target $\epsilon>0$, choose $\eta=\epsilon/4$ and
$K=\max\{1,\lceil2\Gamma/\epsilon\rceil\}$.
Then $\Gamma/K+2\eta\le\epsilon$, so all three averaged errors
are at most $\epsilon$. Summing the refinement bound over these
$K$ accepted updates gives
\[
 N_{\mathrm{QP}}=\sum_{k=0}^{K-1}n_k
 \le K\left(2+\frac{5\mathcal C}{\eta}\right)
 =K\left(2+\frac{20\mathcal C}{\epsilon}\right)
 =O(\epsilon^{-2}).
\]
This proves \eqref{eq:diagonal-general-work}.
\end{proof}

\begin{proof}[Proof of Theorem~\ref{thm:uf-diagonal-qg}]
The accepted-iterate estimates follow from the common theorem. The
main additional task is to prove the total QP count. We first bound
the work up to the first small-gap center, then take one further
correction to obtain the required raw primal output.

\emph{Accepted-iterate bounds.}
Apply Theorem~\ref{thm:uc-sdp-qg} to the accepted support-model
sequence. It gives sublevel invariance, the dual estimates, and,
under the multiplier bound, the raw primal estimates.
Taking $q=q_{\mathrm{mix}}$ and replacing
$k$ by $K-1$ gives \eqref{eq:diagonal-raw-primal} and, under the
multiplier bound, \eqref{eq:diagonal-raw-objective}, with the constants
in \eqref{eq:diagonal-qg-main-constants}.

\emph{First target hit.}
Set $c:=c_{\mathrm{QG}}$ and $\theta:=1-c/2\in(0,1)$.
Fix $0<\tau\le H$ and run the algorithm with the fixed tolerance
\begin{equation}
\label{eq:pf4-tuned-tolerance}
 \eta=\frac{c\tau}{4}.
\end{equation}
Since $\eta\le cH/2$, Lemma~\ref{lem:uc-sublevel} keeps every
accepted center in $\mathcal E_0\cap\mathcal L_H$.
Let $J:=\inf\{k\ge0:h_k\le\tau\}$, allowing $J=+\infty$
temporarily. For every $k<J$, Lemma~\ref{lem:uc-gap} gives
$\Delta_k\ge ch_k>c\tau=4\eta$.
An accepted trial with $e_k\le\eta$ therefore also satisfies
$e_k<\Delta_k/4\le\Delta_k/2$. Hence every pre-hit update is
relative, and the accepted-step decrease gives
\begin{equation}
\label{eq:pf4-prehit-contraction}
 h_{k+1}=h_k-\Delta_k+e_k
 \le h_k-\frac{\Delta_k}{2}
 \le\theta h_k\qquad(0\le k<J).
\end{equation}
Every refinement loop is finite by Lemma~\ref{lem:pf4-fixed-center}.
If $J$ were infinite, \eqref{eq:pf4-prehit-contraction} would imply
$h_k\le\theta^kh_0\to0$, contradicting $h_k>\tau$ for every $k$.
Thus $J<\infty$.

The cost at a pre-hit center is proportional to $1/h_k$, so we must
sum these reciprocals rather than just count accepted steps. If
$J\ge1$, the contraction gives
$h_{J-1}\le\theta^{J-1-k}h_k$ for $0\le k\le J-1$.
Since $h_{J-1}>\tau$, all denominators are positive and
\begin{equation}
\label{eq:pf4-reverse-geometric}
\begin{aligned}
 \sum_{k=0}^{J-1}\frac1{h_k}
 \le\frac1{h_{J-1}}\sum_{k=0}^{J-1}\theta^{J-1-k}
 =\frac{1-\theta^J}{(1-\theta)h_{J-1}}<\frac1{(1-\theta)\tau}.
\end{aligned}
\end{equation}
The final pre-hit gap is used here because $h_J$ may be zero.
Also $h_k\le h_0$ for $k<J$, so
$J\le h_0\sum_{k=0}^{J-1}h_k^{-1}$.
Summing Lemma~\ref{lem:pf4-adaptive-cycle} consequently yields
\begin{equation}
\label{eq:pf4-firsthit-work}
\begin{aligned}
 N_J:=\sum_{k=0}^{J-1}n_k
 &\le2J+\frac{10\mathcal C}{c}
                \sum_{k=0}^{J-1}\frac1{h_k} \le\frac{2h_0+10\mathcal C/c}{(1-\theta)\tau}.
\end{aligned}
\end{equation}
If $h_0\le\tau$, then $J=N_J=0$, so the bound remains valid.
Taking $\tau=\epsilon$ proves the $O(\epsilon^{-1})$ work bound
for attaining a dual gap at most $\epsilon$. The important point is
the reverse geometric sum in \eqref{eq:pf4-reverse-geometric}:
assigning the same worst-case refinement budget to every accepted
step would introduce an unnecessary logarithmic factor.

\emph{A terminal raw primal output.}
The small gap at $y_J$ does not yet give the desired bound for the
primal matrix that produced this center: the raw residual is controlled
by the gap at the \emph{starting} center of its correction. We therefore
take one additional accepted correction from $y_J$. Its cost satisfies
\begin{equation}
\label{eq:pf4-extra-work}
 n_J\le2+\frac{5\mathcal C}{\eta}
     =2+\frac{20\mathcal C}{c\tau}.
\end{equation}
This uniform bound remains valid when $h_J=0$.
By \eqref{eq:uc-terminal-accuracy},
$h_{J+1}\le h_J+\eta\le(1+c/4)\tau$.
Growth at $y_{J+1}$ and the raw residual estimate
\eqref{eq:uc-raw-residual} then give
\begin{equation}
\label{eq:pf4-terminal-errors}
\begin{aligned}
 h_{J+1}&\le(1+c/4)\tau,\\
 \dist(y_{J+1},\mathcal Y^*)
 &\le\sqrt{\frac{2(1+c/4)\tau}{\mu}},\\
 \|\mathcal AX_{J+1}-b\|
 &\le\sqrt{\frac{2(h_J+\eta)}{\rho}}
 \le\sqrt{\frac{2(1+c/4)\tau}{\rho}}.
\end{aligned}
\end{equation}
These bounds now concern the same terminal pair
$(X_{J+1},y_{J+1})$, with primal feasibility controlled by the
small-gap starting center $y_J$.

For the objective error of this terminal output, we can obtain a
multiplier bound directly, without assuming that the entire sublevel
is bounded. Suppose also that $\tau\le1$, fix an initial nearest
optimum $y^{\mathrm{ref}}$, and let
$W_k:=\|y_k-y^{\mathrm{ref}}\|^2+2\rho h_k$, so $W_0=E_0$.
Every pre-hit step is relative. Hence the fixed-reference version of
Lemma~\ref{lem:uc-mixed} gives
\[
 W_{k+1}\le W_k-\|s_k\|^2-2\rho h_{k+1}\le W_k
 \qquad(k<J),
\]
and hence $W_J\le E_0$. This is also true for $J=0$.
The additional mixed step satisfies
\[
 W_{J+1}
 \le W_J-\|s_J\|^2-2\rho h_{J+1}+4\rho\eta
 \le E_0+4\rho\eta
 \le E_0+\rho c.
\]
Thus $M_0:=\|y^{\mathrm{ref}}\|+\sqrt{E_0+\rho c}$ bounds
both $\|y_{J+1}\|$ and $\|y^{\mathrm{ref}}\|$, independently
of $\tau$.

Let $r_J:=\mathcal AX_{J+1}-b$. The exact support identity
\eqref{eq:uc-raw-objective-identity} and the terminal accuracy
bound imply
\[
\begin{aligned}
 \langle C,X_{J+1}\rangle-f^*
 =h_{J+1}-e_J+\langle y_{J+1},r_J\rangle\ge2h_{J+1}-h_J-2\eta-M_0\|r_J\|
 \ge-h_J-2\eta-M_0\|r_J\|.
\end{aligned}
\]
On the other hand,
$\mathscr L(X_{J+1},y^{\mathrm{ref}})
\le F(y^{\mathrm{ref}})=f^*$ gives
$\langle C,X_{J+1}\rangle-f^*
\le\langle y^{\mathrm{ref}},r_J\rangle\le M_0\|r_J\|$.
Combining the two sides and substituting
\eqref{eq:pf4-terminal-errors} yields
\begin{equation}
\label{eq:pf4-terminal-objective}
 |\langle C,X_{J+1}\rangle-f^*|
 \le(1+c/2)\tau
       +M_0\sqrt{\frac{2(1+c/4)\tau}{\rho}}.
\end{equation}
Thus the terminal dual distance, primal residual, and absolute primal
objective error are all $O(\sqrt\tau)$ for $0<\tau\le1$, with
constants independent of the target $\tau$.

\emph{Total work and target selection.}
Combining \eqref{eq:pf4-firsthit-work} and
\eqref{eq:pf4-extra-work} bounds all work through this output by
\begin{equation}
\label{eq:pf4-primal-work}
 \sum_{k=0}^{J}n_k
 \le\frac{2h_0+10\mathcal C/c}{(1-\theta)\tau}
       +2+\frac{20\mathcal C}{c\tau}
 =O(\tau^{-1}).
\end{equation}
For sufficiently small $\epsilon>0$, choose
$\tau=\epsilon/(1+c/4)$ and $\eta=c\tau/4$.
The same terminal pair then has dual gap at most $\epsilon$ and
dual-distance and raw primal errors of order $\sqrt\epsilon$,
using $O(\epsilon^{-1})$ QP solves.
Alternatively, taking $\tau$ proportional to $\epsilon^2$, with
a sufficiently small fixed proportionality constant, makes all
three latter errors at most $\epsilon$ in $O(\epsilon^{-2})$
QP solves. This proves the finite-accuracy complexity assertions.
\end{proof}

The proof uses the first-hit index to certify that a suitable output
is attained within the stated work budget. It does not require the
algorithm to evaluate $f^*$ or recognize that index. The actual
acceptance decision uses only $\Delta_{k,i}$ and $e_{k,i}$.
There is also a useful distinction between the terminal and
all-iterate bounds: quadratic growth on the relevant sublevel suffices
for the finite-target argument above, whereas a uniform multiplier
bound is needed for the all-iterate raw objective estimate in
Theorem~\ref{thm:uc-sdp-qg}.

\subsection{Proof of the multi-cone diagonal guarantee}
\label{sec:pf4-product}

To extend the preceding argument, we need to verify that a refreshed
product model contains the same two comparison points used in the
single-block descent estimate. Once this is established, the work
bounds depend on the product-domain curvature and not on how many
blocks are represented exactly.
\begin{proof}[Proof of Theorem~\ref{thm:ca-convergence}\textup{(i)}]
Support maximization on \eqref{eq:ca-sections} separates by block.
At the common trial multiplier, select a support maximizer on each
exact block and a leading rank-one atom, or zero, on each large PSD
block. Together these form a full-domain support maximizer $U_{k,i}$.
The refreshed product model contains $U_{k,i}$ because each large
block retains its new atom, and it contains $X_{k,i+1}$ because each
large block retains the preceding output. Exact blocks retain their
whole sets. Convexity therefore places the segment between these two
points in the next model.

Define $D_{\mathcal A}:=\sup_{X,Z\in\mathcal D}
\|\mathcal A(X-Z)\|$ and $\mathcal C:=\rho D_{\mathcal A}^2$.
For an exact joint correction, its model error is the complete
Frank--Wolfe gap, and the quadratic remainder along the retained
segment is at most $\mathcal C\alpha^2/2$.
The proofs of Lemmas~\ref{lem:pf4-fixed-center} and
\ref{lem:pf4-adaptive-cycle} therefore give the same uniform and
gap-dependent refinement bounds, now counting joint model solves.

The support-model results of Section~\ref{sec:unified-convergence}
apply to this compact convex product domain. Consequently,
Theorem~\ref{thm:uc-primal-average} gives
\eqref{eq:ca-diagonal-rate}; choosing $\eta=\epsilon/4$ and
summing the uniform refinement costs gives $O(\epsilon^{-2})$
work. If the complete penalty satisfies quadratic growth on the
relevant sublevel containing the initial center, the same tuned
tolerance and first-hit argument leading to
\eqref{eq:pf4-firsthit-work} give $O(\epsilon^{-1})$ work for
a current-center penalty gap at most $\epsilon$.
The terminal estimates \eqref{eq:pf4-terminal-errors}--
\eqref{eq:pf4-primal-work} also hold for the product primal output
$X_{J+1}$.

This proves part~\textup{(i)}. The argument uses support separability,
not separability of the quadratic correction: $\mathcal AX-b$ still
couples the optimization variables. The exact blocks appear in the
product domain and its curvature constant, and the improved bound
requires quadratic growth of the complete penalty. All work bounds
count exact joint convex quadratic conic corrections, not the numerical
iterations used to solve them.
\end{proof}

\section{Local convergence of the DD algorithm}
\label{sec:local-analysis}
\label{sec:dd-analysis}

For the single-block analysis in this section, we assume an optimal
pair $(X_\star,y_\star)$ satisfying
Assumption~\ref{ass:sc}, with $X_\star$ the unique primal optimum,
$\tr X_\star<R$, and $1\le s:=\rank X_\star<n$.
Fix $s\le r\le n$ and
$0<\varepsilon\le\sigma_\star/(4\sqrt r)$.
Local exactness holds for any fixed $\rho>0$.
The restriction $2\rho L_{\mathrm{sp}}<1$ is used in the
convergence analysis in Section~\ref{sec:dd-linear};
Assumption~\ref{ass:qg}\textup{(ii)} is needed only for the rates.

The constants and neighborhoods may depend on the fixed problem
data, optimal pair, ranks, and parameters; those used for
convergence may also depend on the quadratic-growth constants.
They are uniform in the iteration index and the admissible
ordered eigenbasis, but need not remain uniform as
$\varepsilon\downarrow0$.
Section~\ref{sec:dd-product} treats the product problem separately
under its standing assumptions and Assumption~\ref{ass:ca-local}.

\paragraph{Outline of the proof.}
The argument proceeds in two steps.
\begin{enumerate}[label=(\roman*)]
\item \emph{Local equivalence to the active-space correction.}
Let $P_{s}(y)$ denote the leading rank-$s$ spectral projector of
$S(y)$, and consider the auxiliary problem
\begin{equation}\label{eq:dd-aux-roadmap}
 \begin{aligned}
 \D_{s}(y)&=\{X\in\D:X=P_{s}(y)XP_{s}(y)\},\\
 X(y)&=\argmin_{X\in\D_{s}(y)}
 \left\{\mathcal J_y(X)=\frac\rho2\|\A(X)-b\|^2-\ip{S(y)}{X}\right\}.
 \end{aligned}
\end{equation}
We show that, in a joint neighborhood of $(y_\star,X_\star)$, the
DD-QP and the auxiliary problem share the unique matrix solution
$X(y)$. Hence, if $V_{k,s}$ contains the first $s$ columns of the
ordered working basis $V_k$, the DD dual update satisfies
\begin{equation}\label{eq:dd-model-roadmap}
 \begin{aligned}
 m_{V_{k,s}}(z)
 &=b^\top z+\max_{X\in\D_{s}(y_k)}\ip{S(z)}{X} =b^\top z+R\max\{0,\lambda_1(V_{k,s}^\top S(z)V_{k,s})\},\\
 y_{k+1}
 &=\argmin_{z\in\R^m}
 \left\{m_{V_{k,s}}(z)+\frac{\|z-y_k\|^2}{2\rho}\right\}
 =y_k+\rho\bigl(\A(X(y_k))-b\bigr).
 \end{aligned}
\end{equation}
The algorithm computes this update through the coefficient QP;
the auxiliary problem serves to analyze it. When $r>s$, local
equivalence concerns $\D_{s}(y_k)$, rather than the full
$r$-dimensional PSD trace ball.
\item \emph{Second-order model accuracy and proximal contraction.}
For a center $y$ in the spectral neighborhood, any $z\in\R^m$,
and $V_{s}\in\operatorname{TopEig}_{s}(S(y))$,
the active spectral model satisfies
\[
 0\le F(z)-m_{V_{s}}(z)\le L_{\mathrm{sp}}\|z-y\|^2.
\]
Together with proximal optimality, this estimate ensures that the
primal--dual iterates remain in the joint neighborhood. Quadratic
growth then yields a linear contraction of the distance to
$\mathcal Y^*$. The Lipschitz continuity of $X(y)$ and the dual
update give the corresponding primal and feasibility estimates.
\end{enumerate}

\subsection{Local spectral structure at the optimum}
\label{subsec:dd-local-spectrum}
\label{sec:dd-spectral}

Recall that $X_\star$ is the unique primal optimum,
$\tr X_\star<R$, $s=\rank X_\star\in\{1,\ldots,n-1\}$, and
$Z_\star=\A^*y_\star-C=-S(y_\star)$ satisfies
$X_\star Z_\star=0$ and $X_\star+Z_\star\succ0$.
Strict complementarity therefore separates the active and inactive
spectral subspaces, as the following lemma shows.

\begin{lemma}[Active spectral gap under strict complementarity]
\label{lem:dd-hidden-gap}
There exist $Q_\star\in O(n)$ and positive diagonal matrices
$\Sigma_\star\in\Sbb^{s}_{++}$ and
$\Lambda_\star\in\Sbb^{n-s}_{++}$ such that
\begin{equation}\label{eq:dd-simultaneous-diagonalization}
 X_\star=Q_\star
       \begin{pmatrix}\Sigma_\star&0\\0&0\end{pmatrix}Q_\star^\top,
 \qquad
 Z_\star=Q_\star
       \begin{pmatrix}0&0\\0&\Lambda_\star\end{pmatrix}Q_\star^\top.
\end{equation}
Define
\begin{equation}\label{eq:dd-optimal-margins}
 \sigma_\star=\lambda_{\min}(\Sigma_\star),\qquad
 \gamma_\star=\lambda_{\min}(\Lambda_\star).
\end{equation}
If $P_\star$ is the orthogonal projector onto $\range X_\star$, then
\begin{equation}\label{eq:dd-hidden-gap}
 \ker Z_\star=\range X_\star,\qquad
 Z_\star\succeq\gamma_\star(I-P_\star),\qquad
 \lambda_{s}(S(y_\star))=0,\quad
 \lambda_{s+1}(S(y_\star))=-\gamma_\star.
\end{equation}
\end{lemma}
\begin{proof}
The symmetric matrices $X_\star$ and $Z_\star$ commute because
$X_\star Z_\star=Z_\star X_\star=0$.
Choose a common orthonormal eigenbasis
$Q_\star\in O(n)$, ordered by nonincreasing eigenvalues of
$X_\star$. The first $s$ eigenvalues are positive, and the
remaining eigenvalues vanish. In this basis, complementarity makes
the first $s$ eigenvalues of $Z_\star$ zero, while strict complementarity makes
the remaining eigenvalues of $Z_\star$ positive. This proves
\eqref{eq:dd-simultaneous-diagonalization}.
The identities and bound in \eqref{eq:dd-hidden-gap} follow from
these diagonal forms and $S(y_\star)=-Z_\star$.
\end{proof}

\begin{remark}\label{rem:dd-active-basis}
Let $U_\star$ consist of the first $s$ columns of $Q_\star$. Then
\[
 X_\star=U_\star\Sigma_\star U_\star^\top,\qquad
 U_\star\in\operatorname{TopEig}_{s}(S(y_\star)),\qquad
 P_\star=U_\star U_\star^\top.
\]
The margin $\sigma_\star$ bounds the positive eigenvalues of the
primal active block, while $\gamma_\star$ separates the active
and inactive spectral subspaces. No spectral gap is required at
the working rank $r$.
\end{remark}

For a symmetric matrix $G$ with $\lambda_{s}(G)>\lambda_{s+1}(G)$,
let $P_{s}(G)$ denote its unique leading rank-$s$ spectral projector.
We abbreviate $P_{s}(y)=P_{s}(S(y))$ whenever this gap is positive.
The next lemma gives a common neighborhood on which the gap
persists and the projector varies Lipschitz continuously.

\begin{lemma}[Uniform spectral gap and projector stability]
\label{lem:dd-spectral-neighborhood}
Choose $R_Y>0$ so that
\begin{equation}\label{eq:dd-spectral-radius}
 \norm{\A} R_Y\le\frac{\gamma_\star}{16},
\end{equation}
and let $\overline B(y_\star,R_Y)$ be the closed Euclidean ball.
Set
\begin{equation}\label{eq:dd-spectral-constants}
 \underline\delta=\frac78\gamma_\star,\qquad
 L_P=\frac{\sqrt2\norm{\A}}{\underline\delta}.
\end{equation}
Then, for all $y,z$ in this ball,
\begin{align}
 \lambda_{s}(S(y))-\lambda_{s+1}(S(y))
       &\ge\underline\delta,\label{eq:dd-uniform-gap}\\
 \norm{P_{s}(y)-P_{s}(z)}_F
       &\le L_P\norm{y-z}_2.\label{eq:dd-projector-lipschitz}
\end{align}
\end{lemma}
\begin{proof}
With the Euclidean norm on $\R^m$ and the Frobenius norm on
$\Sbb^n$, the adjoint $\A^*$ has induced norm
$\|\A^*\|=\|\A\|$. Hence
\[
 \norm{S(y)-S(z)}_2
 \le\norm{S(y)-S(z)}_F
 \le\norm{\A}\norm{y-z}_2.
\]
By Weyl's inequality and Lemma~\ref{lem:dd-hidden-gap},
\[
 \lambda_{s}(S(y))\ge-\norm{\A} R_Y,
 \qquad
 \lambda_{s+1}(S(y))\le-\gamma_\star+\norm{\A} R_Y.
\]
Thus the gap is at least $\gamma_\star-2\norm{\A} R_Y
\ge\underline\delta$.

The Davis--Kahan $\sin\Theta$ theorem \cite{DavisKahan1970}
applied to the leading $s$-dimensional spectral subspaces gives
\[
 \|P_{s}(y)-P_{s}(z)\|_F
 \le\frac{\sqrt2}{\underline\delta}
             \|S(y)-S(z)\|_F
 \le L_P\|y-z\|.
\]
To verify the required separation, observe that every leading
eigenvalue at either center is separated from every inactive
eigenvalue at the other by at least
$\gamma_\star-2\|\mathcal A\|R_Y\ge\underline\delta$.
This establishes \eqref{eq:dd-projector-lipschitz}.
\end{proof}

Primal uniqueness provides a second ingredient: the equality
constraints detect every nonzero perturbation within the active
space. This property will yield strong convexity of the auxiliary
correction objective.

\begin{lemma}[Injectivity on the active space]
\label{lem:dd-injective}
There is a constant $\alpha_\star>0$ such that
\begin{equation}\label{eq:dd-active-injectivity}
 \norm{\A(U_\star ZU_\star^\top)}_2
       \ge\alpha_\star\norm{Z}_F
       \quad\text{for every }Z\in\Sbb^{s},
 \qquad
 \alpha_\star=
 \min_{\substack{Z\in\Sbb^{s}\\\norm{Z}_F=1}}
                  \norm{\A(U_\star ZU_\star^\top)}_2.
\end{equation}
\end{lemma}
\begin{proof}
Suppose, to the contrary, that $Z\ne0$ satisfies
$\A(U_\star ZU_\star^\top)=0$.
Since $\Sigma_\star\succ0$ and $\tr X_\star<R$, for all sufficiently
small $t>0$ the two distinct matrices
\[
 X_\pm=X_\star\pm tU_\star ZU_\star^\top
       =U_\star(\Sigma_\star\pm tZ)U_\star^\top
\]
are positive semidefinite and have trace strictly less than $R$.
They also satisfy $\A(X_\pm)=b$.
The identities $C=\A^*y_\star-Z_\star$ and
$Z_\star U_\star=0$ imply
\[
 \ip{C}{U_\star ZU_\star^\top}
 =y_\star^\top\A(U_\star ZU_\star^\top)
     -\ip{U_\star^\top Z_\star U_\star}{Z}=0.
\]
Thus $X_+$ and $X_-$ are distinct primal optima, contradicting
uniqueness.
The linear map $Z\mapsto\A(U_\star ZU_\star^\top)$ is therefore
injective. On the compact unit sphere of $\Sbb^{s}$, the norm of
its image attains a positive minimum $\alpha_\star$.
The bound for arbitrary $Z$ follows by homogeneity.
\end{proof}

We will also compare auxiliary solutions at nearby dual optima.
The next lemma shows that these optima share the same active space.

\begin{lemma}[Active space at nearby dual optima]
\label{lem:dd-nearby-opt}
Let $t_\star=R-\tr X_\star>0$ and
$\mathcal Y^*=\argmin F$. For every $y\in\R^m$,
\begin{align}
 F(y)-f^*
 &= R[\lambda_1(S(y))]_+-\ip{S(y)}{X_\star}\nonumber\\
 &=t_\star[\lambda_1(S(y))]_+
   +\ip{[\lambda_1(S(y))]_+I-S(y)}{X_\star}
 \ge t_\star[\lambda_1(S(y))]_+.
 \label{eq:dd-gap-identity}
\end{align}
Every $z\in\mathcal Y^*$ satisfies
$S(z)\preceq0$ and $S(z)P_\star=0$. If also
$\norm{\A}\norm{z-y_\star}_2\le\gamma_\star/2$, then
\begin{equation}\label{eq:dd-nearby-optimal-gap}
 -S(z)\succeq\frac{\gamma_\star}{2}(I-P_\star),
 \qquad \ker S(z)=\range X_\star.
\end{equation}
\end{lemma}
\begin{proof}
Primal feasibility gives
$\ip{S(y)}{X_\star}=\ip{C}{X_\star}-b^\top y$.
Substituting $f^*=\ip{C}{X_\star}$ into the definition of
$F$ gives the first equality in \eqref{eq:dd-gap-identity}.
Adding and subtracting
$[\lambda_1(S(y))]_+\tr X_\star$ gives the second.
The matrix $[\lambda_1(S(y))]_+I-S(y)$ is positive semidefinite,
so its inner product with $X_\star\succeq0$ is nonnegative.

If $z\in\mathcal Y^*$, the left-hand side of
\eqref{eq:dd-gap-identity} vanishes. Since $t_\star>0$, we obtain
$[\lambda_1(S(z))]_+=0$, hence $S(z)\preceq0$, and
$\ip{-S(z)}{X_\star}=0$. For positive semidefinite matrices $B,X$,
the identity $\tr(BX)=\norm{B^{1/2}X^{1/2}}_F^2$ shows that
$\tr(BX)=0$ implies $BX=0$. Applying this with $B=-S(z)$ yields
$S(z)X_\star=0$, and thus $S(z)P_\star=0$ because $X_\star$
is invertible on its range.
For any $v\perp\range X_\star$, Lemma~\ref{lem:dd-hidden-gap}
now gives
\begin{align*}
 v^\top[-S(z)]v
 &\ge\left(\gamma_\star-\norm{S(z)-S(y_\star)}_2\right)
                   \norm{v}_2^2\\
 &\ge\left(\gamma_\star-\norm{\A}\norm{z-y_\star}_2\right)
                   \norm{v}_2^2
 \ge\frac{\gamma_\star}{2}\norm{v}_2^2.
\end{align*}
Since $S(z)P_\star=0$, the active and cross blocks vanish.
Together with the preceding bound, this proves
\eqref{eq:dd-nearby-optimal-gap}.
\end{proof}

\subsection{The auxiliary minimizer on the active space}
\label{subsec:dd-auxiliary}
\label{sec:dd-certificate}

We analyze the auxiliary problem on the full $s$-dimensional active
space using a Lipschitz orthonormal frame. This gives a fixed feasible
set on which to compare the minimizers at nearby dual points, without
assuming differentiability of individual eigenvectors.

Let $R_Y$ and $L_P$ be as in Lemma~\ref{lem:dd-spectral-neighborhood},
and define
\begin{equation}
\label{eq:dd-frame-radius}
 R_0:=\min\left\{R_Y,\frac{1}{4(1+L_P)}\right\},\qquad
 L_U:=2\sqrt2 L_P.
\end{equation}
For $y\in\overline B(y_\star,R_0)$, set
\begin{equation}
\label{eq:dd-frame}
 C_y:=U_\star^\top P_{s}(y)U_\star,\qquad
 U(y):=P_{s}(y)U_\star C_y^{-1/2}.
\end{equation}

\begin{proposition}[A local Lipschitz orthonormal frame]
\label{prop:dd-frame}
For every $y\in\overline B(y_\star,R_0)$,
\[
 \tfrac34 I_{s}\preceq C_y\preceq I_{s},\qquad
 U(y)\in\St(n,s),\qquad
 \range U(y)=\range P_{s}(y),\qquad U(y_\star)=U_\star.
\]
Moreover, for all $y,z\in\overline B(y_\star,R_0)$,
\begin{equation}
\label{eq:dd-frame-lipschitz}
 \norm{U(y)-U(z)}_F\le L_U\norm{y-z}.
\end{equation}
\end{proposition}
\begin{proof}
Since $C_{y_\star}=I_{s}$,
\[
 \norm{C_y-I_{s}}_{\op}
 \le\norm{P_{s}(y)-P_\star}_{\op}
 \le L_P\norm{y-y_\star}\le\tfrac14.
\]
This proves the lower bound; the upper bound follows from
$0\preceq P_{s}(y)\preceq I$. The projector identity $P_{s}(y)^2=P_{s}(y)$ gives
\[
 U(y)^\top U(y)
 =C_y^{-1/2}U_\star^\top P_{s}(y)U_\star C_y^{-1/2}=I_{s}.
\]
The $s$ orthonormal columns lie in the $s$-dimensional range of
$P_{s}(y)$ and hence span it. Evaluating the definition at $y_\star$
gives the remaining identity.

For the Lipschitz estimate, we use the elementary bound
\begin{equation}
\label{eq:dd-inverse-root}
 \norm{M^{-1/2}-N^{-1/2}}_F
 \le\frac{1}{2c^{3/2}}\norm{M-N}_F
 \qquad(M,N\succeq cI,\ c>0).
\end{equation}
Indeed, set $A=M^{1/2}$ and $B=N^{1/2}$. Diagonalizing $A$ and $B$
in the identity $A(A-B)+(A-B)B=M-N$ gives
$\norm{A-B}_F\le\norm{M-N}_F/(2\sqrt c)$.
The identity $A^{-1}-B^{-1}=A^{-1}(B-A)B^{-1}$ then yields
\eqref{eq:dd-inverse-root}.
Applying this bound with $c=1/2$ and using $C_y,C_z\succeq I_s/2$ gives
\[
 \norm{C_y^{-1/2}}_{\op}\le\sqrt2,\qquad
 \norm{C_y^{-1/2}-C_z^{-1/2}}_F
 \le\sqrt2\norm{C_y-C_z}_F.
\]
Expanding the difference in \eqref{eq:dd-frame} as
\[
 (P_{s}(y)-P_{s}(z))U_\star C_y^{-1/2}
 +P_{s}(z)U_\star(C_y^{-1/2}-C_z^{-1/2})
\]
and using $\norm{C_y-C_z}_F\le\norm{P_{s}(y)-P_{s}(z)}_F$ bounds its
Frobenius norm by $2\sqrt2\norm{P_{s}(y)-P_{s}(z)}_F$.
Lemma~\ref{lem:dd-spectral-neighborhood} then gives
\eqref{eq:dd-frame-lipschitz}.
\end{proof}

The frame $U(y)$ need not diagonalize $S(y)$ column by column; it provides
coordinates for the entire active space. The algorithm continues to use
an ordered eigenframe from $\operatorname{TopEig}_r(S(y))$. The Lipschitz
bound on the frame transfers injectivity from the optimal active space
to nearby active spaces.

\begin{lemma}[Uniform injectivity on nearby active spaces]
\label{lem:dd-transfer-injective}
Let $\alpha_\star>0$ be the constant in Lemma~\ref{lem:dd-injective} and
define
\begin{equation}
\label{eq:dd-injectivity-radius}
 R_1:=\min\left\{R_0,
       \frac{\alpha_\star}{4\norm{\A} L_U}\right\}.
\end{equation}
Then, for every $y\in\overline B(y_\star,R_1)$ and $Z\in\Sbb^{s}$,
\begin{equation}
\label{eq:dd-uniform-injectivity}
 \norm{\A\bigl(U(y)ZU(y)^\top\bigr)}
 \ge\frac{\alpha_\star}{2}\norm{Z}_F.
\end{equation}
\end{lemma}
\begin{proof}
For any $y,z\in\overline B(y_\star,R_0)$,
\begin{align*}
 U(y)ZU(y)^\top-U(z)ZU(z)^\top
 ={}&(U(y)-U(z))ZU(y)^\top\\
 &+U(z)Z(U(y)-U(z))^\top.
\end{align*}
Consequently,
\begin{equation}
\label{eq:dd-lift-lipschitz}
 \norm{U(y)ZU(y)^\top-U(z)ZU(z)^\top}_F
 \le 2L_U\norm{y-z}\norm{Z}_F.
\end{equation}
Combining the triangle inequality, Lemma~\ref{lem:dd-injective}, and
\eqref{eq:dd-lift-lipschitz} with $z=y_\star$ gives
\begin{align*}
 \norm{\A\bigl(U(y)ZU(y)^\top\bigr)}
 &\ge\norm{\A(U_\star ZU_\star^\top)}
   -\norm{\A}
       \norm{U(y)ZU(y)^\top-U_\star ZU_\star^\top}_F\\
 &\ge\bigl(\alpha_\star-2\norm{\A} L_U R_1\bigr)\norm{Z}_F
 \ge\frac{\alpha_\star}{2}\norm{Z}_F.
\end{align*}
\end{proof}

Let $\Theta_{s}:=\{W\in\Sbb^{s}:W\succeq0,\ \tr W\le R\}$. In the frame
\eqref{eq:dd-frame}, the auxiliary feasible set and objective are
\begin{equation}
\label{eq:dd-aux-coordinates}
 \D_{s}(y)=\{U(y)WU(y)^\top:W\in\Theta_{s}\},\qquad
 q_y(W):=\mathcal J_y\bigl(U(y)WU(y)^\top\bigr),
\end{equation}
with
\begin{equation}
\label{eq:dd-q-coordinate}
 q_y(W)=\frac\rho2
        \norm{\A\bigl(U(y)WU(y)^\top\bigr)-b}^2
       -\ip{S(y)}{U(y)WU(y)^\top}.
\end{equation}
The set $\Theta_{s}$ is independent of $y$, allowing us to compare
optimality conditions at nearby dual points. Uniform injectivity gives
the strong convexity needed for this comparison.

\begin{theorem}[Uniqueness and Lipschitz continuity of the auxiliary minimizer]
\label{thm:dd-W}
For every $y\in\overline B(y_\star,R_1)$, the problem
\begin{equation}
\label{eq:dd-W-definition}
 W(y):=\argmin_{W\in\Theta_{s}}q_y(W)
\end{equation}
has a unique solution. It satisfies $W(y_\star)=\Sigma_\star$ and
\begin{equation}
\label{eq:dd-W-lipschitz}
 \norm{W(y)-W(z)}_F\le L_W\norm{y-z}
 \qquad\bigl(y,z\in\overline B(y_\star,R_1)\bigr),
\end{equation}
for some finite constant $L_W>0$.
\end{theorem}
\begin{proof}
\emph{(1) Strong convexity and uniqueness.}
For $W,Z\in\Sbb^{s}$, differentiation along $W+tZ$ gives
\begin{equation}
\label{eq:dd-directional-derivative}
 \begin{aligned}
 Dq_y(W)[Z]
 ={}&\rho
    \ip{\A\bigl(U(y)WU(y)^\top\bigr)-b}
       {\A\bigl(U(y)ZU(y)^\top\bigr)}\\
 &-\ip{S(y)}{U(y)ZU(y)^\top}.
 \end{aligned}
\end{equation}
Expanding the squared residual and using
\eqref{eq:dd-uniform-injectivity} yields
\begin{equation}
\label{eq:dd-strong-expansion}
 \begin{aligned}
 q_y(W+Z)-q_y(W)-Dq_y(W)[Z]
 &=\frac\rho2\norm{\A\bigl(U(y)ZU(y)^\top\bigr)}^2\\
 &\ge\frac{\rho\alpha_\star^2}{8}\norm{Z}_F^2.
 \end{aligned}
\end{equation}
Thus $q_y$ is strongly convex on $\Sbb^{s}$, with modulus
$\rho\alpha_\star^2/4$. The set $\Theta_{s}$ is nonempty, compact, and
convex. Continuity therefore gives existence, and strong convexity gives
uniqueness.

\emph{(2) Identification at $y_\star$.}
The relations $S(y_\star)U_\star=0$ and $U(y_\star)=U_\star$ imply
$q_{y_\star}(W)\ge0$ for all $W\in\Theta_{s}$. Moreover,
$\Sigma_\star\in\Theta_{s}$ and
$\A(U_\star\Sigma_\star U_\star^\top)=\A(X_\star)=b$, so
$q_{y_\star}(\Sigma_\star)=0$. Uniqueness then gives
$W(y_\star)=\Sigma_\star$.

\emph{(3) Lipschitz continuity.}
Fix $y,z\in\overline B(y_\star,R_1)$ and write
$W_y=W(y)$, $W_z=W(z)$, and $\Delta W=W_y-W_z$.
Since both problems have the same convex feasible set $\Theta_{s}$,
first-order optimality gives
\[
 Dq_y(W_y)[W_z-W_y]\ge0,\qquad
 Dq_z(W_z)[W_y-W_z]\ge0.
\]
Subtracting the derivative at $W_z$ with parameter $y$ and using
uniform injectivity, we obtain
\begin{equation}
\label{eq:dd-two-optimality}
 \begin{aligned}
 \frac{\rho\alpha_\star^2}{4}\norm{\Delta W}_F^2
 &\le\rho\norm{\A\bigl(U(y)\Delta WU(y)^\top\bigr)}^2\\
 &=(Dq_y(W_y)-Dq_y(W_z))[\Delta W]\\
 &\le(Dq_z(W_z)-Dq_y(W_z))[\Delta W].
 \end{aligned}
\end{equation}
For the derivative estimate, define the finite constants
\begin{equation}
\label{eq:dd-derivative-constants}
 \begin{aligned}
 K_S&:=\norm{S(y_\star)}_{\op}+\norm{\A} R_0,\\
 L_{\mathrm{der}}
 &:=2\rho\norm{\A}L_U(2R\norm{\A}+\norm{b})
     +\norm{\A}+2K_S L_U,\\
 L_W&:=\frac{4 L_{\mathrm{der}}}{\rho\alpha_\star^2}.
 \end{aligned}
\end{equation}

We next bound the change in the derivative with its matrix argument
held fixed.
For $W\in\Theta_{s}$, we have $\norm W_F\le R$ and hence
\begin{align*}
 \norm{\A\bigl(U(y)WU(y)^\top\bigr)-b}
 &\le R\norm{\A}+\norm{b},\\
 \norm{\A\bigl(U(y)WU(y)^\top-U(z)WU(z)^\top\bigr)}
 &\le2R\norm{\A}L_U\norm{y-z}.
\end{align*}
For a direction $Z\in\Sbb^{s}$,
\begin{align*}
 \norm{\A\bigl(U(y)ZU(y)^\top\bigr)}
 &\le\norm{\A}\norm{Z}_F,\\
 \norm{\A\bigl(U(y)ZU(y)^\top-U(z)ZU(z)^\top\bigr)}
 &\le2\norm{\A} L_U\norm{y-z}\norm{Z}_F.
\end{align*}
In the quadratic part of \eqref{eq:dd-directional-derivative}, adding
and subtracting an intermediate inner product and applying the four
bounds above shows that its change is at most
\[
 2\rho\norm{\A}L_U(2R\norm{\A}+\norm{b})
 \norm{y-z}\norm{Z}_F.
\]
For the linear part, write
\begin{align*}
 &\ip{S(y)}{U(y)ZU(y)^\top}
   -\ip{S(z)}{U(z)ZU(z)^\top}\\
 ={}&\ip{S(y)-S(z)}{U(y)ZU(y)^\top}\\
 &+\ip{S(z)}{(U(y)-U(z))ZU(y)^\top}
  +\ip{S(z)}{U(z)Z(U(y)-U(z))^\top}.
\end{align*}
The first term is bounded in absolute value by
$\norm{\A}\norm{y-z}\norm{Z}_F$.
For the second term, cyclicity of the trace and Cauchy--Schwarz give
\[
 \left|\ip{S(z)}{(U(y)-U(z))ZU(y)^\top}\right|
 \le\norm{S(z)}_{\op}\norm{U(y)-U(z)}_F\norm{Z}_F.
\]
The same bound holds for the third term. Since
$\norm{S(z)}_{\op}\le K_S$, these estimates yield
\begin{equation}
\label{eq:dd-derivative-lipschitz}
 \left|Dq_y(W)[Z]-Dq_z(W)[Z]\right|
 \le L_{\mathrm{der}}\norm{y-z}\norm{Z}_F
 \qquad(W\in\Theta_{s},\ Z\in\Sbb^{s}).
\end{equation}
Substitute $W=W_z$ and $Z=\Delta W$ into
\eqref{eq:dd-derivative-lipschitz} and combine with
\eqref{eq:dd-two-optimality}. If $\Delta W\ne0$, divide by
$\norm{\Delta W}_F$; if $\Delta W=0$, the conclusion is immediate.
This proves \eqref{eq:dd-W-lipschitz}.
\end{proof}

The coordinate minimizer gives a stable primal minimizer on the active
space. Shrinking the neighborhood also preserves positive definiteness
on this space and a strict trace margin.

\begin{corollary}[Stability and strict feasibility on the active space]
\label{cor:dd-X}
Let $t_\star:=R-\tr X_\star>0$ and
$\sigma_\star:=\lambda_{\min}(\Sigma_\star)>0$. Define
\begin{equation}
\label{eq:dd-aux-radius}
 \begin{aligned}
 R_{\mathrm{aux}}
 &:=\min\left\{R_1,\frac{\sigma_\star}{2(1+L_W)},
                    \frac{t_\star}{2\sqrt{s}(1+L_W)}\right\},\\
 X(y)&:=U(y)W(y)U(y)^\top,\qquad L_X:=L_W+2R L_U.
 \end{aligned}
\end{equation}
For $y\in\overline B(y_\star,R_{\mathrm{aux}})$,
\begin{equation}
\label{eq:dd-aux-interior}
 W(y)\succeq\frac{\sigma_\star}{2}I_{s},
 \qquad \tr W(y)\le R-\frac{t_\star}{2}.
\end{equation}
Moreover, $X(y)$ is the unique solution of
$\min_{X\in\D_{s}(y)}\mathcal J_y(X)$. It satisfies
$\rank X(y)=s$, $X(y_\star)=X_\star$, and
\begin{equation}
\label{eq:dd-X-lipschitz}
 \norm{X(y)-X(z)}_F\le L_X\norm{y-z}
 \qquad
 \bigl(y,z\in\overline B(y_\star,R_{\mathrm{aux}})\bigr).
\end{equation}
\end{corollary}
\begin{proof}
Theorem~\ref{thm:dd-W} gives
$\norm{W(y)-\Sigma_\star}_F\le L_W R_{\mathrm{aux}}$.
Weyl's inequality and
$|\tr(W(y)-\Sigma_\star)|\le\sqrt{s}\norm{W(y)-\Sigma_\star}_F$
therefore yield \eqref{eq:dd-aux-interior}.
The map $W\mapsto U(y)WU(y)^\top$ is a bijection from $\Theta_{s}$ to
$\D_{s}(y)$, with inverse $X\mapsto U(y)^\top XU(y)$, and preserves the
objective in \eqref{eq:dd-aux-coordinates}. Uniqueness of the coordinate
minimizer therefore gives uniqueness of the auxiliary primal solution.
The same map preserves rank and gives
$X(y_\star)=U_\star\Sigma_\star U_\star^\top=X_\star$.
Finally, expand
\begin{align*}
 X(y)-X(z)
 ={}&U(y)(W(y)-W(z))U(y)^\top\\
 &+(U(y)-U(z))W(z)U(y)^\top
   +U(z)W(z)(U(y)-U(z))^\top.
\end{align*}
Since $\norm{W(z)}_F\le R$, the sum of the norms of the three terms is
at most $(L_W+2R L_U)\norm{y-z}$, which proves
\eqref{eq:dd-X-lipschitz}.
\end{proof}

The associated auxiliary dual update is
\begin{equation}
\label{eq:dd-Phi}
 \Phi(y):=y+\rho\bigl(\A(X(y))-b\bigr).
\end{equation}
It satisfies $\Phi(y_\star)=y_\star$ and is Lipschitz continuous on
$\overline B(y_\star,R_{\mathrm{aux}})$ by Corollary~\ref{cor:dd-X}.
Strict feasibility of the coordinate minimizer gives the following
stationarity identities on the entire active space.

\begin{lemma}[Stationarity on the active space]
\label{lem:dd-active-stationary}
For every $y\in\overline B(y_\star,R_{\mathrm{aux}})$,
\begin{equation}
\label{eq:dd-active-stationarity}
 U(y)^\top S(\Phi(y))U(y)=0,
 \qquad \ip{S(\Phi(y))}{X(y)}=0.
\end{equation}
The compressed matrix is also zero in every other orthonormal frame of
$\range P_{s}(y)$. Furthermore, for every
$z\in\mathcal Y^*\cap\overline B(y_\star,R_{\mathrm{aux}})$,
\begin{equation}
\label{eq:dd-aux-optimal-fix}
 P_{s}(z)=P_\star,\qquad X(z)=X_\star,\qquad \Phi(z)=z.
\end{equation}
\end{lemma}
\begin{proof}
By \eqref{eq:dd-aux-interior}, $W(y)$ is positive definite with trace
strictly less than $R$. Thus for every $Z\in\Sbb^{s}$, both
$W(y)+tZ$ and $W(y)-tZ$ belong to $\Theta_{s}$ for sufficiently small
$t>0$. First-order optimality therefore implies that the derivative
vanishes in every direction. Substituting
\eqref{eq:dd-Phi} into \eqref{eq:dd-directional-derivative} gives
\[
 0=Dq_y(W(y))[Z]
   =-\ip{U(y)^\top S(\Phi(y))U(y)}Z
 \qquad(Z\in\Sbb^{s}).
\]
Taking $Z=U(y)^\top S(\Phi(y))U(y)$ proves the first identity in
\eqref{eq:dd-active-stationarity}; taking its inner product with $W(y)$
proves the second. Every other orthonormal frame of the same space has
the form $U(y)O$ for an orthogonal $O$, and its compression is
$O^\top0O=0$.

For a dual optimum $z$ in the stated ball,
Lemma~\ref{lem:dd-nearby-opt} gives
$\ker S(z)=\range X_\star$ and hence $P_{s}(z)=P_\star$.
Therefore $\ip{S(z)}X=0$ for every $X\in\D_{s}(z)$, so $\mathcal J_z(X)\ge0$
on this set. The feasible matrix $X_\star$ attains zero because
$\A(X_\star)=b$. Corollary~\ref{cor:dd-X} therefore gives $X(z)=X_\star$,
and the definition of $\Phi$ yields $\Phi(z)=z$.
\end{proof}

\subsection{Local exactness of the DD correction}
\label{sec:dd-exactness}

We now compare the DD correction with the auxiliary problem on the
current active space. The following theorem identifies a joint
neighborhood of the current dual variable and the previous primal
matrix in which the two problems have the same unique matrix
minimizer. This local statement does not assume convergence of an
algorithmic sequence.

\begin{theorem}[Local exactness and uniqueness of the DD correction]
\label{thm:dd-exactness}
Suppose Assumption~\ref{ass:sc} holds, $X_\star$ is the unique
primal optimum, and $1\le s=\rank X_\star<n$. Fix $\rho>0$ and
\begin{equation}\label{eq:dd-epsilon-choice}
 s\le r\le n,\qquad
 0<\varepsilon\le\frac{\sigma_\star}{4\sqrt r}.
\end{equation}
There exist $a_y\in(0,R_{\mathrm{aux}})$ and $a_X>0$ such that, whenever
\begin{equation}\label{eq:dd-joint-neighborhood}
 \norm{y-y_\star}\le a_y,\qquad
 X^-\in\D,\quad \norm{X^--X_\star}_F\le a_X,\qquad
 V\in\operatorname{TopEig}_r(S(y)),
\end{equation}
the reverse Cholesky factor
$L=\operatorname{chol}(V^\top X^-V+\varepsilon I_r)$ satisfies
\begin{equation}\label{eq:dd-unique-exactness}
 \argmin_{X\in\mathcal K(V,L)}\mathcal J_y(X)
 =\{X(y)\}
 =\argmin_{X\in\D_{s}(y)}\mathcal J_y(X).
\end{equation}
In particular, the primal output has rank $s$ and the dual update is
$\Phi(y)=y+\rho(\A(X(y))-b)$.
The conclusion holds uniformly over all admissible spectral bases $V$.
The uniqueness assertion concerns the matrix output; its atomic
coefficients need not be unique.
\end{theorem}

The proof requires two properties: the auxiliary solution must be
feasible in the DD model, and atoms involving additional directions
must have strictly negative support at $\Phi(y)$. We first introduce
continuous coordinate maps in which these properties can be expressed.

\begin{definition}[Active coordinates and normalized atoms]
\label{def:dd-maps}
Fix $\varepsilon>0$. For $X^-\in\D$ and $V\in\St(n,r)$, write
\begin{equation}\label{eq:dd-block-coordinates}
 V=[V_A,V_I],\qquad
 L=\operatorname{chol}(V^\top X^-V+\varepsilon I_r)
   =\begin{pmatrix}L_A&L_{AI}\\0&L_I\end{pmatrix},
\end{equation}
where $V_A$ has $s$ columns and $L_A$ is $s\times s$.
Define the following continuous maps:
\begin{align}
 T_A^\varepsilon:
 B(y_\star,R_{\mathrm{aux}})\times\D\times\St(n,r)
 &\longrightarrow\Sbb^{s},
 \nonumber\\[-2pt]
 T_A^\varepsilon(y,X^-,V)
 &=L_A^{-1}V_A^\top X(y)V_A L_A^{-\top},
 \label{eq:dd-TA-map}\\
 a_z^\varepsilon:\D\times\St(n,r)&\longrightarrow\mathbb R^n,
 \nonumber\\[-2pt]
 a_z^\varepsilon(X^-,V)&=\frac{VLz}{\norm{VLz}},
 \qquad z\in\mathcal V_r.
 \label{eq:dd-atom-map}
\end{align}
Thus $A_z=R a_z^\varepsilon(a_z^\varepsilon)^\top$ is the trace-$R$ matrix
atom from Proposition~\ref{prop:dd-K-hull}. Partition the direction set as
\begin{equation}\label{eq:dd-direction-partition}
 \mathcal V_A=\{z\in\mathcal V_r:z_{s+1:r}=0\},\qquad
 \mathcal V_I=\mathcal V_r\setminus\mathcal V_A.
\end{equation}
The second set is empty when $r=s$.
\end{definition}

These maps are continuous on their full stated domains; no restriction
to spectral bases is needed. Indeed, $X(y)$ is continuous, the matrix
$V^\top X^-V+\varepsilon I_r$ is positive definite, and reverse Cholesky
factorization is continuous. Its leading triangular block is invertible,
so block extraction and inversion preserve continuity. Moreover,
\begin{equation}\label{eq:dd-atom-denominator}
 \norm{VLz}=\norm{Lz}\ge\sqrt\varepsilon\norm{z}>0,
\end{equation}
which gives continuity of each normalized atom.

The next lemma converts the coordinate and support conditions into an
optimality certificate. Strict negativity of the additional atoms also
allows us to exclude them from any optimal representation.

\begin{lemma}[An optimality certificate for the DD correction]
\label{lem:dd-sufficiency}
Let $(y,X^-,V)\in
B(y_\star,R_{\mathrm{aux}})\times\D\times\St(n,r)$ and $\varepsilon>0$.
Suppose
\begin{equation}\label{eq:dd-sufficient-weak}
 \begin{gathered}
 V\in\operatorname{TopEig}_r(S(y)),\qquad
 T_A^\varepsilon(y,X^-,V)\in\DD_{s},\\
 (a_z^\varepsilon)^\top S(\Phi(y))a_z^\varepsilon\le0
 \quad\text{for every }z\in\mathcal V_I.
 \end{gathered}
\end{equation}
Then $X(y)\in\argmin_{X\in\mathcal K(V,L)}\mathcal J_y(X)$, where
$L=\operatorname{chol}(V^\top X^-V+\varepsilon I_r)$.
If the last inequality is strict for every $z\in\mathcal V_I$, then
\begin{equation}\label{eq:dd-sufficient-unique}
 \argmin_{X\in\mathcal K(V,L)}\mathcal J_y(X)=\{X(y)\}.
\end{equation}
When $r=s$, the strict-sign condition is vacuous and the minimizer is unique.
\end{lemma}
\begin{proof}
We first verify feasibility of the auxiliary minimizer.
Set $T=\diag(T_A^\varepsilon,0)\in\DD_r$. The upper triangular structure
in~\eqref{eq:dd-block-coordinates} gives
\begin{align*}
 VLTL^\top V^\top
 &=V_AL_AT_A^\varepsilon L_A^\top V_A^\top\\
 &=V_AV_A^\top X(y)V_AV_A^\top=X(y),
\end{align*}
because $V_AV_A^\top=P_{s}(y)$ and $X(y)\in\D_{s}(y)$.
Since $\tr X(y)<R$ by Corollary~\ref{cor:dd-X}, the candidate belongs to
$\mathcal K(V,L)$, including when $L_{AI}\ne0$.

We next establish optimality. For any $X\in\mathcal K(V,L)$, expanding
the squared residual in $\mathcal J_y$ gives
\begin{align}
 \mathcal J_y(X)-\mathcal J_y(X(y))
 &=\frac\rho2\norm{\A(X-X(y))}^2
  +\ip{\rho\A^*(\A(X(y))-b)-S(y)}{X-X(y)}
 \nonumber\\
 &=\frac\rho2\norm{\A(X-X(y))}^2
  -\ip{S(\Phi(y))}{X-X(y)}.
 \label{eq:dd-exact-difference}
\end{align}
By Proposition~\ref{prop:dd-K-hull}, write
\begin{equation}\label{eq:dd-competitor-atoms}
 X=\sum_{z\in\mathcal V_r}\alpha_z A_z,
 \qquad \alpha_z\ge0,\qquad \sum_z\alpha_z\le1.
\end{equation}
For $z\in\mathcal V_A$, triangularity gives
$VLz=V_AL_Az_A\in\range P_{s}(y)$. Lemma~\ref{lem:dd-active-stationary}
therefore yields
\begin{equation}\label{eq:dd-active-zero}
 (a_z^\varepsilon)^\top S(\Phi(y))a_z^\varepsilon=0,
 \qquad
 \ip{S(\Phi(y))}{X(y)}=0.
\end{equation}
The sign condition on the remaining atoms, together
with~\eqref{eq:dd-exact-difference}, implies
$\mathcal J_y(X)\ge \mathcal J_y(X(y))$, as required.

It remains to establish uniqueness under the strict sign condition.
If all inactive-atom inequalities are strict, equality forces both
$\A(X-X(y))=0$ and $\alpha_z=0$ for every $z\in\mathcal V_I$.
Consequently, $X-X(y)=U(y)ZU(y)^\top$ for a symmetric $Z$.
The uniform injectivity bound from Lemma~\ref{lem:dd-transfer-injective}
then gives
\[
 0=\norm{\A(X-X(y))}\ge\frac{\alpha_\star}{2}\norm{Z}_F,
\]
so $X=X(y)$. The same argument applies directly when $r=s$.
\end{proof}

\begin{remark}
The nonstrict inequalities in~\eqref{eq:dd-sufficient-weak} suffice
for optimality. The strict inequalities used below also exclude
inactive atoms from every optimal representation and hence give
uniqueness of the matrix minimizer.
\end{remark}

We now verify these conditions at the optimal parameters. The next
lemma gives strict margins that are uniform over the choice of
spectral basis, allowing us to pass to a common neighborhood below.

\begin{lemma}[Uniform margins at the optimal pair]
\label{lem:dd-optimal-margins}
For every $V\in\operatorname{TopEig}_r(S(y_\star))$ and every
$0<\varepsilon\le\sigma_\star/(4\sqrt r)$, set
\[
 T_A^\star=T_A^\varepsilon(y_\star,X_\star,V),\qquad
 a_z^\star(\varepsilon)=a_z^\varepsilon(X_\star,V),\qquad
 \kappa_\varepsilon=\frac{\gamma_\star\varepsilon}{4(R+\varepsilon)}>0.
\]
Then
\begin{align}
 (T_A^\star)_{ii}-\sum_{j\ne i}|(T_A^\star)_{ij}|
 &\ge\frac34, &&1\le i\le s,
 \label{eq:dd-center-DD}\\
 (a_z^\star(\varepsilon))^\top S(y_\star)a_z^\star(\varepsilon)
 &\le-2\kappa_\varepsilon, &&z\in\mathcal V_I.
 \label{eq:dd-center-negative}
\end{align}
The constants in both bounds are independent of the choice of $V$.
\end{lemma}
\begin{proof}
We first bound the diagonal-dominance margins of the active block.
The active gap implies that $V_A$ spans $\range X_\star$ and $V_I$
lies in its orthogonal complement. Thus,
\[
 V^\top X_\star V=\begin{pmatrix}W_A^\star&0\\0&0\end{pmatrix},
 \qquad W_A^\star=V_A^\top X_\star V_A\succeq\sigma_\star I_{s}.
\]
Uniqueness of the reverse Cholesky factor gives
\begin{equation}\label{eq:dd-center-L}
 L=\begin{pmatrix}L_A&0\\0&\sqrt\varepsilon I_{r-s}\end{pmatrix},
 \qquad L_AL_A^\top=W_A^\star+\varepsilon I_{s}.
\end{equation}
It follows that
\begin{equation}\label{eq:dd-center-T}
 T_A^\star=I_{s}-\varepsilon L_A^{-1}L_A^{-\top},\qquad
 \norm{T_A^\star-I_{s}}_{\mathrm{op}}
 \le\frac{\varepsilon}{\sigma_\star+\varepsilon}.
\end{equation}
The norm bound follows from the smallest singular value of $L_A$,
without interchanging the factors in $L_A^{-1}L_A^{-\top}$.
For any symmetric $E$, applying Cauchy--Schwarz to its $i$th row gives
$\sum_j|E_{ij}|\le\sqrt{s}\norm{E}_{\mathrm{op}}$.
Applying this to $E=T_A^\star-I_{s}$ yields
\[
 (T_A^\star)_{ii}-\sum_{j\ne i}|(T_A^\star)_{ij}|
 \ge1-\frac{\sqrt{s}\,\varepsilon}{\sigma_\star+\varepsilon}
 >1-\frac{\sqrt{s}\,\varepsilon}{\sigma_\star}\ge\frac34.
\]

We next bound the support of each additional atom.
For $z\in\mathcal V_I$, the form of the directions $e_i$ and $(e_i\pm e_j)/\sqrt2$
gives $\norm{z_I}^2\ge\norm{z}^2/2$. Equation~\eqref{eq:dd-center-L}
shows that the inactive component of $VLz$ is
$\sqrt\varepsilon V_Iz_I$. Since $S(y_\star)$ vanishes on the active
space and is bounded above by $-\gamma_\star I$ on its orthogonal
complement, while
$\norm{Lz}^2\le(\tr X_\star+\varepsilon)\norm{z}^2
\le(R+\varepsilon)\norm{z}^2$, we obtain
\[
 (a_z^\star(\varepsilon))^\top S(y_\star)a_z^\star(\varepsilon)
 \le-\frac{\gamma_\star\varepsilon\norm{z_I}^2}{\norm{Lz}^2}
 \le-\frac{\gamma_\star\varepsilon}{2(R+\varepsilon)}
 =-2\kappa_\varepsilon.
\]
\end{proof}

The strict margins at the optimal pair persist in a joint neighborhood.
The next lemma makes the uniformity over spectral bases explicit by
combining continuity with compactness of the Stiefel manifold.

\begin{lemma}[Uniform margins in a joint neighborhood]
\label{lem:dd-uniform-margins}
Fix $\varepsilon$ as in~\eqref{eq:dd-epsilon-choice} and set
$\kappa=\kappa_\varepsilon$. There exist
$a_y\in(0,R_{\mathrm{aux}})$ and $a_X>0$ such that every triple
in~\eqref{eq:dd-joint-neighborhood} satisfies
\begin{align}
 (T_A^\varepsilon)_{ii}-\sum_{j\ne i}|(T_A^\varepsilon)_{ij}|
 &\ge\frac12, &&1\le i\le s,
 \label{eq:dd-near-DD}\\
 (a_z^\varepsilon)^\top S(\Phi(y))a_z^\varepsilon
 &\le-\kappa, &&z\in\mathcal V_I.
 \label{eq:dd-near-negative}
\end{align}
For every $z\in\mathcal V_A$, the support value equals zero.
\end{lemma}
\begin{proof}
The maps in Definition~\ref{def:dd-maps} are continuous, as are
$\Phi$ and $S$. Hence, each row margin in~\eqref{eq:dd-near-DD} and each
support value in~\eqref{eq:dd-near-negative} is a continuous scalar
function of $(y,X^-,V)$. Moreover, $\Phi(y_\star)=y_\star$ because
$X(y_\star)=X_\star$ and $\A(X_\star)=b$.

We now show that the neighborhood can be chosen uniformly over all
admissible spectral bases. If no such neighborhood existed, we could
choose triples $(y_j,X_j^-,V_j)$ with
\[
 y_j\longrightarrow y_\star,\qquad
 X_j^-\longrightarrow X_\star,\qquad
 V_j\in\operatorname{TopEig}_r(S(y_j)),
\]
for which at least one required inequality fails.
By compactness of the Stiefel manifold, a subsequence satisfies
$V_j\to V_\infty\in\St(n,r)$. The ordered spectral-basis map has
a closed graph: passing to the limit in
$S(y_j)v_{j,i}=\lambda_i(S(y_j))v_{j,i}$, using continuity of
eigenvalues, gives
$V_\infty\in\operatorname{TopEig}_r(S(y_\star))$.
Since there are finitely many rows and directions, a further
subsequence violates the same row bound or the same atom bound.
In the first case, continuity gives a limiting margin at most $1/2$,
contradicting~\eqref{eq:dd-center-DD}. In the second case, it gives a
limiting support value at least $-\kappa$, contradicting
\eqref{eq:dd-center-negative}. This proves the existence of positive
joint radii. We may shrink them so that their closed balls lie
inside the domain of the auxiliary solution.

Finally, for an active direction $z$, triangularity implies
$VLz\in\range P_{s}(y)$. Lemma~\ref{lem:dd-active-stationary} gives
exact stationarity on this space, so the support value is zero.
\end{proof}

\begin{proof}[Proof of Theorem~\ref{thm:dd-exactness}]
Choose the radii given by Lemma~\ref{lem:dd-uniform-margins}.
The active row margins in~\eqref{eq:dd-near-DD} ensure
$T_A^\varepsilon\in\DD_{s}$, and~\eqref{eq:dd-near-negative} supplies the
strict signs required by Lemma~\ref{lem:dd-sufficiency}. Thus,
the DD correction has the unique matrix minimizer $X(y)$.
Corollary~\ref{cor:dd-X} identifies the same matrix as the unique
auxiliary minimizer and gives $\rank X(y)=s$. Substitution into the
dual update yields $\Phi(y)$. The bounds are uniform over all
admissible spectral bases, completing the proof.
\end{proof}

\subsection{Quadratic model accuracy and local linear convergence}
\label{sec:dd-linear}

Local exactness allows the DD correction to inherit the accuracy of the
active spectral model at their common update. We first establish this
connection, then use it to prove invariance of a joint neighborhood and
apply the common convergence theorem.
Consider a triple $(y,X^-,V)$ in the joint neighborhood of
Theorem~\ref{thm:dd-exactness}, and set
$L=\operatorname{chol}(V^\top X^-V+\varepsilon I_r)$.
The DD support model is
\begin{equation}
\label{eq:dd-actual-model}
 m_{\mathcal K(V,L)}(z)
 :=b^\top z+\max_{X\in\mathcal K(V,L)}\langle S(z),X\rangle.
\end{equation}
With $V_{s}$ denoting the first $s$ columns of $V$, the auxiliary
active-space support model is
\begin{equation}
\label{eq:dd-active-model}
 m_{V_{s}}(z)
 :=b^\top z+\max_{X\in\mathcal D_{s}(y)}\langle S(z),X\rangle
 =b^\top z+R[\lambda_1(V_{s}^\top S(z)V_{s})]_+.
\end{equation}
Both feasible sets are compact convex subsets of $\mathcal D$.
By Theorem~\ref{thm:dd-exactness}, the two correction problems
share the unique primal minimizer $X(y)$. Applying
Lemma~\ref{lem:uc-sdp-bridge} to each model therefore gives
\begin{equation}
\label{eq:dd-active-prox}
 \begin{aligned}
 \Phi(y)
 &=\argmin_{z\in\mathbb R^m}
       \left\{m_{\mathcal K(V,L)}(z)+\frac{\|z-y\|^2}{2\rho}\right\}\\
 &=\argmin_{z\in\mathbb R^m}
       \left\{m_{V_{s}}(z)+\frac{\|z-y\|^2}{2\rho}\right\}
 =y+\rho\bigl(\mathcal A(X(y))-b\bigr).
 \end{aligned}
\end{equation}
The support identity in the same lemma shows that $X(y)$ attains
both support maxima at $\Phi(y)$. Hence
\begin{equation}
\label{eq:dd-equal-model-values}
 m_{\mathcal K(V,L)}(\Phi(y))
 =m_{V_{s}}(\Phi(y))
 =b^\top\Phi(y)+\langle S(\Phi(y)),X(y)\rangle.
\end{equation}
It thus suffices to bound the error of the active spectral model at
the computed update. The following estimate requires only the model
center to lie in the spectral neighborhood.

\begin{lemma}[Quadratic accuracy of the active spectral model]
\label{lem:dd-model-error}
\label{lem:dd-spectral-model-error}
Let $R_Y$ satisfy \eqref{eq:dd-spectral-radius}. For every
$y\in\overline B(y_\star,R_Y)$, every $z\in\mathbb R^m$, and
$V_{s}\in\operatorname{TopEig}_{s}(S(y))$,
\begin{equation}
\label{eq:dd-second-order}
 0\le F(z)-m_{V_{s}}(z)
       \le L_{\mathrm{sp}}\|z-y\|^2,
 \qquad L_{\mathrm{sp}}=\frac{2R\|\mathcal A\|^2}{\gamma_\star}.
\end{equation}
This constant agrees with \eqref{eq:sb-Lsp} and is independent of
the chosen ordered frame, $\rho$, and $\varepsilon$.
\end{lemma}
\begin{proof}
We compare the leading Rayleigh quotient with its restriction to the
active space. Write
$G=S(y)$, $E=S(z)-S(y)$, $P=P_{s}(y)$, and
$g=\lambda_{s}(G)-\lambda_{s+1}(G)
\ge7\gamma_\star/8$.
Let $u$ be a unit leading eigenvector of $G+E$ and set
$t=\|(I-P)u\|^2$. If $Pu\ne0$, let $w=Pu/\|Pu\|$;
otherwise choose any unit vector $w\in\range P$.
In either case,
\[
 (u^\top w)^2=1-t,\qquad
 \|uu^\top-ww^\top\|_F=\sqrt{2t}.
\]
Since $P$ is a spectral projector of $G$, the cross blocks vanish, and
\begin{align*}
 u^\top Gu-w^\top Gw
 &=((I-P)u)^\top G((I-P)u)-t\,w^\top Gw\\
 &\le t\lambda_{s+1}(G)-t\lambda_{s}(G)=-gt.
\end{align*}
Also $\lambda_1(V_{s}^\top S(z)V_{s})\ge w^\top S(z)w$.
Consequently,
\begin{align*}
 0&\le\lambda_1(S(z))
       -\lambda_1(V_{s}^\top S(z)V_{s})\\
 &\le u^\top Gu-w^\top Gw
          +\langle E,uu^\top-ww^\top\rangle\\
 &\le-gt+\sqrt{2t}\|E\|_F
 \le\frac{\|E\|_F^2}{2g}.
\end{align*}
The last inequality follows by completing the square in $\sqrt t$.
Since the positive-part map is nondecreasing and $1$-Lipschitz,
$\|E\|_F\le\|\mathcal A\|\|z-y\|$ gives
\[
 0\le F(z)-m_{V_{s}}(z)
 \le\frac{R\|\mathcal A\|^2}{2g}\|z-y\|^2
 \le L_{\mathrm{sp}}\|z-y\|^2.
\]
The final inequality uses the uniform lower bound on the active
spectral gap. This proves the estimate for every evaluation point.
\end{proof}

Combining \eqref{eq:dd-equal-model-values} with
Lemma~\ref{lem:dd-model-error} yields
\begin{equation}
\label{eq:dd-actual-second-order}
 0\le F(\Phi(y))-m_{\mathcal K(V,L)}(\Phi(y))
 \le L_{\mathrm{sp}}\|\Phi(y)-y\|^2
\end{equation}
whenever local exactness holds and the center $y$ lies in the spectral
neighborhood. The estimate applies directly at the computed update,
so we can use Lemma~\ref{lem:uc-quadratic} to establish neighborhood
invariance before invoking quadratic growth.

\begin{proof}[Proof of Theorem~\ref{thm:uf-DD}]
We first construct an invariant joint neighborhood. Once invariance is
established, the common convergence theorem gives the dual and
feasibility estimates. Stability of the auxiliary solution then gives
the primal matrix estimate.

Let $a_y,a_X>0$ be the joint-neighborhood radii from
Theorem~\ref{thm:dd-exactness}, and let $R_{\mathrm{aux}},L_X$
be as in Corollary~\ref{cor:dd-X}. Enlarge $L_X$ to be at least $1$
and choose
\begin{equation}
\label{eq:dd-invariant-radii}
 \delta_X:=\frac{a_X}{2},\qquad
 \delta_y:=\min\left\{
 \frac{a_y}{2},\frac{R_{\mathrm{aux}}}{4},
 \frac{r_{\mathrm{QG}}}{2},\frac{\delta_X}{L_X}\right\}>0.
\end{equation}
These radii depend only on the fixed problem data, the selected optimal
pair, the fixed parameters, and the stated quadratic-growth
neighborhood; they are chosen before the algorithm starts.

Suppose the $k$th state satisfies
$\|y_k-y_\star\|\le\delta_y$ and
$X_k\in\mathcal D$ with
$\|X_k-X_\star\|_F\le\delta_X$.
Theorem~\ref{thm:dd-exactness} gives the unique QP matrix
$X_{k+1}=X(y_k)$ and the update $y_{k+1}=\Phi(y_k)$.
Since $\delta_y\le R_{\mathrm{aux}}/4\le R_Y$,
\eqref{eq:dd-actual-second-order} bounds the model error at this
update. The condition $2\rho L_{\mathrm{sp}}<1$ therefore allows
us to apply Lemma~\ref{lem:uc-quadratic}, giving
\begin{equation}
\label{eq:dd-fundamental-iteration}
 \|y_{k+1}-y^o\|\le\|y_k-y^o\|
 \qquad\text{for every }y^o\in\mathcal Y^*.
\end{equation}
Taking $y^o=y_\star$ shows that the new dual center remains in the
same ball. The Lipschitz estimate for the auxiliary primal map gives
\[
 \|X_{k+1}-X_\star\|_F
 =\|X(y_k)-X(y_\star)\|_F
 \le L_X\|y_k-y_\star\|\le\delta_X,
 \qquad X_{k+1}\in\mathcal D.
\]
The initialization supplies the base case. Induction thus establishes
joint invariance, well-definedness of all iterates, and the exactness
and rank conclusion in~\textup{(i)}.

Every dual iterate now lies in the quadratic-growth neighborhood,
and every exact DD correction satisfies quadratic model accuracy
with the same constant $L_{\mathrm{sp}}$. Applying
Theorem~\ref{thm:uc-linear} with $L=L_{\mathrm{sp}}$ and the local
growth modulus $\mu$ proves \textup{(ii)}, \textup{(iii)}, and the
dual objective and equality-residual bounds in~\textup{(iv)}.
In particular, with $q=(1+\rho\mu)^{-1/2}$,
$d_k\le d_0q^k$ for every $k\ge0$.

It remains to bound the primal matrix distance. Let
$z_k=\operatorname{proj}_{\mathcal Y^*}(y_k)$. Since
\[
 \|z_k-y_\star\|
 \le d_k+\|y_k-y_\star\|
 \le2\delta_y\le R_{\mathrm{aux}}/2,
\]
the nearest dual optimum $z_k$ lies in the auxiliary-solution
neighborhood. Equation~\eqref{eq:dd-aux-optimal-fix} gives
$X(z_k)=X_\star$. Hence
\[
 \|X_{k+1}-X_\star\|_F
 =\|X(y_k)-X(z_k)\|_F
 \le L_X\|y_k-z_k\|
 =L_Xd_k\le L_Xd_0q^k.
\]
This proves the remaining assertion in~\textup{(iv)} and completes
the proof.
\end{proof}

\subsection{Extension to joint multi-cone corrections}
\label{sec:dd-product}

For the product problem, we establish local exactness by comparing
the \emph{sets} of joint minimizers, since the exact-block variables
may be nonunique. The assumption that all primal optima share the
same large blocks ensures the stability of their DD representations.
Moreover, all joint minimizers have the same image under
$\mathcal A$, so the dual update remains uniquely defined.

\begin{proof}[Proof of Theorem~\ref{thm:ca-convergence}\textup{(ii)}]
\emph{Stability of the auxiliary correction.}
Under the standing strict-radius assumptions and
Assumption~\ref{ass:ca-local}, let $P_j(y)$ denote the leading
rank-$s_j$ spectral projector of $S_j(y)$, and define
\begin{equation}
\label{eq:dd-product-active-domain}
 \mathcal D_{\mathrm{act}}(y)
 :=\prod_{i\in\mathcal E}\mathcal D_i\times
   \prod_{j\in\mathcal L}
   \{X_j\in\mathcal D_j:X_j=P_j(y)X_jP_j(y)\}.
\end{equation}
The solution set $\mathcal X_{\mathrm{act}}(y):=
\argmin_{X\in\mathcal D_{\mathrm{act}}(y)}\mathcal J_y(X)$ is
nonempty by compactness. Lemma~\ref{lem:uc-sdp-bridge} shows that
every minimizer $\bar X$ induces a proximal minimizer of the
active model. Strong convexity of the proximal objective makes
this dual update unique. Hence all auxiliary minimizers have the
same image $\mathcal A\bar X$, and
$\Phi(y):=y+\rho(\mathcal A\bar X-b)$ is well defined for any
$\bar X\in\mathcal X_{\mathrm{act}}(y)$.

To establish stability, retain each exact block $x_{i,\star}$
and replace each large optimal block by
$P_j(y)X_{j,\star}P_j(y)$.
The resulting comparison point is feasible for the auxiliary
problem: projection preserves positive semidefiniteness and does
not increase the trace. As $y\to y_\star$, this point converges
to $X_\star$ and its correction objective converges to zero.
Any subsequential limit $\bar X$ of auxiliary minimizers has
large blocks supported in $\ker S_j(y_\star)$ and satisfies
\[
 \mathcal J_{y_\star}(\bar X)
 =\frac\rho2\|\mathcal A\bar X-b\|^2
  -\sum_{i\in\mathcal E}\langle S_i(y_\star),\bar x_i\rangle\ge0.
\]
Dual feasibility makes every term nonnegative, while the comparison
point forces their sum to vanish. Thus the limit is feasible and
complementary, and hence primal optimal. By assumption, its large
blocks equal $X_{j,\star}$. Compactness makes this conclusion
uniform over all auxiliary minimizers:
\begin{equation}
\label{eq:dd-product-stability}
 \sup_{\bar X\in\mathcal X_{\mathrm{act}}(y)}
 \|\bar X_j-X_{j,\star}\|_F\longrightarrow0,\qquad
 \Phi(y)\longrightarrow y_\star\qquad(y\to y_\star).
\end{equation}
Consequently, near $y_\star$, every auxiliary minimizer has
positive definite active compressions and strict trace bounds
in its large blocks. These interior properties allow us to apply
the DD exactness argument block by block.

\emph{Local exactness of the joint correction.}
At any such auxiliary minimizer, first-order optimality gives
\begin{equation}
\label{eq:dd-product-stationarity}
\begin{aligned}
 P_j(y)S_j(\Phi(y))P_j(y)&=0\qquad(j\in\mathcal L),\\
 \bar x_i&\in\argmax_{x\in\mathcal D_i}
              \langle S_i(\Phi(y)),x\rangle\qquad(i\in\mathcal E).
\end{aligned}
\end{equation}
The first identity follows by allowing both signs of sufficiently
small symmetric perturbations within each active block.
The calculations at the optimum in
\eqref{eq:dd-center-T}--\eqref{eq:dd-center-negative} apply to each
large block. For fixed $\varepsilon_j$, they give a strictly DD
representation of the active correction and strictly negative
support values for every additional atom. Uniform auxiliary
stability, continuity of reverse Cholesky, and the compactness
argument in Lemma~\ref{lem:dd-uniform-margins} preserve these
margins in a joint neighborhood, uniformly over all auxiliary
minimizers. Every auxiliary solution is therefore DD-feasible.

For a DD-feasible $X$ and an auxiliary minimizer $\bar X$,
the objective difference is
\begin{equation}
\label{eq:dd-product-difference}
 \mathcal J_y(X)-\mathcal J_y(\bar X)
 =\frac\rho2\|\mathcal A(X-\bar X)\|^2
  -\sum_\ell\langle S_\ell(\Phi(y)),X_\ell-\bar X_\ell\rangle.
\end{equation}
Support optimality makes the contribution from each exact block
nonnegative. In each large block, the active contribution vanishes,
and any additional atom with a positive coefficient contributes
strictly positively. Thus every auxiliary minimizer is DD-optimal.
Conversely, equality at a DD minimizer forces the coefficients of
all additional atoms to vanish. The minimizer then belongs to
the active product domain and attains its optimal value.
The two joint minimizer sets therefore coincide. This argument
allows nonunique exact-block variables and does not require
injectivity of the complete active product map.

\emph{Model accuracy at the common update.}
Let the columns of $V_{j,A}$ form an orthonormal basis of
$\operatorname{range}P_j(y)$ and define
\begin{equation}
\label{eq:dd-product-active-model}
\begin{aligned}
 m_y^{\mathrm{act}}(v)
 &:=b^\top v+\sum_{i\in\mathcal E}\sigma_{\mathcal D_i}(S_i(v))+\sum_{j\in\mathcal L}
       R_j[\lambda_{\max}(V_{j,A}^\top S_j(v)V_{j,A})]_+.
\end{aligned}
\end{equation}
Choose a common radius $\bar R_Y>0$ such that
$\|\mathcal A_j\|\bar R_Y\le\gamma_j/16$ for every
$j\in\mathcal L$. The exact-block support terms cancel in the
model error. Applying the Rayleigh--Ritz estimate from the proof
of Lemma~\ref{lem:dd-spectral-model-error} to each large block
therefore gives
\[
 0\le F(v)-m_y^{\mathrm{act}}(v)
 \le
 2\sum_{j\in\mathcal L}
 \frac{R_j\|\mathcal A_j\|^2}{\gamma_j}\|v-y\|^2
 =
 L_{\mathrm{mix}}\|v-y\|^2
\]
for all $y\in\overline B(y_\star,\bar R_Y)$ and
$v\in\mathbb R^m$. 
For any common minimizer $\bar X$ of the joint DD and active
corrections, the support identity in
Lemma~\ref{lem:uc-sdp-bridge} gives
\[
 m_y^{\mathrm{DD}}(\Phi(y))
 =b^\top\Phi(y)+\langle S(\Phi(y)),\bar X\rangle
 =m_y^{\mathrm{act}}(\Phi(y)),
\]
where the inner product denotes the sum over all blocks.
The joint DD update consequently satisfies
\begin{equation}
\label{eq:dd-product-error}
 0\le F(\Phi(y))-m_y^{\mathrm{DD}}(\Phi(y))
 \le L_{\mathrm{mix}}\|\Phi(y)-y\|^2.
\end{equation}
This estimate holds at the computed update without a preliminary
neighborhood restriction on $\Phi(y)$. We can therefore use it
to establish invariance of the joint neighborhood.

\emph{Invariance of the joint neighborhood.}
Let $a_X>0$ bound the previous large-block errors for which joint
exactness holds. By \eqref{eq:dd-product-stability}, choose a
sufficiently small dual ball on which every auxiliary output has
large-block errors at most $a_X/2$. Choose this ball within the
regions of local exactness, spectral separation, and quadratic
growth, and initialize the previous large blocks within $a_X/2$.
Local exactness makes the computed correction auxiliary-optimal,
so \eqref{eq:dd-product-error} applies.
Lemma~\ref{lem:uc-quadratic} and $2\rho L_{\mathrm{mix}}<1$
keep the new dual center in the same ball, while auxiliary
stability keeps its large-block errors within $a_X/2$.
Induction now gives joint invariance. The exact-block variables
need only belong to their prescribed compact sets.

\emph{Convergence and rank identification.}
From the switching index $k_{\mathrm{sw}}$ onward, apply
Theorem~\ref{thm:uc-linear} with $L=L_{\mathrm{mix}}$ and the
growth modulus $\mu$ of the complete penalty. Write
$d_{\mathrm{sw}}:=\dist(y_{k_{\mathrm{sw}}},\mathcal Y^*)$ and
$q:=(1+\rho\mu)^{-1/2}$. For every $t\ge0$,
\begin{equation}
\label{eq:dd-product-rates}
\begin{aligned}
 \dist(y_{k_{\mathrm{sw}}+t},\mathcal Y^*)&\le d_{\mathrm{sw}}q^t,\\
 F(y_{k_{\mathrm{sw}}+t+1})-f^*
 &\le\frac{d_{\mathrm{sw}}^2}{2\rho}q^{2t},\\
 \|\mathcal AX_{k_{\mathrm{sw}}+t+1}-b\|
 &\le\frac{2d_{\mathrm{sw}}}{\rho}q^t.
\end{aligned}
\end{equation}
The dual sequence converges R-linearly to an optimum.
For the primal outputs, the exact support identity gives
\[
 \langle C,X_{k+1}\rangle-f^*
 =h_{k+1}-e_k+
       \langle y_{k+1},\mathcal AX_{k+1}-b\rangle.
\]
The dual, residual, and quadratic model-error bounds imply that
the right-hand side tends to zero. Every primal cluster point is
therefore feasible and optimal. Since all primal optima share
the same large blocks, compactness yields
$X_{j,k}\to X_{j,\star}$.
Joint exactness and positive definiteness of the active
compressions also give rank $s_j$ for every new large-block
output in the neighborhood. A matrix-distance rate for these
blocks would require additional stability of the solution map.

\emph{Number of joint corrections.}
Each DD iteration uses one joint correction. For
$0<\epsilon<d_{\mathrm{sw}}$,
\begin{equation}
\label{eq:dd-product-work}
 N_{\mathrm{total}}(\epsilon)
 \le N_{\mathrm{pre}}+
\left\lceil\frac{\log(d_{\mathrm{sw}}/\epsilon)}{\log(1/q)}\right\rceil
 =N_{\mathrm{pre}}+O(\log(1/\epsilon)).
\end{equation}
The prefix includes every diagonal correction, including rejected
trials. If $d_{\mathrm{sw}}\le\epsilon$, the dual-distance target
is already attained and no DD correction is needed.
Each work unit counts one exact joint convex quadratic conic
correction; it excludes numerical inner iterations and spectral
computations.
\end{proof}

In Algorithm~\ref{alg:ca-outer}, the switching state $(X_k,y_k)$
uses the same indexing as in the single-block algorithm.
The local guarantee requires this state to lie in the joint
neighborhood; a finite warm start alone does not ensure this
condition. Exact blocks contribute their support functions
without approximation, and their contributions remain part of
the complete penalty and the jointly solved correction.

\section{Numerical experiments}
\label{sec:experiments}

We present four numerical studies. The first examines the
computational savings obtained by replacing full semidefinite
corrections with DD atom-QPs. The second compares five primal
update mechanisms on a random Max-Cut SDP, with particular
attention to the convergence behavior of the diagonal, DD,
and full reduced semidefinite models. We then compare our
convex low-rank implementation with CARDAL and the published
MOSEK reference on six Mittelmann SDP instances. The final
study compares a separate PDHG implementation with MOSEK on
SDPs arising from SOS relaxations. Our GPU runs use an RTX 4090, while our CPU runs use one thread
on an Intel Core Ultra 9 185H.

\subsection{Computational cost}
\label{sec:exp-dd-sdp}

We first examine the computational cost of the correction
subproblem by comparing DD atom-QPs with full SDP corrections.
The test set consists of six synthetic instances with block
order $N\in\{10,50\}$, number of blocks $K\in\{1,10,100\}$,
and $200$ random linear measurements coupling all blocks.
Each block has trace bound one, and the penalty parameter
is one.

The DD-QP is obtained by restricting the full PSD model to its
DD atomic representation. Both the CPU and GPU implementations
solve this QP by projected gradient with safeguarded
Barzilai--Borwein (BB) steps. For the full SDP correction,
we use GPU BB with batched eigendecompositions and COPT on
the CPU. All computations use double precision, with tolerance
$10^{-9}$ for the respective formulations.

Table~\ref{tab:comparison-six-cases} reports the median solve
time over three repetitions, excluding setup, data transfer,
and warm-up. The GPU DD-QP implementation is faster than the
GPU SDP implementation on all six instances. For $N=50$,
the speedup is approximately $7$--$14$. These results illustrate
the computational benefit of replacing PSD projections with
inexpensive coefficient projections. CPU methods remain
competitive on the smallest instances.

\begin{table}[!htbp]
\centering
\small
\setlength{\tabcolsep}{4.5pt}
\caption{Median correction solve times in seconds over three runs.}
\label{tab:comparison-six-cases}
\medskip
\begin{tabular}{@{}llrrrrrr@{}}
\toprule
& & \multicolumn{3}{c}{$N=10$} & \multicolumn{3}{c}{$N=50$} \\
\cmidrule(lr){3-5}\cmidrule(lr){6-8}
Model & Method & $K=1$ & $K=10$ & $K=100$
& $K=1$ & $K=10$ & $K=100$ \\
\midrule
DD-QP & GPU BB
& 0.050 & 0.044 & \textbf{0.022}
& \textbf{0.006} & \textbf{0.006} & \textbf{0.006} \\
& CPU BB
& 0.028 & \textbf{0.032} & 0.048
& 0.008 & 0.029 & 0.329 \\
\midrule
SDP & GPU BB (batched)
& 0.059 & 0.063 & 0.045
& 0.085 & 0.045 & 0.044 \\
& CPU COPT
& \textbf{0.018} & 0.045 & 0.332
& 0.035 & 0.256 & 2.952 \\
\bottomrule
\end{tabular}
\end{table}

\subsection{Max-Cut SDP}
\label{sec:exp-random}

The preceding experiment measures the cost of individual
corrections. We now examine how the choice of correction model
affects the progress of the outer iteration. We consider a
random weighted graph with $20$ vertices and $72$ edges,
whose edge weights are uniform on $[0.5,1.5)$.
Let $L$ denote its weighted Laplacian. The semidefinite
relaxation of the Max-Cut problem is
\begin{equation}
\label{eq:exp-maxcut}
    \max_{X\succeq0}\ \left\langle\frac14L,X\right\rangle
    \quad\text{subject to}\quad
    \operatorname{diag}(X)=\mathbf1.
\end{equation}
We compare single-atom, diagonal-QP, triangular DD-QP,
reduced-SDP, and truncated-PDHG updates.

The first four methods use the same augmented-Lagrangian
iteration, initialized at $X_0=\mathbf1\mathbf1^\top$ and
$y_0=0$, with penalty $\rho_k=1/(k+1)$ and correction trace
equal to $20$. The single-atom model uses one leading spectral
atom, while the diagonal-QP model jointly optimizes the weights
of the current matrix and three spectral atoms. The triangular
DD-QP model uses working dimension $r=3$ and nine adapted atoms,
with regularization $\varepsilon=10^{-3}$. The reduced-SDP
model retains a full $3\times3$ PSD coefficient matrix alongside
the current iterate. Clarabel solves the coefficient subproblems
with requested tolerance $10^{-11}$.

Truncated PDHG is initialized at $X_0=0$ and $y_0=0$, uses
$\tau=\sigma=0.9$ and $\theta=1$, and retains at most three
positive eigenvalues at each projection. All runs use a stopping
tolerance of $10^{-4}$, with truncated PDHG evaluated using its
own stopping residual. The comparison therefore concerns the
behavior of the five update mechanisms under these experimental
settings.

\begin{figure}[!htbp]
\centering
\includegraphics[width=0.75\linewidth]{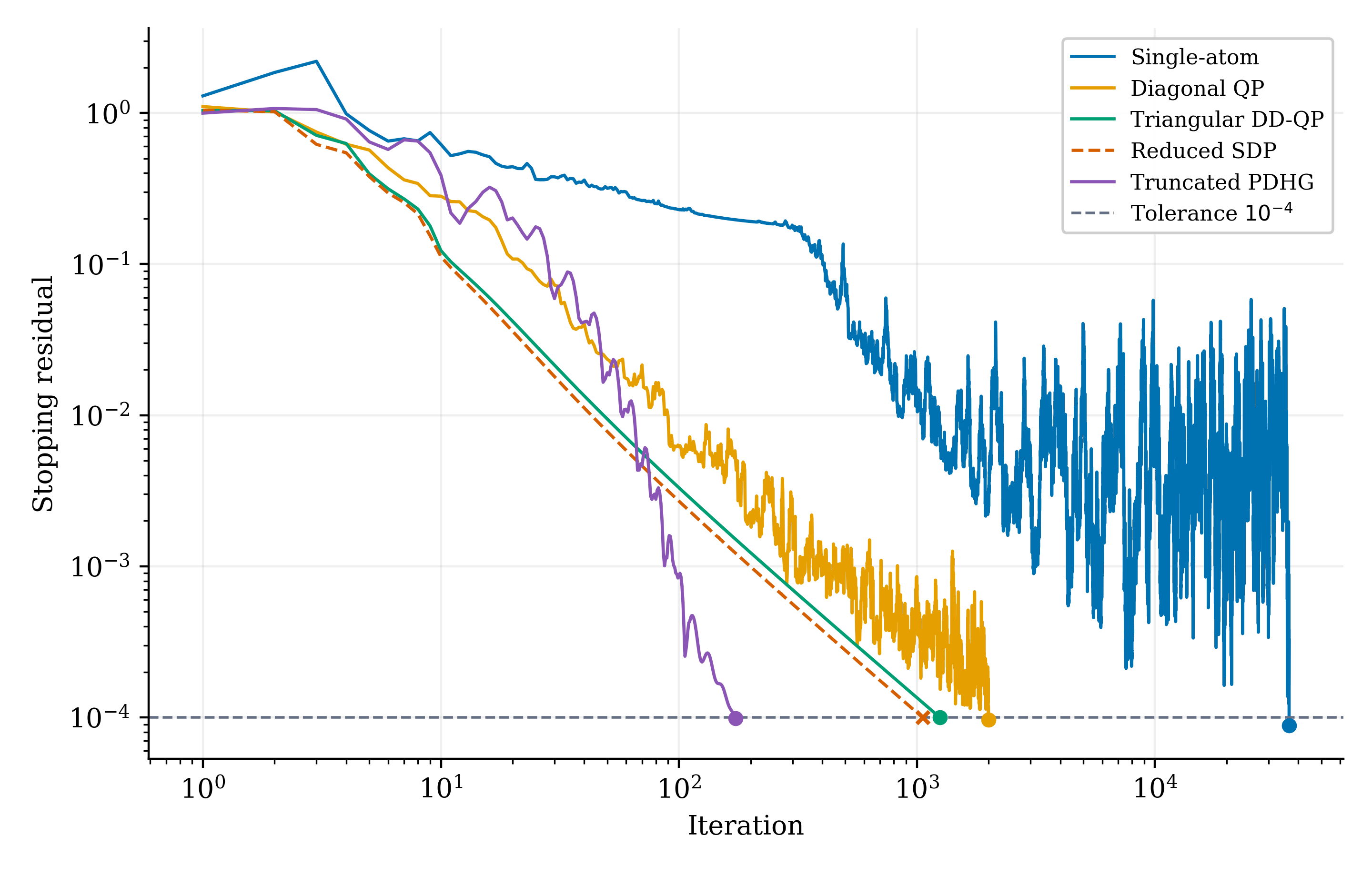}
\caption{Stopping residual versus iteration on the Max-Cut SDP.
The triangular DD-QP update closely tracks the reduced SDP
and improves on the diagonal and single-atom updates.
Truncated PDHG uses a different initialization, outer update,
and stopping residual.}
\label{fig:maxcut-model-comparison}
\end{figure}

Figure~\ref{fig:maxcut-model-comparison} shows that the
triangular DD-QP update closely tracks the reduced-SDP
convergence curve. The two methods reach the stopping threshold
in approximately $1.2\times10^3$ and $1.1\times10^3$ iterations,
respectively. The diagonal-QP update requires more iterations
and exhibits more pronounced oscillations, while the single-atom
update makes substantially slower progress. These observations
indicate that the additional flexibility of the DD model captures
much of the progress obtained from the semidefinite correction
while retaining a QP subproblem. Truncated PDHG reaches its stopping threshold in the fewest
iterations. This observation reflects its specified initialization,
outer update, and stopping residual, which differ from those
of the other four methods.

\subsection{Mittelmann SDP benchmark}
\label{sec:exp-mittelmann}

We next examine solver runtimes on six instances from the
Mittelmann SDP benchmark \cite{MittelmannSparseSDP}.
We compare our convex low-rank implementation with CARDAL
\cite{CARDAL}, which combines rank-adaptive Burer--Monteiro
factorization with an augmented-Lagrangian method.
We also include the published MOSEK CPU times as a reference.

As shown in Table~\ref{tab:mittelmann-runtime}, our method has
a lower reported runtime than CARDAL on every instance.
The ratios of CARDAL's runtime to ours range from $10.3$
to $3748.3$. The comparison with MOSEK is more instance
dependent: our reported time is lower on four instances,
whereas MOSEK is faster on \texttt{ros\_2000} and
\texttt{rose15}. These comparisons use the reported times;
the available records do not establish matched hardware
and final accuracy across all solvers.

\begin{table}[!htbp]
\centering
\small
\setlength{\tabcolsep}{8pt}
\caption{Reported solve times in seconds on selected Mittelmann
SDP instances.}
\label{tab:mittelmann-runtime}
\medskip
\begin{tabular}{@{}lrrr@{}}
\toprule
Instance & Ours & CARDAL & MOSEK (CPU) \\
\midrule
\texttt{chs\_5000} & 0.288 & 1079.504 & 8 \\
\texttt{ros\_2000} & 3.802 & 670.370 & 3 \\
\texttt{theta123} & 2.997 & 494.448 & 4765 \\
\texttt{rose15} & 73.248 & 1602.442 & 4 \\
\texttt{1zc.1024} & 21.271 & 279.706 & 110 \\
\texttt{fap09} & 20.185 & 207.929 & 790 \\
\bottomrule
\end{tabular}
\end{table}

\subsection{SOS relaxations}
\label{sec:exp-applications}

Finally, we consider six SDP instances arising from SOS
relaxations in the ComputationalRobotics \texttt{pendulum}
repository.\footnote{
\url{https://github.com/ComputationalRobotics/pendulum}}
The instances belong to the VL, FR, and CR families, each with
$N\in\{5,10\}$. This study compares a separate PDHG implementation
with MOSEK on the presolved formulations, using a time limit
of $1200$ seconds.

Table~\ref{tab:pendulum-results} reports the problem sizes and
runtimes. PDHG is faster on all six instances. For the five
instances on which MOSEK completes, the ratio of MOSEK's runtime
to that of PDHG ranges from approximately $3.3$ to $24.5$.
On FR with $N=10$, PDHG completes in $76.18$ seconds,
while MOSEK reaches the time limit.

These results illustrate the efficiency of the PDHG
implementation on SOS relaxations with many coupled PSD
blocks. As in the preceding benchmark comparison, the available
timing records do not provide a fully matched specification
of hardware and final accuracy.

\begin{table}[!htbp]
\centering
\small
\setlength{\tabcolsep}{5pt}
\caption{Presolved SOS problem sizes and reported runtimes in
seconds. Here $q_{\rm PSD}$ is the number of PSD blocks,
$n_{\max}$ is the largest block order, $n_{\rm var}$ is the
number of independent scalar variables, and $m$ is the number
of equality constraints. TL denotes the $1200$-second time limit.}
\label{tab:pendulum-results}
\medskip
\begin{tabular}{@{}lrrrrrr@{}}
\toprule
Problem & $q_{\rm PSD}$ & $n_{\max}$ & $n_{\rm var}$ & $m$
& PDHG & MOSEK \\
\midrule
VL $N=5$  & 54  & 141 & 49022  & 39530
& \textbf{24.44}  & 430.63 \\
VL $N=10$ & 109 & 143 & 107733 & 86253
& \textbf{32.99}  & 808.11 \\
FR $N=5$  & 59  & 177 & 71956  & 55731
& \textbf{48.48}  & 1166.51 \\
FR $N=10$ & 119 & 176 & 160997 & 123684
& \textbf{76.18}  & TL \\
CR $N=5$  & 114 & 185 & 95782  & 71272
& \textbf{97.90}  & 348.70 \\
CR $N=10$ & 229 & 185 & 201837 & 149447
& \textbf{210.40} & 698.32 \\
\bottomrule
\end{tabular}
\end{table}

\FloatBarrier

\section{Concluding remarks}
\label{sec:conclusion}

We developed a convex low-rank framework that separates the
selection of a spectral subspace from the coefficient model
used to compute an SDP correction. Within this framework,
the diagonal model admits global finite-accuracy guarantees.
Under the stated local assumptions, the primal-adapted DD
model reproduces the full active-space semidefinite correction.
This local exactness yields local linear convergence while
retaining a QP subproblem. The framework also extends to
multiple coupled cones by treating some blocks exactly and
representing others through low-rank spectral models.

The numerical experiments illustrate both the computational
savings and the correction power of the DD model. DD atom-QPs
substantially reduce correction costs on the tested instances,
and their convergence behavior on the Max-Cut instance closely
tracks that of the reduced SDP. The selected benchmark and
SOS experiments further illustrate the practical potential
of convex low-rank and first-order methods for semidefinite
optimization.

\begingroup
\small
\setlength{\parskip}{0pt}
\setlength{\bibsep}{2pt}
\nocite{VandenbergheBoyd1996,Garber2025,Garber2026,HelmbergSubproblem,DiazGrimmer,LiangMonteiro2021}
\input{references_recovered.tex}

\endgroup
\end{document}